\documentclass{amsart}

\usepackage[dvipsnames,table]{xcolor}
\usepackage{amsfonts, amsmath, amssymb, amsthm}
\usepackage{tikz-cd}
\usepackage{multicol}
\usepackage[top=1in, bottom=1in, right=1in, left=1in]{geometry}
\usepackage{graphicx} 

\usepackage{hyperref}

\usepackage{longtable}
\usepackage{booktabs}
\usepackage{subfig}
\usepackage{array}
\usepackage{pdflscape}

\title{K3 surfaces of BHK type with purely nonsymplectic automorphisms}
\author{Kyle Markham}
\address{Brigham Young University}
\email{kylecm11@student.byu.edu}
\author{Joseph E. Marrow}
\address{Utah State University}
\email{j.marrow@usu.edu}
\author{Nathan Priddis}
\address{Brigham Young University}
\email{priddis@math.byu.edu}

\date{\today}

\numberwithin{equation}{section}
\numberwithin{figure}{section}
\numberwithin{table}{section}

\theoremstyle{plain}
\newtheorem{theorem}[equation]{Theorem}
\newtheorem{lemma}[equation]{Lemma}

\newtheorem{prop}[equation]{Proposition}

\theoremstyle{definition}
\newtheorem{definition}[equation]{Definition}

\newtheorem{remark}[equation]{Remark}
\newtheorem{example}[equation]{Example}

\DeclareMathOperator{\SL}{SL}
\DeclareMathOperator{\Aut}{Aut}
\DeclareMathOperator{\rank}{rank}
\DeclareMathOperator{\Jac}{Jac}
\DeclareMathOperator{\Tr}{Tr}
\DeclareMathOperator{\Res}{Res}

\newcommand{\PP}{\mathbb{P}}
\newcommand{\RR}{\mathbb{R}}
\newcommand{\CC}{\mathbb{C}}
\newcommand{\QQ}{\mathbb{Q}}
\newcommand{\ZZ}{\mathbb{Z}}

\DeclareMathOperator{\NS}{NS}
\DeclareMathOperator{\Hom}{Hom}

\begin{document}

\begin{abstract}In a recent article, Brandhorst classified the K3 surfaces that are uniquely determined by a purely non-symplectic automorphism, namely those admitting a purely non-symplectic automorphism of order $n$ whose transcendental lattice has rank $\varphi(n)$. On the other hand, K3 surfaces of BHK type play a central role in the study of mirror symmetry for K3 surfaces, and many of them carry natural purely non-symplectic automorphisms. It is therefore natural to ask which of the uniquely determined K3 surfaces are of BHK type. In this article we show that the two classes coincide: every K3 surface uniquely determined by a purely non-symplectic automorphism is of BHK type, and conversely, every invertible polynomial for one of the 95 weight systems of Reid and Yonemura yields such a surface.
\end{abstract}

\maketitle

\section{Introduction}\label{section:introduction}

The classification of algebraic surfaces has long been a central theme in algebraic geometry.
K3 surfaces occupy a prominent place, with connections to number theory, differential geometry, and mathematical physics. Since their introduction by Weil, they have provided a rich setting for exploring questions about the construction, classification, and geometry of algebraic varieties. A fruitful approach to these questions is to study the relationship between a geometric object and its symmetries. For K3 surfaces, there is a particularly close connection between the automorphism group and the geometry of the surface. 
In fact, the presence of automorphisms of certain orders can completely determine a K3 surface.

In \cite{Br}, building on the work of Machida and Oguiso (\cite{MO}), Oguiso and Zhang (\cite{OZ}), Vorontsov (\cite{Vorontsov}), Kondo (\cite{kondo_trivial}), and Artebani, Boisi\`erre, and Sarti (\cite{other_primes}); Brandhorst gives a complete list of K3 surfaces that are uniquely determined by a purely nonsymplectic automorphism (see Section~\ref{sec:classification}). A K3 surface on this list is identified by the pair $(n,d)$, where $n$ is the order of the nonsymplectic automorphism, and $d$ is the absolute value of the determinant of the transcendental lattice. Brandhorst finds all admissible values of $(n,d)$,\footnote{It turns out that seven pairs $(n,d)$ are missing from the classification, which we discovered during this project. See Remark~\ref{rem:missing}.} and in each instance he provides a model for the corresponding surface, either as an elliptic surface, a quartic in $\PP^2$, a double cover of a sextic in $\PP^2$, or a four-fold cover of $\PP^2$ itself.

Apart from these four types of model for a K3 surface, another method for constructing a K3 surface is as the minimal resolution of either a hypersurface in weighted projective space or of the quotient of such a hypersurface by a particular type of group action. Such a hypersurface is defined by a quasihomogeneous polynomial $W$ and a group $G$ of symmetries of $W$. 

Reid (unpublished) and Yonemura in \cite{yonemura} classified $95$ weight systems, which we will call the \emph{K3 weight systems}. These are exactly the weight systems so that if we take a quasismooth, well-formed polynomial that is quasihomogeneous with respect to one of these weight systems, then the minimal resolution of the hypersurface defined by this polynomial will be a K3 surface. 
Furthermore, given such a polynomial $W$, there is a natural subgroup $\SL_W$ of the group of diagonal symmetries of $W$, whose elements induce a symplectic action on the K3 surface we just described. If we take the quotient by $\SL_W$, the minimal resolution will again be a K3 surface, which we denote by $X_{W,\SL_W}$. 

There is a subset of quasihomogeneous polynomials known as \emph{invertible} polynomials (see Section~\ref{sec:weighted}) that play a significant role in mirror symmetry and related topics. If we take $W$ to be invertible, then $X_{W,\SL_W}$ is particularly nice, with many properties that can be described in terms of its mirror dual. Further, the group of diagonal symmetries of $W$ gives us a subgroup of $\Aut(X_{W,\SL_W})$ of purely nonsymplectic automorphisms that are quite easy to describe. One might therefore ask whether any of the surfaces of the form $X_{W,\SL_W}$ are uniquely determined by this group of purely nonsymplectic automorphisms, as in \cite{Br}. 
On the other hand, in \cite{BCP}, we learn that many of the K3 surfaces $X_{W,\SL_W}$ are isomorphic because of their common dual weights. Thus one might also wonder whether there are other isomorphisms between these surfaces that are not obvious. 
The answer to both questions turns out to be quite satisfying, and somewhat surprising. 

\begin{theorem}\label{thm:main}
    Let $W$ be an invertible polynomial that is quasihomogeneous with respect to one of the $95$ K3 weight systems of Reid--Yonemura. Then $X_{W,\SL_W}$ is one of the (unique) K3 surfaces determined by a purely nonsymplectic automorphism. 
    
    Conversely, each K3 surface uniquely determined by a purely nonsymplectic automorphism of finite order (as listed in Table~\ref{tab:brandlist}) can be realized as $X_{W,\SL_W}$ for some invertible polynomial $W$. 
\end{theorem}

In other words, every K3 surface that is uniquely determined by a purely nonsymplectic automorphism (as described in \cite{Br}) is one of these surfaces $X_{W,\SL_W},$ and these are exactly the K3 surfaces uniquely determined by a purely nonsymplectic automorphism. Whereas previous results needed several different constructions to realize each of these K3 surfaces, this theorem unifies them all under one framework.  

The proof of Theorem~\ref{thm:main} is essentially two steps. Given an invertible polynomial $W$, in order to show $X_{W,\SL_W}$ is uniquely determined by a purely nonsymplectic automorphism, 
we show that it satisfies the three conditions given in \cite[Theorem 5.9]{Br} (see Section~\ref{sec:classification} for the details). This will be done in Section~\ref{sec:firsthalf}. 

For the second assertion, in order to show that each surface in \cite{Br} is one of the surfaces $X_{W,\SL_W}$, we find one example for each choice of $(n,d)$. This boils down to computing the determinant $d$ of each transcendental lattice $T_{X_{W,\SL_W}}$, which is done in Section~\ref{sec:secondhalf}. We have opted for brevity, going only into enough detail so that the interested reader can easily reproduce the calculations. Most of the computations follow the same pattern, which we will describe. When a K3 surface deviates from this pattern, we will give more detail. For completeness, we have computed $(n,d)$ for every K3 surface of the form $X_{W,\SL_W}$, and the results are listed in Tables~\ref{tab:weight-systems} and \ref{tab:weight-systems2} in Appendix~\ref{sec:allpolylist}. 

Interestingly, for $\varphi(n)>11$ Brandhorst also classified each purely nonsymplectic automorphism of order $n$ (see \cite[Table~3]{Br}. Furthermore, in \cite{BrH}, Brandhorst and Hofmann classified every finite group action on a K3 surface, including the action of any purely nonsymplectic automorphism of finite order. This information is stored in the dataset \cite{BrHdata}. Although this is beyond the scope of this article, it would be interesting to determine which of these automorphisms are represented and whether we can discover each of the automorphisms using our methods. 

This project begun as a Master's thesis for Elizabeth Melville, where she completed part of the classification (see \cite{melville}). The study of finite order automorphisms and their relationship with the fixed topology has been conducted by many authors, for many values of $n$. For $n$ a power of 2, refer to \cite{order_eight}, \cite{order16}, \cite{ACV}, \cite{order4}, \cite{dillies16}, \cite{Schutt2010}, \cite{order32}. 
For $n$ prime not equal to 2, refer to \cite{order_three},  \cite{other_primes}, \cite{OZ11}, \cite{Taki}. Composite values of $n$ are addressed in 
\cite{BCRSZ} and \cite{order_six}.
Other authors use these classifications to prove results on mirror symmetry (see for example \cite{ABS}, \cite{BCP}, \cite{ChK}, \cite{CLPS}, \cite{CP}, \cite{FPS}, \cite{kelly}, \cite{automorphy}). 
Several authors also deal with automorphisms in the setting of moduli of K3 surfaces (see both \cite{AEH} and \cite{LSY}). 

\subsection{Acknowledgments} We would like to thank Brigham Young University, especially for its support of undergraduate research. K. Markham was generously supported as an undergraduate during this project by donations to the math department at BYU. This project was completed partially while the third author was in residence at the Institute for Computational and Experimental Research in Mathematics (ICERM) in Providence, RI, during the Computations on K3 Surfaces and Related Varieties semester program, and so was supported by the National Science Foundation under Grant No.\ DMS-2424556. We would like to thank ICERM for such a stimulating environment. 

We also acknowledge the limited use of AI models during the research of this project. In particular, ChatGPT helped us discover a method for computing eigenvalues in one difficult case and was useful in checking our calculations. Claude was helpful in creating and formatting many of our figures and tables. 

\section{Background}\label{sec:background}

\subsection{K3 surfaces and automorphisms}\label{automorphs}
A \emph{K3 surface} is a closed, compact, complex surface with trivial canonical bundle that is simply connected. The last two conditions are equivalent to $\Omega_{X}^2=0$ and $H^{1}(X,\mathcal{O}_{X})= 0$. It is well known that all K3 surfaces are diffeomorphic. 

Furthermore, given a K3 surface $X$, the odd cohomology vanishes, and for the even cohomology, $H^0(X,\ZZ)\cong H^4(X,\ZZ)\cong \ZZ$ and $H^2(X;\ZZ)$ is a free abelian group of rank $22$. The Hodge structure of every K3 surface is given by $h^{2,2}(X)=h^{0,0}(X)=h^{2,0}(X)=h^{0,2}(X)=1$, and $h^{1,1}(X)=20$ as depicted in the following diamond. 

\begin{center}
\begin{tikzcd}[row sep=1pt, column sep=3pt]
  &   & 1  &   &   \\
  & 0 &    & 0 &   \\
1 &   & 20 &   & 1 \\
  & 0 &    & 0 &   \\
  &   & 1  &   &
\end{tikzcd}
\end{center}

Since the canonical bundle is trivial and $h^{2,0}(X)=1$, every K3 surface $X$ possesses a non-vanishing $2$-form $\omega$ generating $H^{2,0}(X)$. Thus, if $f$ is an automorphism of $X$, we get an action on $\omega$ via the pullback $f^*\omega=\lambda_f\omega$. 
If $\lambda_f=1$, we say $f$ is \emph{symplectic}; otherwise $f$ is \emph{nonsymplectic}. If $f$ has order $n>1$, and $\lambda_f$ is a primitive $n$-th root of unity, then $f$ is called \emph{purely nonsymplectic of order $n$}. 

Given any subgroup $G\subseteq \Aut(X)$, its action on $H^{2,0}(X)$ gives us a character of $G$, which in turn gives rise to the following exact sequence (see \cite[Chapter 15]{huybrechtsK3}):
\begin{equation}\label{eq:shortexact}
1\to G_{sym}\to G \to \mu_m\to 1.     
\end{equation}

Here $G_{sym}$ is the subgroup of symplectic automorphisms in $G$, and $\mu_m$ is a cyclic group of order $m$. 

\subsection{Integral Lattices}\label{sec:lattices}

In many ways, the study of K3 surfaces is closely tied to the study of even integral lattices, in the sense of Nikulin (see \cite{nikulin}), which we now describe.

An \emph{integral lattice} is a free abelian group $L$ together with a nondegenerate symmetric bilinear form $B:L\times L\to \ZZ$. We say $L$ is \emph{even} if 
$B(x,x)\in 2\ZZ$ for every $x\in L$. 
The \emph{discriminant} of a lattice, which we denote by $\det L$, is the determinant of the corresponding Gram matrix. A lattice is called \emph{unimodular} if its discriminant is $\pm1$.

The \emph{signature} $(\iota_+, \iota_-)$ of a lattice is the signature of the corresponding bilinear form, which counts the number of positive and negative eigenvalues (over $\RR$) of the bilinear form. The form being nondegenerate ensures that none of the eigenvalues are zero. Most of the lattices in our work will be \emph{hyperbolic}, i.e.\ they have signature $(1,t)$ for some $t>0$.

Suppose $L\subseteq L'$. We say $L$ is a \emph{primitive sublattice} of $L'$ if $L'/L$ is free abelian. On the other hand, if $L'/L$ is torsion, then we say that $L'$ is an \emph{overlattice} of $L$. 

Given a lattice $L$, we can embed $L\hookrightarrow L^*:=\Hom_\ZZ(L,\ZZ)$ via the bilinear form, i.e.\ $x\mapsto B(x,\cdot)$. The quotient $A_L:=L^*/L$ is a finite abelian group of order $|\det B|$. Furthermore, if $L$ is even, then $B$ induces a finite quadratic form $q_L:A_L\to \QQ/2\ZZ$ called the \emph{discriminant quadratic form}. 

One important fact we rely on heavily:
\begin{theorem}[cf.\ \cite{nikulin}]\label{thm:orthogonal}
    If $M$ and $K$ are orthogonal lattices (in some unimodular lattice), then $q_M=-q_K$. 
\end{theorem}

There is another characterization of primitive embeddings via discriminant forms. Given a primitive embedding $M\hookrightarrow L$, then $M^\perp$ is also primitively embedded, and $L$ is an overlattice of $M\oplus M^\perp$. In contrast to Theorem~\ref{thm:orthogonal}, $L$ need not be unimodular.  
A \emph{glue map} is an isomorphism $\phi:G_M \rightarrow G_{M^\perp}$ defined on subgroups $G_M\subseteq A_M$ and $G_{M^\perp}\subseteq A_{M^\perp}$
satisfying $q_M = -q_{M^\perp}\circ \phi$ on $G_M$. There is a one-to-one correspondence (see \cite{Br})
$$
\Big\{ \text{Primitive embeddings }M\subseteq L \Big\} \leftrightarrow \Big\{ \text{Glue maps } \phi:G_M \rightarrow G_{M^\perp}\Big\}
$$
with $G_M\cong G_{M^\perp}\cong L/(M\oplus M^{\perp})$. The following lemma will come in handy for us later, when computing the determinant of certain lattices. 

\begin{lemma}[cf.\ \cite{Br}]\label{lem:glue}
Let $M\subseteq L$ be a primitive embedding. There there is a surjection $A_L\to A_M/G_M$.
     Furthermore, $|A_M/G_M|\cdot |A_{M^\perp}/G_{M^\perp}|=\det L$.
\end{lemma}

There is a special class of lattices that we will depend on heavily. We say an integral lattice is \emph{$p$-elementary} if $A_L\cong(\ZZ/p\ZZ)^a$ for some prime $p$ and for some $a\geq 0$. 
It can be difficult to determine whether two lattices are isomorphic, but for $p$-elementary lattices this becomes quite easy because of the following theorem. 

\begin{theorem}[cf.\ \cite{RS}]
    An even, hyperbolic, $p$-elementary lattice of rank $r$ for $p\neq 2$ and $r\geq 3$ is uniquely determined by the integer $a$. 

An even, hyperbolic 2-elementary lattice is determined by $r,a$ and a third invariant $\delta\in \{0,1\}$. 
\end{theorem}
In other words, we can determine a $p$-elementary lattice by computing its invariants. 
The invariant $\delta$ is defined to be $0$ if $q_L(x)\in \ZZ$ for all $x\in A_L$ and is equal to $1$ otherwise. We will discuss these invariants more later. 

We will first need to define several important lattices related to K3 surfaces. Given a K3 surface $X$, the second cohomology group $H^2(X;\ZZ)$ under the intersection pairing is a unimodular lattice of signature $(3,19)$. As such $H^2(X;\ZZ)\cong U^3\oplus (E_8)^2$, often referred to as the K3 lattice. All of the lattices we discuss will be sublattices of this lattice. 

Given a variety $X$, the \emph{Picard group} is defined as the group of line bundles on $X$ up to rational equivalence. The \emph{N\'{e}ron--Severi group} is the group of line bundles modulo linear equivalence. On a K3 surface, these two groups coincide, and so we denote this group by $\NS(X)$. Furthermore, because of the Lefschetz Theorem \cite{solomon} on $(1,1)$-classes, for a K3 surface $X$, we have 
\[
\NS(X)= H^{1,1}(X)\cap H^2(X;\ZZ).
\]
For a projective K3 surface, $\NS(X)$ is in fact a primitive sublattice of $H^2(X;\ZZ)$ of signature $(1,t)$ for some $t\geq 0$. 
The rank of the N\'{e}ron--Severi lattice is called the \emph{Picard number}.  

The \emph{transcendental lattice} is the smallest sublattice of $H^2(X;\ZZ)$ whose complexification contains $\omega$. In fact, we have
$$
T(X)=\NS(X)^\perp
$$
inside of $H^2(X;\ZZ)$. In particular, $\NS(X)$ contains the algebraic curves on $X$, and $T(X)$ is the lattice of transcendental cycles. 

By Theorem~\ref{thm:orthogonal}, the discriminant quadratic forms satisfy
$$
q_{T(X)}=-q_{\NS(X)}.
$$
Thus $\NS(X)$ and $T(X)$ have the same discriminant, which we denote by $d=|\det T(X)|=|\det\NS(X)|$. This number $d$ is one of the invariants that we will use to determine our K3 surfaces. 

Following notation from \cite{other_primes}, we define algebraic and geometric invariants of a purely nonsymplectic automorphism, and show that either of these two sets of invariants may be obtained from the other. 
Let $f$ be a purely nonsymplectic automorphism of order $n$. Then the invariant lattice 
$$
S(f)=\{x\in H^2(X;\ZZ)\mid f^*x=x\}
$$
is a primitive sublattice of $\NS(X)$. Let $T(f)=S(f)^\perp$. 
We have need of the following theorem: 

\begin{theorem}[cf.\ \cite{other_primes}]\label{thm:other}
Let $X$ be a K3 surface and $f$ a nonsymplectic automorphism of $X$ of prime order. Then:
\begin{enumerate}
\item $S(f)\subseteq\NS(X)$, and $T(X)\subseteq T(f)$;
\item $T(f)$ and $T(X)$ are free $\ZZ[\zeta_p]$-modules via the action of $f^*$;
\item $S(f)$ and $T(f)$ are $p$-elementary lattices and $A_{S(f)}\cong A_{T(f)}\cong (\ZZ/p\ZZ)^a$ with 
$$
a\leq \frac{\rank T(f)}{p-1}. 
$$
\end{enumerate}
\end{theorem}

The algebraic invariants consists of the rank $r$ and the length $a$ of the invariant lattice $S(f)$. As we have seen, $S(f)$ is $p$-elementary and $r$ and $a$ uniquely determine $S(f)$. 

The geometric invariants describe the fixed locus of $f$, as classified by the following theorem: 

\begin{theorem}[cf.\ Lemma 2.2 in \cite{other_primes}]\label{thm:fixedlocus}
The fixed locus of $f$ is either empty, the disjoint union of two elliptic curves, a finite set of isolated points, or the disjoint union of curves and points of the form
$$
C\sqcup R_1\sqcup\dots\sqcup R_k\sqcup \{p_1,\dots,p_N\}
$$
where $C$ is a smooth curve of genus $g\geq 0$, $R_i$ is a smooth rational curve and $p_i$ is an isolated point. 
\end{theorem}

We can recover the invariants $r$ and $a$ from the topological invariants $(g,k,N)$ of Theorem~\ref{thm:fixedlocus}. The exact relationship depends on the order of $f$. We proceed by describing this relationship for each choice of $p$. In every case, we note the convention that if $g=0$, then $C$ is a rational curve, so there are in fact $k+1$ rational curves in the fixed locus, $C, R_1, \dots, R_k$. 

For $p=2$, we begin with a theorem from \cite{nikulin2}, detailing the fixed locus of a nonsymplectic involution. 

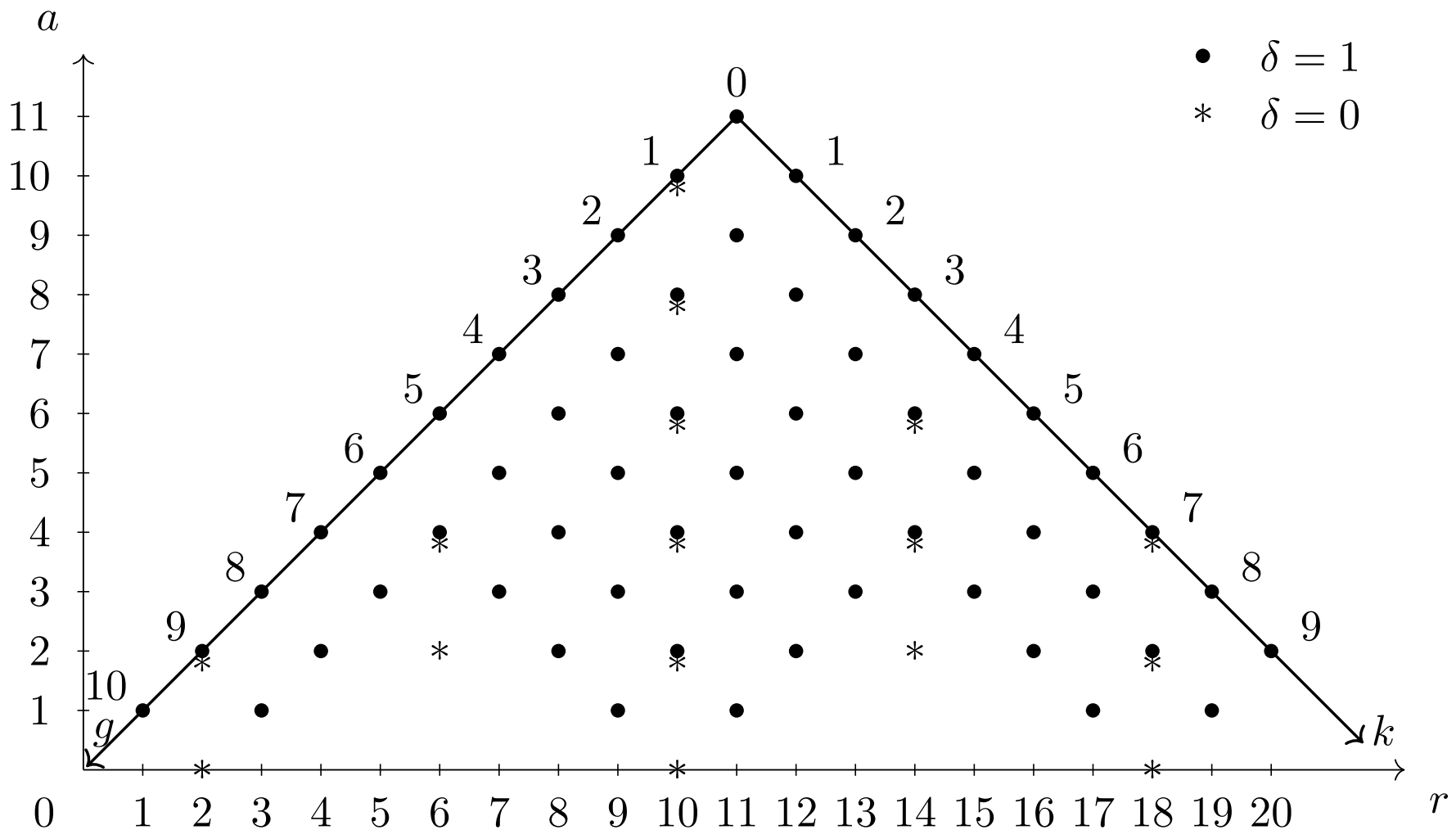
\begin{figure}[h]
    \centering
\begin{tikzpicture}[
    x=0.48cm,
    y=0.48cm,
    every node/.style={font=\normalsize},
  ]

  \draw[->,line width=0.35pt] (0,0) -- (22.25,0);
  \draw[->,line width=0.35pt] (0,0) -- (0,12.05);

  \foreach \r in {1,...,20} {
    \draw[line width=0.3pt] (\r,-0.10) -- (\r,0.10);
    \node[below=3pt] at (\r,0) {$\r$};
  }
  \foreach \a in {1,...,11} {
    \draw[line width=0.3pt] (-0.10,\a) -- (0.10,\a);
    \node[left=4pt] at (0,\a) {$\a$};
  }
  \node[below left=3pt] at (0,0) {$0$};
  \node[above left=2pt] at (0,12.05) {$a$};
  \node[below right=2pt] at (22.25,0) {$r$};

  \draw[->,line width=0.65pt]
    (11,11) -- (0.05,0.05);
  \draw[->,line width=0.65pt]
    (11,11) -- (21.55,0.45);

  \node at (11,11.58) {$0$};
  \foreach \n/\r in {1/10,2/9,3/8,4/7,5/6,6/5,7/4,8/3,9/2,10/1} {
    \node[anchor=east] at (\r,\r+0.42) {$\n$};
  }
  \foreach \n/\r in {1/12,2/13,3/14,4/15,5/16,6/17,7/18,8/19,9/20} {
    \node[anchor=west] at (\r+0.23,22-\r+0.42) {$\n$};
  }

  \node[anchor=west] at (-0.1,0.62) {$g$};
  \node[anchor=west] at (21.43,0.67) {$k$};

  \foreach \r/\a in {
      1/1,3/3,4/4,5/5,6/6,7/7,8/8,9/9,10/10, 11/11,
      12/10,13/9,14/8,15/7,16/6,17/5,19/3,20/2
    } {
    \fill (\r,\a) circle (1.65pt);
  }

  \foreach \r/\a in {
      3/1,9/1,11/1,17/1,19/1,
      4/2,8/2,12/2,16/2,
      5/3,7/3,9/3,11/3,13/3,15/3,17/3,
      8/4,12/4,16/4,
      7/5,9/5,11/5,13/5, 15/5,
      8/6,10/6, 12/6, 14/6, 
      9/7,11/7,13/7, 10/8, 12/8,
      11/9, 2/2,10/2,18/2,6/4,10/4,14/4,18/4
    } {
    \fill (\r,\a) circle (1.65pt);
  }

  \foreach \r/\a in {
      2/1.8,6/2,10/1.8,14/2,18/1.8,
      6/3.8,10/3.8,14/3.8,18/3.8,
      10/5.8,14/5.8,
      10/7.8,10/9.8, 10/0, 2/0, 18/0
    } {
    \node[inner sep=0pt] at (\r,\a) {$\ast$};
  }

  \fill (18.85,12.02) circle (1.65pt);
  \node[anchor=west] at (19.55,12.02) {$\delta=1$};
  \node[inner sep=0pt] at (18.85,11.05) {$\ast$};
  \node[anchor=west] at (19.55,11.05) {$\delta=0$};

\end{tikzpicture}
\caption{Nikulin's classification of invariant lattices for nonsymplectic involutions.}
\label{fig:2elementary}
\end{figure}

\begin{theorem}[cf.\ Theorem 4.2.2 in \cite{nikulin2}]\label{thm:fixedpoints}
    The fixed locus of a non-symplectic involution on a K3 surface is 
    \begin{itemize}
        \item empty if $r=10$, $a=10$ and $\delta=0$;
        \item the disjoint union of two elliptic curves if $r=10$, $a=8$, and $\delta=0$; 
        \item the disjoint union of a curve of genus $g$ and $k$ rational curves, where
        \[
        g=(22-r-a)/2 \quad k=(r-a)/2.
        \]
    \end{itemize}
\end{theorem}
In Figure~\ref{fig:2elementary} we depict the final case of Theorem~\ref{thm:fixedpoints}.

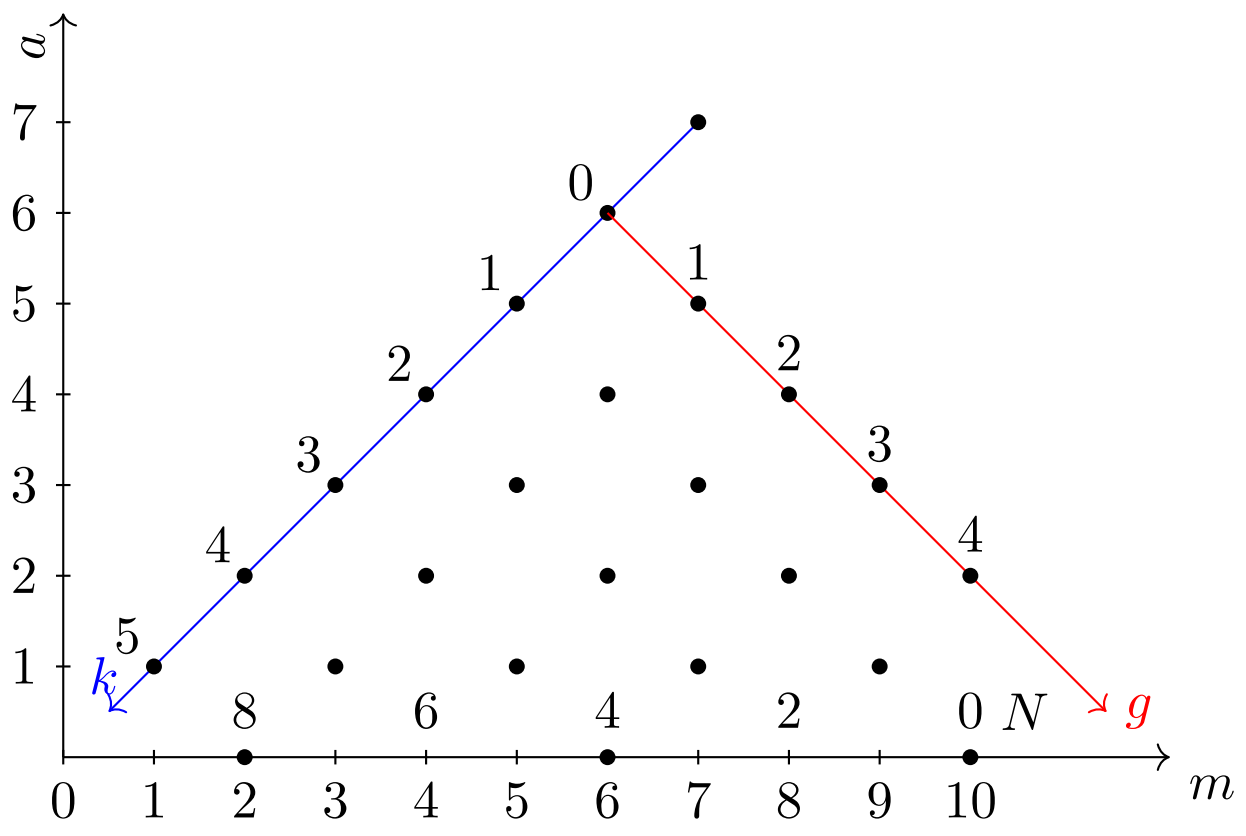
\begin{figure}[h]
    \centering
   \begin{tikzpicture}[scale=0.6,
    dot/.style={circle, fill, inner sep=0pt, minimum size=3pt}]

  \draw[->] (0,0) -- (12.2,0) node[below right] {$m$};
  \draw[->] (0,0) -- (0,8.2)  node[above left, rotate=90] {$a$};

  \foreach \x in {0,...,10}
    \draw (\x,0.08) -- (\x,-0.08) node[below] {$\x$};
  \foreach \y in {1,...,7}
    \draw (0.08,\y) -- (-0.08,\y) node[left] {$\y$};

  \draw[blue, ->] (7,7) -- (0.5,0.5);
  \node[blue, anchor=west] at (0.08,0.9) {$k$};
  \foreach \p in {1,...,7}
    \node[dot] at (\p,\p) {};
  \foreach \p/\lbl in {1/5, 2/4, 3/3, 4/2, 5/1, 6/0}
    \node[above left=-1pt] at (\p,\p) {$\lbl$};

  \draw[red, ->] (6,6) -- (11.5,0.5) node[right] {$g$};
  \foreach \p/\lbl in {7/1, 8/2, 9/3, 10/4} {
    \node[dot] at (\p,12-\p) {};
    \node[above=1pt] at (\p,12-\p) {$\lbl$};
  }

  \foreach \pt in {(6,4),
                   (5,3),(7,3),
                   (4,2),(6,2),(8,2),
                   (3,1),(5,1),(7,1),(9,1)}
    \node[dot] at \pt {};

  \foreach \x in {2,6,10}
    \node[dot] at (\x,0) {};
  \foreach \x/\lbl in {2/8, 4/6, 6/4, 8/2, 10/0}
    \node[above=2pt] at (\x,0) {$\lbl$};
  \node[] at (10.6,0.5) {$N$};


\end{tikzpicture}
    \caption{Relationship between topological invariants $g,k,N$ and lattice invariants $r$, $a$ for $p=3$.}
    \label{fig:order3}
\end{figure}

For $p=3$, the fixed locus is either a finite set of points, or a union of disjoint curves and isolated points as in Theorem~\ref{thm:other}. The relationship between the invariants $g,k,N$ and the invariants $r,a$ for $p=3$ is depicted in Figure~\ref{fig:order3}. The diagram is organized by $m=\rank T(f)/2$ in order to emphasize a certain symmetry. We can recover $r$ by $r=22-2m$. In the diagram, the dot with $g=0$, $k=-1$, $N=3$ represents the situation when the fixed locus is the union of only three isolated points. The invariants are related by the equations $g=(m-a)/2$ and $k=6-(m+a)/2$, and $N=10-m.$

In \cite{other_primes}, from $p=5$ onward, the isolated points are grouped into types, depending on the action of $f$ locally on $X$. This finer distinction is not necessary for our purposes, so we will just give a total count of isolated points. The relation between the triples $(g, k, N)$ and $(r,a)$ are given in Table~\ref{tab:order5} for $p=5$, Table~\ref{tab:order7} for $p=7$, and Table~\ref{tab:order11} for $p=11$. The dashes in these tables indicate that there are no fixed curves (note this is different than having a fixed curve of genus $0$).

\begin{table}[]

    \begin{tabular}{c|c|c||c|c}
        $g$ & $k$  & $N$ & $r$ & $a$ \\
        \hline
        - & - & 4 & 6 & 6 \\
        0 & 0 & 7 & 10 & 3 \\
        0 & 1 & 10 & 14 & 2 \\
        0 & 2 & 13 & 18 & 1 \\
        1 & 0 & 4 & 6 & 2 \\
        1 & 1 & 7 & 10 & 1\\
        2 & 0 & 1 & 2 & 1
    \end{tabular}
    \caption{Relationship between topological invariants $g,k,N$ and lattice invariants $r,a$ for $p=5$.}
    \label{tab:order5}
\end{table}

\begin{table}[]

    \begin{tabular}{c|c|c||c|c}
        $g$ & $k$  & $N$ & $r$ & $a$ \\
        \hline
        - & - & 3 & 4 & 3 \\
        0 & 0 & 8 & 10 & 2 \\
        0 & 1 & 13 & 16 & 1\\
        1 & 0 & 3 & 4 & 1 \\
        1 & 1 & 8 & 10 & 0 
    \end{tabular}
    \caption{Relationship between topological invariants $g,k,N$ and lattice invariants $r,a$ for $p=7$.}
    \label{tab:order7}
\end{table}

\begin{table}[]

    \begin{tabular}{c|c|c||c|c}
    $g$ & $k$  & $N$ & $r$ & $a$ \\
        \hline
        - & - & 2 & 2 & 2 \\
        0 & 0 & 11 & 12 & 1\\
        1 & 0 & 2 & 2 & 0 
    \end{tabular}
    \caption{Relationship between topological invariants $g,k,N$ and lattice invariants $r,a$ for $p=11$.}
    \label{tab:order11}
\end{table}

Finally, in case $p\in \{13, 17, 19\}$, in \cite[Theorem~8.4]{other_primes} it has been proved that there is a unique K3 surface (up to isomorphism) with a nonsymplectic automorphism of order $p$. In each case, the fixed locus is a disjoint union of $N$ isolated points and $k$ rational curves, as given in Table~\ref{tab:order13}.

\begin{table}[]
    \centering
    \begin{tabular}{c||c|c||c|c}
    $p$ & $k$ & $N$ & $r$ & $a$ \\
        \hline
    13 & 1 & 9 & 10 & 1 \\
    17 & 0 & 7 & 6 & 1 \\
    19 & 0 & 5 & 4 & 1 \\
    \end{tabular}
    \caption{Relationship between invariants $k,N$ and $r,a$ for $p=13,17,19$. Here there are no fixed curves of higher genus.}
    \label{tab:order13}
\end{table}

We end this discussion with a tool for computing the genus of certain curves on our K3 surfaces. 
\begin{theorem}[cf.\ \cite{fletcher}]\label{thm:genus}
For a quasismooth weighted plane curve $C\subseteq \mathbb{P}(w_1, w_2, w_3)$ of (weighted) degree $d$, its genus $g(C)$ is given by
\[
g(C)=\frac{1}{2}\left(\frac{d^2}{w_1w_2w_3}-d\sum_{i> j\geq1} \frac{\gcd(w_i, w_j)}{w_iw_j} + \sum_{i=1}^3\frac{\gcd(w_i,d)}{w_i}-1\right).
\]
\end{theorem}

\subsection{K3 Surfaces via weighted projective space}\label{sec:weighted}

We now introduce the setting for constructing the K3 surfaces we consider in the current article. 
Many of the definitions are valid in higher dimensions. 

\begin{definition}
Let $(w_1, w_2, w_3, w_4)$ be a tuple of positive integers satisfying $\gcd(w_1,\dots,w_4)=1$. Weighted projective space is defined as 
\[
\PP(w_1, w_2, w_3, w_4)=(\CC^4\smallsetminus \{0\})/\CC^*
\]
where 
$\lambda(x,y,z,w):=(\lambda^{w_1}x,\lambda^{w_2}y,\lambda^{w_3}z,\lambda^{w_4}w)$ for each $\lambda\in \CC^*$.
\end{definition}

This will be the \emph{ambient space}. We say $\PP(w_1,w_2,w_3,w_4)$ is \emph{well-formed} if $\gcd(w_i,w_j,w_k)=1$ for any choice of three distinct weights (see \cite{fletcher}). In order to define hypersurfaces in weighted projective space, we need a special type of polynomial. 

\begin{definition}
    We call a polynomial $W(x,y,z,w)\in \CC[x,y,z,w]$ \emph{quasihomogeneous} with respect to the weight system $(w_1,w_2,w_3,w_4;D)$ if $W(\lambda^{w_1}x,\lambda^{w_2}y,\lambda^{w_3}z,\lambda^{w_4}w)=\lambda^D W(x,y,z,w)$ for any $\lambda\in \CC^*$.
    We say a quasihomogeneous polynomial is \emph{nondegenerate} if it has an isolated singularity at the origin and if the weights are uniquely determined. Finally, a polynomial is \emph{invertible} if it is quasihomogenous, nondegenerate, and has the same number of monomials as variables.
\end{definition}

In particular, the zero locus of a quasihomogeneous polynomial is well-defined in the corresponding weighted projective space. Furthermore, if $W$ is nondegenerate, then the hypersurface $Y_W:=\{W=0\}$ of degree $D$ in $\PP(w_1,w_2,w_3,w_4)$ is quasismooth. We say $Y_W$ is well-formed if in addition $\PP(w_1,w_2,w_3,w_4)$ is well-formed, and $Y_W$ contains only isolated singularties from the ambient space.

There is a classification theorem of invertible polynomials given in \cite{KrSk}. Indeed, a polynomial is invertible if and only if it can be written as a Thom--Sebastiani sum of the following atomic types: 
\begin{itemize}
    \item Fermat: $x^a$; $\label{Fermat-general}$
    \item Chain: $x_1^{a_1}x_2+x_2^{a_2}x_3+\dots + x_m^{a_m}$;  $\label{Chain-general}$
    \item Loop: $x_1^{a_1}x_2 + x_2^{a_2}x_3 + \cdots + x_m^{a_m}x_1$. $\label{Loops}$
\end{itemize}
This requires $a_i\geq 2$ for all exponents. 

In our construction, we also require a group $G$ of symmetries of $W$. 
The maximal group of diagonal symmetries of $W$ is the group 
\[
G_W\colon=\{(\lambda_1,\lambda_2,\lambda_3, \lambda_4)\in(\CC^*)^4\colon W(\lambda_1x,\lambda_2y,\lambda_3z, \lambda_4w)=W(x,y,z,w)\}.
\]
One can easily show that if $(\lambda_1,\lambda_2,\lambda_3, \lambda_4)\in G_W$, then each of the $\lambda_i$ is a root of unity. Define $\mathbf{e}(q):=e^{2\pi iq}$, then we can consider each element of $G_W$ as a tuple of rational numbers via
\[
(\lambda_1,\lambda_2,\lambda_3, \lambda_4) \leftrightarrow (g_1,g_2,g_3,g_4)
\]
where $g_i\in \QQ/\ZZ$ and $\lambda_i=\mathbf{e}(g_i)$. 
In the remainder of this article, we will use this additive notation for elements of $G_W$, i.e.\ we will represent elements of $G_W$ as tuples of fractions. 

Given an invertible polynomial $W$, we can define the \emph{exponent matrix} $A_W=(a_{ij})$ where
\[
W=\sum_{i=1}^4 \prod_{j=1}^4 x_i^{a_{ij}}.
\]
In words, the rows of $A_W$ are given by the exponents of the variables of each term. In particular, $A_W$ is square, integer-valued, and invertible. Further, $G_W$ is generated by the columns of $A_W^{-1}$, and $|G_W|=|\det A_W|$. 

There is a special element $j_W\in G_W$ called the \emph{exponential grading operator}. This is defined (additively) as 
\[
j_W=\left(\frac{w_1}{D}, \frac{w_2}{D}, \frac{w_3}{D}, \frac{w_4}{D}\right).
\]
We denote by $J_W\subseteq G_W$ the cyclic subgroup generated by $j_W$. Its order is given by $|J_W|=\deg W=D$. 

There is one more important subgroup that we wish to introduce. Let $\SL_W:=G_W\cap \SL_4(\CC)$ (treating elements of $G_W$ as diagonal matrices over $\CC$). Written additively, we see $(g_1,g_2,g_3,g_4)\in \SL_W$ if and only if $\sum_{i=1}^4 g_i\in \ZZ$.

As mentioned in the introduction, Reid (unpublished) and Yonemura in \cite{yonemura} classified 95 K3 weight systems. If $(w_1,w_2,w_3,w_4;D)$ is one of the 95 weight systems, then $\sum_{i} w_i=D$, so for any quasihomogeneous polynomial for any of these weight systems, we have $J_W\subseteq \SL_W\subseteq G_W$.
If we take an invertible polynomial $W$ that is quasihomogeneous with respect to one of the 95 K3 weight systems, together with a group $G$ satisfying $J_W\subseteq G\subseteq \SL_W$, we can form a K3-surface $X_{W,G}$ as follows:  

As before, let $Y_W\subseteq \PP(w_1,w_2,w_3,w_4)$ denote the hypersurface defined by $W$. One can check that $Y_W$ is quasismooth and well-formed (see for example \cite[Theorem 1.3.10]{fletcher}). By \cite[Theorem~1.12]{CG}, the minimal resolution $X_W$ of $Y_W$ is a K3 surface.   

Each element of $G_W$ induces an action on $X_W$. Since $G\subseteq \SL_W$, the group $\overline{G}:=G/J_W$ acts by a symplectic action on $X_W$, preserving the volume form (see \cite[Proposition~2.3]{ABS}). After taking the quotient, we can define 
\[
X_{W,G} :=\widetilde{X_W/\overline{G}}.
\]
as the minimal resolution. 
This is a K3 surface. In particular, if $G=J_W$, then $X_{W,G}\cong X_W$. We are particularly interested in the K3 surfaces $X_{W,\SL_W}$. 

Finally, let us mention that any element $g=(g_1,g_2,g_3,g_4)\in G_W/G$ with $g_i\in \QQ/\ZZ$ will induce an action on $X_{W,G}$, and therefore on the volume form $\omega$. As we briefly just mentioned, in \cite[Proposition~2.3]{ABS}, we learn that the action of $g$ on $\omega$ is 
\[
g\cdot \omega=\mathbf{e}\left(\sum g_i\right)\omega.
\]
In particular, the nonsymplectic elements of $G_W/G$ are exactly those that do not lie in $\SL_W$. 

\subsection{Duals and Automorphisms}\label{sec:dual}
An additional tool we will use is BHK mirror symmetry, first studied in the setting of LG models and quantum singularity theory. 

Given a pair $(W,G)$, as defined in the previous section with $W$ invertible, BHK mirror symmetry defines a dual pair $(W^T,G^T)$, so that the LG A-model given by the pair $(W,G)$ is equivalent to the LG B-model defined by the pair $(W^T,G^T)$. For our purposes, we will only need to know the rule defining $(W^T,G^T)$. 

To define $W^T$, we start with the exponent matrix $A_W$. Recall that this matrix reports the exponents of $W$, with rows representing the monomials of $W$ and columns representing the variables.

The polynomial $W^T$ is defined as the polynomial whose exponent matrix is $A_W^T$. It is immediate to see that this operation will preserve the atomic types, but it ``turns around'' the loops and chains. For example, if $W=x^2+y^3z+z^5+w^{30}$ with weight system $(15, 8, 6, 1;30)$ then we have $W^T=x^2+y^3+yz^5+w^{30}$ with weight system $(15, 10, 4, 1;30)$. 

The dual group is defined (additively) as follows (see \cite{krawitz}, \cite{KP}): 
\[
G^T:=\{ h\in G_{W^T} \mid hA_W g^T\in \ZZ \text{ for all }g\in G\}.
\]
In practice, we can determine $G^T$ using the following properties:
\begin{enumerate}
\item $(G^T)^T=G$;
\item $(J_W)^T=\SL_{W^T}$ and $(\SL_W)^T = J_{W^T}$;
\item $G_W^T$ is trivial;
\item If $G_1\subseteq G_2$, then $G_2^T\subseteq G_1^T$ and $G_2/G_1\cong G_1^T/G_2^T$. 
\end{enumerate}

From the classification of invertible polynomials, we know that if $W$ is invertible, then $W^T$ is also invertible. Perhaps the most remarkable fact is that if $W$ is quasihomogeneous with respect to one of the $95$ weight systems, then so is $W^T$. In particular, $W^T$ is quasismooth and well-formed. Furthermore, we see that $(\SL_W)^T=J_{W^T}$. 

There are two important results related to BHK mirror symmetry that we will use. First, we have the following theorem from \cite{LO}, telling us the rank of the Picard lattice of $X_{W,\SL_W}$. The result is for an \emph{adequate} pair $(W,G)$, which for our purposes means quasismooth and well-formed. Although the authors find a nice formula for any characteristic, we are only concerned with characteristic $0$. Here and elsewhere in this article, let $\varphi(n)$ denote Euler's totient function. 

\begin{theorem}[cf.\ {\cite[Theorem 8.2]{LO}}]\label{lem:picardofdual}
Let $(W,G)$ be an adequate BHK pair and $(W^T,G^T)$ its BHK mirror pair. Over an algebraically closed field of characteristic zero, the Picard number of $X_{W,G}$ is 
\[
\rank \NS(X_{W,G}) = 22-\varphi(\deg W^T).
\]
\end{theorem}

Another result that we will use is given in \cite{BCP} applying the results of \cite{kelly} and \cite{shoemaker} to K3 surfaces.

\begin{theorem}[cf.\ {\cite[Theorem 2.4]{BCP}}]\label{thm:birational}
If $W$ and $W'$ are invertible polynomials satisfying $J_{W^T}\leq G^T \leq \SL_{W^T}$ and $J_{(W')^T}\leq (G')^T \leq \SL_{(W')^T}$ with $G^T=(G')^T$, then $X_{W,G}$ and $X_{W',G'}$ are isomorphic as K3 surfaces. 
\end{theorem}

In particular, this says that $X_{W,\SL_W}$ and $X_{W',\SL_{w'}}$ are isomorphic if $W^T$ and $(W')^T$ have the same weight system. As we are trying to classify K3 surfaces up to isomorphism, this will come in handy later. 

\subsection{Classification via purely nonsymplectic automorphism}\label{sec:classification}
In \cite{MO}, Machida and Oguiso first proved that a K3 surface that had a purely nonsymplectic automorphism of order $66$, $33$, $44$, $50$, or $25$ was unique. In \cite{Vorontsov}, Vorontsov announced a theorem that did the same with K3 surfaces with purely nonsymplectic automorphism $f$, assuming $f$ acted trivially on $\NS(X)$. This result was later proved by Kondo in \cite{kondo_trivial} and Oguiso and Zhang in \cite{OZ}. Later, in \cite{other_primes}, Artebani, Sarti, and Taki gave an alternate proof of a similar result for any K3 surface that had an automorphism of order $19$, $17$, or $13$.  
In \cite{Br}, Brandhorst generalized these results, giving a complete list of K3 surfaces that are uniquely determined by having a purely nonsymplectic automorphism of finite order. This is given in the following theorem.  

As before, let $\varphi$ denote the Euler totient function and $\zeta_n=\mathbf{e}(\frac{1}{n})$ a primitive $n$-th root of unity. 
\begin{theorem}[cf.\ {\cite[Theorem 5.9]{Br}}]\label{thm:brandhorst}
Let $X$ be a K3 surface and $f$ a purely nonsymplectic automorphism of order $n$ such that $\rank T=\varphi(n)$ and $\zeta_n$ is not an eigenvalue of $f|_{\NS(X)\otimes \CC}$.

Set $d=|\det \NS(X)|$, then $X$ is determined up to isomorphism by the pair $(n,d)$. Conversely, all possible pairs $(n,d)$ are given in Table~\ref{tab:brandlist}. 
\end{theorem}

\begin{table}[h!]
    \centering
    \subfloat{\begin{tabular}[t]{c||c|c}
         $\varphi(n)>11$ & $n$ & $d$ \\
         \hline
          $20$ & $66, 33$ & $1$ \\
            & $50,25$ & $5$ \\
            & $44$ & $1$ \\
            \hline
        $18$  & $54, 27$ & $3$\\
            & $27$ & $3^3$ \\
           & $38,19$ & 19 \\
           \hline
        $16$ & $48$ & $2^2$ \\
             & $40$ & $2^4$ \\
            & $34,17$ & $17$ \\
             & $32$ & $2^2$ \\
                    && $2^4$\\
            \hline
        12  &$42,21$ & $1$\\
                    &&$7^2$ \\
            & $36$ & $1$ \\
                    && $3^4$ \\
                    && $2^63^2$\\
            &$28$ & $1$ \\
                && $2^6$ \\
            &$26,13$ & $13$ 
    \end{tabular}
    }
    \qquad 
    \subfloat{\begin{tabular}[t]{c||c|c}
         $\varphi(n)<11$ & $n$ & $d$ \\
         \hline
         $10$ & $22,11$ & 11\\
         \hline
         $8$ & $30,15$ & $5^2$\\
                    && $3^4$\\
            & $30$ & $2^8 5^2$\\
          & & $2^8 3^4$ \\
            & $24$ & $2^2$\\
                    &&$2^6$\\
                    &&$2^2 3^4$\\
                    &&$2^6 3^2$\\
            & $20$ & $2^4$\\
                    &&$2^4 5^2$\\
            &$16$ & $2^2$\\
                    &&$2^4$ \\
                    &&$2^6$\\
                    \hline
        $6$ & $18,9$ & $3$\\
                    &&$3^3$\\
            & $18$ & $2^6 3$\\
        & & $2^6 3^3$\\
             & $14,7$ & $7$\\
            & $14$ & $2^6 7$\\
            \hline
        $4$ & $12$ & $1$\\
                    &&$2^2 3^2$\\
                    &&$2^4$\\
            & $10,5$ & $5$ \\
            & $10$ & $2^4 5$\\
            & $8$ & $2^2$\\
                    &&$2^4$\\
                    \hline
        $2$ & $6,3$ & $3$\\
            & $6$ & $2^2 3$\\
            & $4$ & $2^2$
         \end{tabular}
         }
    \caption{List of $(n,d)$ sorted by $\varphi(n)$.}\label{tab:brandlist}
\end{table}
In other words, any K3 surface with purely nonsymplectic automorphism satisfying these conditions is unique up to isomorphism. 

\begin{remark}\label{rem:missing}
In Table~\ref{tab:brandlist}, if two values of $n$ appear on the same line, then they describe the same K3 surface, for example $(66,1)$ and $(33,1)$ are distinct invariants of the same K3 surface. In particular, one might notice that with the exception of $n=27$, if $n$ is odd, a K3 surfaces with purely nonsymplectic automorphism of order $n$ also has one of order $2n$. 

One might notice that there are seven pairs $(n,d)$ that don't appear in \cite[Table 2]{Br}, namely $(30, 2^8 5^2)$, $(30, 2^8 3^4)$, $(18, 2^6 3)$, $(18, 2^6 3^3)$, $(14, 2^6 7)$, $(10, 2^4 5)$, $(6, 2^2 5)$. They were mistakenly left out, but they appear in a subsequent paper \cite{BrH}, where the authors classified all possible nonsymplectic actions of a finite group on a K3 surface. From their results, one can verify that the family of K3 surfaces admitting a purely nonsymplectic automorphism with one of these seven invariants is zero dimensional and connected, giving us a unique K3 surface. In Appendix~\ref{sec:newinvariants}, we briefly provide an alternate proof that these invariants also yield unique K3 surfaces via the methods in \cite[Theorem~5.9]{Br}. This will justify our method of proof. For the K3 surfaces with one of these seven invariants, one can observe that $n=2k$ with $k$ odd, and $\zeta_n$ is not an eigenvalue of $f|_{\NS(X)\otimes \CC}$, but $\zeta_k$ is. 
\end{remark}

In the next section we outline a proof that any K3 surface of the form $X_{W,\SL_W}$ with $W$ invertible is one of these K3 surfaces with invariants listed in Table~\ref{tab:brandlist}. This is the first half of Theorem~\ref{thm:main}.

In proving Theorem~\ref{thm:brandhorst}, Brandhorst also listed a model for each of these surfaces (see \cite[Tables~2 and 3]{Br}), either as elliptic surfaces, as a quartic in $\PP^3$, as the double cover of a sextic in $\PP^2$ or as the four-fold cover of $\PP^2$ branched over a quartic. 
One might also ask whether each such surface can be realized as $X_{W,\SL_W}$ for some invertible polynomial $W$. 
The second half part of Theorem~\ref{thm:main} states that this is the case. We will demonstrate this in Section~\ref{sec:secondhalf}.

\section{Proof of Theorem~\ref{thm:main}: the First Half} \label{sec:firsthalf}

We are now in a position to prove the first claim of Theorem~\ref{thm:main}, namely that $X_{W,\SL_W}$ is uniquely determined by a purely nonsymplectic automorphism. 
Let $W$ be an invertible polynomial that is quasihomogeneous with respect to one of the 95 weight systems. As described earlier, we let $G=\SL_W$, and we construct the K3 surfaces $X_{W,\SL_W}$ as in Section~\ref{sec:weighted}. 

By Theorem~\ref{thm:brandhorst}, in order to prove a K3 surface is one of these unique ones, we must show: 
\begin{enumerate}
    \item $X$ has a purely nonsymplectic automorphism of order $n$, where $n$ is as in Table~\ref{tab:brandlist};
    \item $\rank T(X)=\varphi(n)$; and 
    \item $\zeta_n$ is not an eigenvalue of $f|_{\NS(X)\otimes \CC}$.
\end{enumerate}

The next lemma tells us about the presence of a purely nonsymplectic automorphism. 

\begin{lemma}\label{lem:nonsymplaut}
    Suppose $W$ is an invertible polynomial that is quasihomogeneous with respect to one of the $95$ weight systems. Then $X_{W,\SL_W}$ has a purely nonsymplectic automorphism of order $\deg W^T$. 
\end{lemma}

\begin{proof}
Recall that an element $g\in G_W/G$ induces an automorphism of $X_{W,G}$, and the induced automorphism is symplectic if and only if $g\in \SL_W$. 

Let $\overline{G}_W:=G_W/\SL_W$. The short exact sequnce equation~\ref{eq:shortexact} becomes 
\[
1\to \overline{G}_{sym}\to \overline{G}_W \to \mu_M \to 1.
\]
But $\overline{G}_W$ has no symplectic automorphisms, so $\overline{G}_{sym}$ is trivial. Thus $\overline{G}_W\cong \mu_M$ is cyclic. From the properties of dual groups listed in Section~\ref{sec:dual}, we also know that $|\overline{G}_W|=|G_W/\SL_W|=|J_{W^T}|=\deg W^T$. Thus $X_{W,\SL_W}$ has a purely nonsymplectic automorphism of order $\deg W^T$. 
\end{proof}

One can check that $W^T$ is also quasihomogeneous with respect to one of the $95$ weight systems. A complete list of the 382 invertible polynomials for each of the 95 weight systems is given in Tables~\ref{tab:weight-systems} and \ref{tab:weight-systems2} in Appendix~\ref{sec:allpolylist} organized by dual weights (see also \cite{yonemura}). Comparing the list with Table~\ref{tab:brandlist}, we see that $\deg W^T$ is one of the orders of purely nonsymplectic automorphism listed there. This verifies the first condition. 

The second condition is $\rank T(X)=\varphi(n)$. This is immediate by Theorem~\ref{lem:picardofdual}. 

For the remainder of this section, let us denote the automorphism of Lemma~\ref{lem:nonsymplaut} by $f$, and set $n=\det W^T$. We can normalize $f$ so that $f=(f_1,f_2,f_3,f_4)$ with $f_i\in \QQ/\ZZ$, and $\sum_{i=1}^4 f_i= \frac{1}{n}$. 

The last condition to verify is whether $\zeta_n$ is an eigenvalue of $f|_{\NS(X)\otimes \CC}$. 
When $\varphi(n)>11$, this is immediate, as we see in the following lemma.

\begin{lemma}
    If $\varphi(n)>11$, then $\zeta_n$ is not an eigenvalue of $f|_{\NS(X)\otimes \CC}$. 
\end{lemma}

\begin{proof}
    Suppose that $\zeta_n$ is an eigenvalue of $f|_{\NS(X)\otimes \CC}$. Then every primitive $n$-th root is as well, so $\rank \NS(X)\geq\varphi(n)$. But we also have $\rank \NS(X)=22-\rank T_X=22-\varphi(n)$. Putting these two facts together, we arrive at $\varphi(n)\leq 11$.
\end{proof}

However, when $\varphi(n)<11$, we have to check case by case. We make use of the following lemma.

\begin{lemma}\label{lem:invariantrank}
    If $\rank S(f^{n/p})>22-2\varphi(n)$, for some prime $p\mid n$, then $\zeta_n$ is not an eigenvalue of $f|_{\NS(X)\otimes\CC}$.  
\end{lemma}

\begin{proof}
Suppose $\zeta_n$ is an eigenvalue of $f|_{\NS(X)\otimes\CC}$. It is well-known that then every primitive $n$-th root of unity is as well. Then for any prime $p$ with $p\mid n$, each primitive $p$-th root of unity is an eigenvalue of $f^{n/p}|_{\NS(X)\otimes \CC}$ with multiplicity $k$, where $\varphi(n)=k(p-1)$. But then $T(f^{n/p})=S(f^{n/p})^\perp$ has $\rank T(f^{n/p})\geq 2\varphi(n)$. Thus $\rank S(f^{n/p})\leq 22-2\varphi(n)$.
\end{proof}

Before applying Lemma~\ref{lem:invariantrank}, we first make a reduction. 
Recall in our setting that $(\SL_W)^T=J_{W^T}$. Thus if the \emph{dual weight systems} of two polynomials $W$ and $W'$ are the same, then by Theorem~\ref{thm:birational} the two surfaces $X_{W,\SL_W}$ and $X_{W',\SL_{W'}}$ are isomorphic.
This means we can group the entire set of invertible polynomials by dual weight system, and we only need to verify the third condition for one polynomial from each group. 

In order to use Lemma~\ref{lem:invariantrank} we simply check the rank of the invariant lattice for each power of $f$ that has prime order. In all but one case, this check is sufficient. 
In fact, whenever $d=p^a$ for some prime $p$, we have $\rank \NS(X)=\rank S(f^{n/p})$, as can be verified.

For the others, when computing $d$ in Section~\ref{sec:secondhalf}, we will say which power of $f$ that Lemma~\ref{lem:invariantrank} should be applied to.

In Appendix~\ref{sec:allpolylist}, we have listed each invertible polynomial, grouped by dual weight system, and have labeled each group with $(n,d)$. For those groups without a polynomial appearing in the Tables in Section~\ref{sec:secondhalf}, the verification is left to the reader. In most cases, looking at the example with the same value of $d$ will provide a clue as to which power of $f$ should be considered. 

There is one group of polynomials for which Lemma~\ref{lem:invariantrank} is insufficient, namely the polynomials whose dual weight system is $(2,2,1,1;6)$. 
We verify that $\zeta_n$ is not an eigenvalue of $f|_{\NS(X)\otimes \CC}$ for these in the next example.

\begin{example}\label{ex:eigenvalues}
Let $W=x^2y+y^4+xz^3+w^6$, quasihomogeneous with respect to the weight system $(9,6,5,4;24)$. The dual is $W^T=x^2z+xy^4+z^3+w^6$, with dual weight system $(2,1,2,1;6)$. By renaming the variables, we can bring it to the usual form $(2,2,1,1;6)$.   

The exponent matrix and inverse are the following matrices 
\[
A_W=\begin{pmatrix}
2 & 1 & 0 & 0\\
0 & 4 & 0 & 0\\
1 & 0 & 3 & 0\\
0 & 0 & 0 & 6
\end{pmatrix}, 
\qquad 
A_W^{-1}=\begin{pmatrix}
\frac{1}{2} & -\frac{1}{8} & 0 & 0\\
0 & \frac{1}{4} & 0 & 0\\
-\frac{1}{6} & \frac{1}{24} & \frac{1}{3} & 0\\
0 & 0 & 0 & \frac{1}{6}
\end{pmatrix}.
\]

Recall the group $G_W/\SL_W$ is generated by the columns of this matrix. From Section~\ref{sec:weighted}, we can see that $|G_W|=|\det A_W|= 6\cdot 24=144$. Furthermore, $\deg W^T=|J_{W^T}|=|G_W/\SL_W|=6$, and $|J_W|=24$. So we have $|\SL_W/J_W|=1$. Hence we have $X_{W,\SL_W}=X_W$. From $\deg W^T=6$ we see that $X$ has a purely nonsymplectic automorphism of order $6$. We can take $f=(0,0,0,\frac{1}{6})$, the last column of $A_W^{-1}$.

To simplify notation, let us denote $X=X_W$ and
$Y=Y_W=\{W=0\}\subseteq \PP(9,6,5,4)$, and let $\pi:X\to Y$ be the minimal resolution. 
Now, we need to consider how the action of $f$ on $Y$ is related to the action of $f$ on $X$. Composing $\pi$ with the action of $f$ on $Y$, we have another minimal resolution $f\circ \pi:X\to Y$. Since $Y$ is a normal surface with finitely many rational singularities, by \cite[Theorem~4.1]{lipman}, the minimal resolution is unique. So we obtain an automorphism $f_X:X\to X$ so that $\pi\circ f_X=f\circ \pi$. This is the lift of the action of $f$ on $Y$ that we have been using. Hence we also denote it by $f$. 

There is an $f$-equivariant decomposition of the cohomology (see \cite{CM})
\[
H^2(X;\CC)=\pi^* H^2(Y;\CC)\oplus M_\CC
\]
where $M$ is the lattice generated by exceptional curves, and $M_\CC=M\otimes \CC$. 

The first eigenvalues we find are those on $M_\CC$. As $f$ acts on the set of exceptional curves, it will permute them in cycles. A single cycle of exceptional curves of length $k$ contributes every $k$-th root of unity as an eigenvalue, each with multiplicity one. 

To describe the resolution, notice that the point $[1:0:0:0]$ gives us an $A_8$ singularity, the point $[0:1:0:0]$, gives us an $A_4$ singularity. We get an $A_2$ singularity where $z=w=0$, and two $A_1$ singularities where $x=z=0$.

Furthermore, $f$ preserves the exceptional curves coming from the blowup of the $A_8$, the $A_4$, and the $A_2$ singularities, but it permutes the two exceptional curves from the $A_1$ singularities. Therefore we get eigenvalue 1 with multiplicity 15, and $-1$ with multiplicity 1. This takes care of $M_\CC$.

We can further decompose
\[
H^2(Y;\CC)=H^{2,0}(Y)\oplus H^{0,2}(Y)\oplus \CC\cdot h \oplus H^{1,1}(Y)_{prim}
\]
where $h$ denotes the rational hyperplane class of $\PP(w_1,w_2,w_3,w_4)$. 

We know that $H^{2,0}(Y)$ and $H^{0,2}(Y)$ contribute eigenvalues of $\zeta_n$ and $\zeta_n^{-1}$, respectively, whereas the rational hyperplane class $h$ is preserved by $f$, contributing an eigenvalue of $1$. 

To compute the remaining eigenvalues, we just need to consider $H^{1,1}(Y)_{prim}$. Let $R=\CC[x,y,z,w]/\Jac(W)$ denote the Jacobian algebra of $W$. Here $\Jac(W)$ is the ideal generated by the partial derivatives of $W$. We can give $R$ a grading via the weights of $W$. This vector space also comes with an action of $f$, given by the ``determinant action,'' namely, if we write $f=(f_1,f_2,f_3,f_4)\in (\QQ/\ZZ)^4$, then 
\[
f\cdot x^{b_1}y^{b_2}z^{b_3}w^{b_4}=\mathbf{e}\bigg(\sum_{i=1}^4(b_i+1)f_i\bigg) x^{b_1}y^{b_2}z^{b_3}w^{b_4}.
\]
Let $R_D$ denote the degree $D=\deg W^T$ part of $R$. 
By \cite{steenbrink} (see also \cite{dolgachev2} and \cite{Tu}), there is an $f$-equivariant isomorphism 
\[
H^{1,1}(Y)_{prim}\to R_D.
\]
We can choose a monomial basis for $R_D$, and each monomial will span an eigenspace. This allows us to compute the eigenvalues on the primitive part of the cohomology.

In our example, we have $R=\CC[x,y,z,w]/(2xy+z^3, x^2+4y^3, z^3, 6w^5)$, the degree $24$ polynomials are $z^4w$, $yz^2w^2$, and $y^2w^3$, and the action of $f$ on these gives us eigenvalues $\zeta_6^2$, $-1$, and $\zeta_6^4$, respectively. 

Putting it all together, we have eigenvalues 1 with multiplicity 16, -1 with multiplicity 2, each primitive sixth root of unity with multiplicity 1, and each primitive 3rd root of unity with multiplicity 1. In total, we have 22 eigenvalues, as expected. Finally, we know that $T(X)\otimes \CC$ has dimension $\varphi(6)=2$, and its eigenvalues are the primitive 6th roots of unity, $\zeta_6$ and $\zeta_6^{-1}$. Thus the eigenvalues of $f$ on $\NS(X)\otimes \CC$ do not include $\zeta_6$. 

So we have just verified that this surface satisfies the conditions of Theorem~\ref{thm:brandhorst}. Notice that the two primitive third roots of unity were eigenvalues of $f|_{\NS(X)\otimes \CC}$, so $\NS(X)$ is not the invariant lattice of $f^2$, which is purely nonsymplectic of order 3. 
We will see in Example~\ref{ex:6} that its invariants are $(6,2^2 3)$.   

\end{example}

\section{Proof of Theorem~\ref{thm:main}: the Second Half}\label{sec:secondhalf}

The second half of Theorem~\ref{thm:main} is that every pair $(n,d)$ occurs as $X_{W,\SL_W}$ for some invertible $W$. We have computed $(n,d)$ for every possible invertible polynomial in Appendix~\ref{sec:allpolylist}. This involves finding the determinant $d=|\det\NS(X_{W,\SL_W})|$ for each candidate, and then checking that each choice of $d$ is present. Recall $n=\deg W^T$.
In this section we verify that each choice of $(n,d)$ is represented by listing a representative. 

As one can see from Table~\ref{tab:brandlist}, most values for $d$ are a power of a single prime. 
In exactly these cases, it turns out the Neron--Severi lattice of $X$ is the invariant lattice of a particular nonsymplectic automorphism of prime order as in the following lemma:

\begin{lemma}\label{lem:equalinvariantlattice}
    If $\rank S(f^{n/p})=22-\varphi(n)$, for some prime $p\mid n$,  then $\NS(X)=S(f^{n/p})$. 
\end{lemma}

\begin{proof}
Recall that $\rank \NS(X)=22-\varphi(n)$ and that the invariant lattice is a primitive sublattice. Hence if $S(f^{n/p})$ has the same rank as $\NS(X)$, then the two lattices must equal. 
\end{proof}

In most cases, the method for computing $d$ is to first find $f$, purely nonsymplectic of order $n$. Then we find an appropriate power $f^{n/p}$, a purely nonsymplectic automorphism of order $p$ for some prime $p$. We can then compute the fixed locus of $f^{n/p}$, and\textemdash using Figures~\ref{fig:2elementary} through \ref{fig:order3} and Tables~\ref{tab:order5} through \ref{tab:order13} in Section~\ref{sec:lattices}\textemdash find the rank $r$ and the length $a$ of the invariant lattice $S(f^{n/p})$. If $r=\rank\NS(X)$, then by Lemma~\ref{lem:equalinvariantlattice}, we have $\NS(X)=S(f^{n/p})$, and so we have $d=p^a$. 

Should Lemma~\ref{lem:equalinvariantlattice} fail, then we turn to the database in \cite{BrHdata}, where every purely nonsymplectic action on a K3 surface is classified. 
As in Theorem~\ref{thm:fixedlocus}, for any purely nonsymplectic automorphism, the fixed locus consists of a disjoint union of $N$ isolated fixed points, $k'$ rational curves, and either a curve of genus $g'>1$ or a number $\ell=0, 1$, or $2$ of curves of genus $1$. The following theorem allows us to determine the deformation class of $f$ via the topology of the fixed locus of each power of $f$. 

\begin{theorem}[cf.\ {\cite{BrH}[Theorem 1.4]}] Let $X$ be a K3 surface and $f$ a purely nonsymplectic automorphism of order $n$. The deformation class $(X,f)$ is determined by the local type of $f$, except for six exceptional types.     
\end{theorem}
The local type is completely determined by the fixed locus of the powers of $f$. 
Using this theorem, we can determine which entry in the database corresponds with $f$, and from these we can compute $d$ via the python or julia code provided in \cite{BrHdata}. 

However, some care must be taken when computing invariants because of differing conventions. In Section~\ref{sec:lattices}, we used the invariants $g,k,N$ following \cite{other_primes}. Let us denote the invariants in \cite{BrH} as $g', \ell, k', N$. They are related as follows: 
\begin{itemize}
    \item In all cases $N$ is the same; 
    \item If a single curve of genus $g\geq 1$ is fixed, then the two sets of invariants satisfy $g'=g$, $k'=k$, with $\ell=1$. 
    \item If two curves of genus 1 are fixed, then $g'=1$, $\ell=2$, and $k'=0$. In this case, we didn't specify $g,k,N$. 
    \item If no curve of genus greater than or equal 1 is fixed, then we set $\ell=0$, and $g'=1$, by convention. But then $g=0$ and $k'=k+1$. 
\end{itemize}

The computations naturally split into two groups, namely, those for which $\varphi(n)>11$, and those for which $\varphi(n)<11$. As mentioned previously, we also need to check that $\zeta_n$ is not an eigenvalue of $f|_{\NS(X)\otimes \CC}$ when $\varphi(n)<11$. The reader should note that in case $\varphi(n)<11$, if $\rank S(f^{n/p})=\rank \NS(X)$, then $\zeta_n$ is not an eigenvalue of $f|_{\NS(X)\otimes \CC}$ by Lemma~\ref{lem:invariantrank}. 

Therefore, we proceed as follows: 
\begin{enumerate}
    \item Group all pairs $(W,\SL_W)$ by the dual weight system (i.e.\ the weight system of the dual polynomial $W^T$). 

    \item From each group, choose one representative. We can choose a polynomial with $\SL_W=J_W$, so that $X_{W,\SL_W}=X_W$ is the minimal resolution of the hyperplane in $\PP(w_1,w_2,w_3,w_4)$. 

    \item Describe the geometry of the minimal resolution, especially the exceptional curves obtained from blowing up the singularities obtained from the ambient space.

    \item List the (normalized) purely nonsymplectic automorphism $f$ of order $n$ that is induced by a diagonal symmetry.

    \item For each prime $p\mid n$ compute the fixed locus of $f^{n/p}$, and deduce $r$ and $a$ from the Tables and Figures in Section~\ref{sec:lattices}. If $r=\rank \NS(X)$ for some $p$, then we have $d=p^a$. Otherwise, we verify that $\rank S(f^{n/p})>22-2\varphi(n)$. 

    \item If $r\neq \rank NS(X)$, then we compute the fixed locus of each power $f^{n/r}$ for $r\mid n$, and locate the corresponding entry in the database \cite{BrHdata}. Then compute $d$ via computer. 
\end{enumerate}

It turns out, we don't actually need to complete all of step 5. We can always determine $f$ with only a few of the powers of $f$. 
In the remainder of this section, we include computations, one K3 surface for each choice of $(n,d)$, including the exceptional cases, thus verifying the second half of Theorem~\ref{thm:main}.

As most of the computations are routine, we simply list the results in the following tables, sorted by $\varphi(n)$ in descending order.  
For the sake of completeness, in Appendix~\ref{sec:allpolylist}, we have included a list of \emph{all} invertible polynomials $W$, organized by dual weight system. For each possible polynomial $W$, we have indicated to which invariants $(n,d)$ the surface $X_{W,\SL_W}$ belongs together with some other information. The organization by dual weights should make it easier to compare the tables in this section with those in the Appendix.

We begin with an example illustrating the process. 

\subsection{Example}

As many of the calculations will be very similar to each other, we include a detailed example, so that the reader can see the method. 

\begin{example}\label{eg:first30}
We will do the example in Table~\ref{tab:phi=8} with $(n,d)=(30,5^2)$. Let $W=x^2+y^3z+z^5+w^{30}$, quasihomogeneous with respect to the weight system $(15,8,6,1;30)$. The dual polynomial is $W^T=x^2+y^3 + yz^5 + w^{30}$, which is quasihomogeneous with respect to the \emph{dual weight system} $(15,10,4,1;30)$. So from $\deg W^T$, we see that the K3 surface $X_{W,\SL_W}$ has a purely nonsymplectic automorphism of order 30. 

The exponent matrix and inverse are the following matrices 
\[
A_W=\begin{pmatrix}
2 & 0 & 0 & 0\\
0 & 3 & 1 & 0\\
0 & 0 & 5 & 0\\
0 & 0 & 0 & 30
\end{pmatrix}, 
\qquad 
A_W^{-1}=\begin{pmatrix}
\frac{1}{2} & 0 & 0 & 0\\
0 & \frac{1}{3} & -\frac{1}{15} & 0\\
0 & 0 & \frac{1}{5} & 0\\
0 & 0 & 0 & \frac{1}{30}
\end{pmatrix}.
\]
Recall the group $G_W/\SL_W$ is generated by the columns of this matrix. From Section~\ref{sec:weighted}, we can see that $|G_W|=|\det A_W|= 30^2$. Furthermore, $\deg W^T=|J_{W^T}|=|G_W/\SL_W|=30$, and $|J_W|=30$. So we have $|\SL_W/J_W|=1$. Hence we have $X_{W,\SL_W}=X_W$, namely, we only have to consider the minimal resolution of the hypersurface in weighted projective space, and we don't have to take a further quotient. Let us denote this K3 surface simply by $X$. 

For our purely nonsymplectic automorphism $f$ of order 30, we take $f=\left(0,0,0,\frac{1}{30}\right)$, the last column of $A_W^{-1}$. 

We have $\varphi(30)=\rank T(X)=8$, so $\rank \NS(X)=14$.

In order to understand the geometry of this surface a bit better, let's resolve the singularities on the hypersurface $Y_W$ to obtain $X$. 

Looking at the weights and at $W$, we see that the point $[0:1:0:0]$ has an $A_7$ singularity. Furthermore, since $\gcd(15,6)=3$, there is an $A_2$ singularity whenever $y=w=0$, of which there is only one point. Finally, from $\gcd(8,6)=2$, we consider points satisfying $x=w=0$. The polynomial $W$ becomes $z(y^3+z^4)$. The factor $z$ indicates that when $z=0$, we have a singularity at $[0:1:0:0]$, which we have already considered. The other factor indicates another $A_1$ singularity. We obtain the following diagram of curves on $X$. 

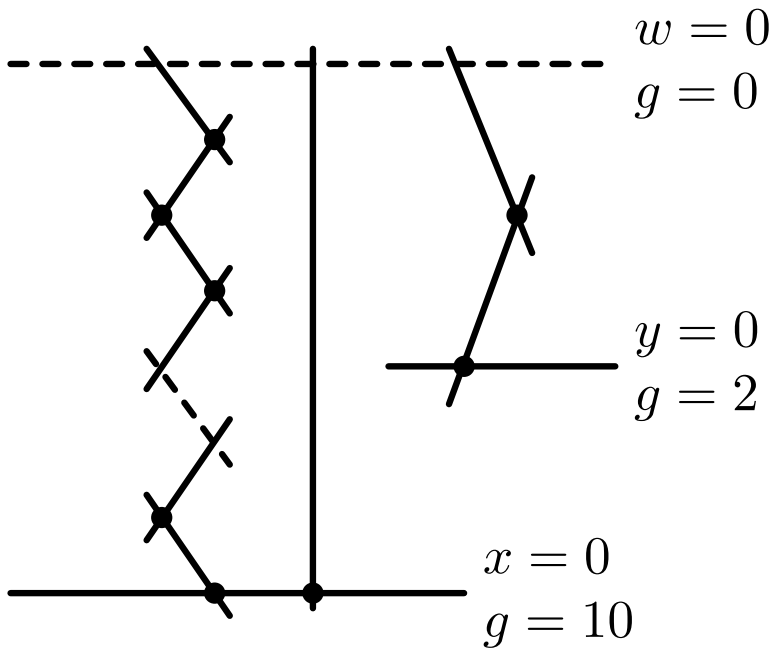
\begin{center}
\begin{tikzpicture}[
    curve/.style={very thick, line cap=round},
    pt/.style={circle, fill=black, inner sep=0pt, minimum size=4pt},
    lbl/.style={align=left}
  ]
  \coordinate (P0) at (2,3.5);   
  \coordinate (P1) at (2.35,3);
  \coordinate (P2) at (2,2.5);
  \coordinate (P3) at (2.35,2);
  \coordinate (P4) at (2,0.5);
  \coordinate (P5) at (2.35,0);  
  \coordinate (V)  at (3,0);  
  \coordinate (Q0) at (4,3.5);   
  \coordinate (Q1) at (4.35,2.5);
  \coordinate (Q2) at (4,1.5);  

  \draw[curve, dashed] (1,3.5) -- (5,3.5);
  \draw[curve] (1,0) -- (4,0);
  \draw[curve] (3.5,1.5) -- (5,1.5);

  \draw[curve] (3,-.1) -- (3,3.6);

 \draw[curve] (1.9, 3.6) -- (2.45, 2.85);
 \draw[curve] (2.45, 3.15) -- (1.9, 2.35);
 \draw[curve] (1.9, 2.65) -- (2.45, 1.85);
 \draw[curve] (2.45, 2.15) -- (1.9, 1.35);
 \draw[curve, dashed] (1.9, 1.6) -- (2.45, 0.85);
 \draw[curve] (2.45, 1.15) -- (1.9, 0.35); 
 \draw[curve] (1.9, 0.65) -- (2.45, -0.15);

 \draw[curve] (3.9, 3.6) -- (4.45, 2.25);
 \draw[curve] (4.45, 2.75) -- (3.9, 1.25);

  \foreach \p in {P1,P2,P3,P4,P5,V,Q1,Q2} \node[pt] at (\p) {};

  \node[lbl, right] at (5,3.5)  {$w=0$\\$g=0$};
  \node[lbl, right] at (5,1.5)  {$y=0$\\$g=2$};
  \node[lbl, right]  at (4,0) {$x=0$\\$g=10$};
\end{tikzpicture}
\end{center}
    
From Theorem~\ref{thm:genus}, we can compute that the strict transform of $\{x=0\}$ has genus $10$, the strict transform of $\{y=0\}$ has genus $2$, and the strict transform of $\{w=0\}$ has genus $0$. 

Now if we look at $f^6=\left(0,0,0,\frac{1}{5}\right)=\left(0,\frac{2}{5},\frac{4}{5},0\right)$---the different representations differ by a power of $j_W$---this is a purely nonsymplectic automorphism of order 5 fixing the strict transform of $\{w=0\}$, two points on the $A_2$ chain of exceptional curves, one point on the $A_1$, $5$ points on the $A_7$ chain of exceptional curves, one of the curves on the $A_7$ chain, and two points defined by $y=z=0$. The fixed locus, excluding the last two points, is depicted in the diagram above, with the dashed lines representing fixed curves, and the dots representing fixed points. The two points with $y=w=0$ are not depicted. 
This gives us $g=0$, $k=1$, $N=10$, and Table~\ref{tab:order5} shows that $r=14$ and $a=2$. 

Now we notice that by Lemma~\ref{lem:invariantrank}, we don't have $\zeta_{30}$ as an eigenvalue of $f|_{\NS(X)}$, so $X$ is one of our surfaces. Furthermore, from $r=14$, $a=2$ computed above, we have $d=5^2$.

\end{example}

We now turn our attention to verifying the second half of Theorem~\ref{thm:main}. 




\subsection{Surfaces with $\varphi(n)> 11$}\label{ss:phi>11}

As mentioned previously, these surfaces are the most straightforward, because we don't have to check the condition $\zeta_n$ is not an eigenvalue of $f|_{\NS(X) \otimes \CC}$, we have that fact automatically. 

As we have grouped all invertible polynomials by weight system, in each table, we first list $(n,d)$, then the dual weight system, and directly beneath it the ambient weight system in italics. Then we list the polynomial, the automorphism $f$, and in the last column a description of the geometry of the fixed locus of $f^{n/p}$, so the reader can verify each computation. 
Where $d$ is not a power of a prime, the fixed locus is omitted, and details are provided in the examples following the table.

In the tables that follow, we will use $C_x$ for the strict transform of $\{x=0\}$. Each of $C_y$, $C_z$, $C_w$ denote analogous strict transforms. We will also use the shorthand
$$
p_x=[1:0:0:0]\qquad
p_y=[0:1:0:0]\qquad
p_z=[0:0:1:0]\qquad
p_w=[0:0:0:1]
$$
to help prevent the tables from becoming too wide. 

\subsubsection{$\varphi(n)=20$}
The possible choices for $n$ are $n=66,33,50,25,44$. As we have seen in \cite{MO}, any K3 surface with a purely nonsymplectic automorphism of order $n$ for one of these choices is unique up to isomorphism. 
However, we include the relevant computations here for completeness. In particular, we can see that the method described earlier works for these surfaces as well.

Furthermore, any K3 surface with a purely nonsymplectic automorphism of order $33$, also has one of order $66$. The same is true of $25$ and $50$. 

\begingroup
\scriptsize
\setlength{\tabcolsep}{3pt}
\renewcommand{\arraystretch}{1.6}

\begin{longtable}{@{}c|c|c|c|l@{}}
\caption{$\varphi(n)=20$}
\label{tab:phi>11}\\
\hline
$(n,d)$
& \begin{tabular}[c]{@{}c@{}}
    Weights\\[-3pt]
    Dual, \textit{Ambient}
  \end{tabular}
& Polynomial
& $f$
& \multicolumn{1}{c@{}}{Fixed Geometry of $f^{n/p}$} \\
\hline
\endfirsthead

\hline
$(n,d)$
& \begin{tabular}[c]{@{}c@{}}
    Weights\\[-3pt]
    Dual, \textit{Ambient}
  \end{tabular}
& Polynomial
& $f$
& Fixed Geometry of $f^{n/p}$ \\
\hline
\endhead

$(66,1)$ or $(33,1)$
& $(33,22,6,5;66)$
&$x^2+y^3+z^{11}w+w^{12}$
&$(\frac{1}{2}, -\frac{2}{3}, \frac{2}{11}, 0)$ 
& $p=11$, $g=1$, $k=0$, $N=2$\\*
& $\mathit{(6, 4, 1, 1; 12)}$
&&& genus $1$ curve from $C_x$\\*
&&&&$1$ point from $A_1$ at $z = w = 0$\\*
&&&&$1$ point from $p_z$\\
\hline

$(50,5)$ or $(25,5)$
& $(25,10,8,7;50)$
& $x^2+y^6+yz^5+zw^5$
& $(\frac{1}{2}, 0, -\frac{3}{5}, \frac{3}{25})$
& $p=5$, $g=2$, $k=0$, $N=1$\\*
& $\mathit{(3, 1, 1, 1; 6)}$
&&& genus $2$ curve from $C_w$\\*
&&&& 1 point from $p_w$\\
\hline

$(44,1)$
& $(22,13,5,4;44)$
& $x^2+y^3+yz^8+zw^{11}$
& $(\frac{1}{2}, 0, -\frac{5}{8}, \frac{13}{88})$
& $p=2$, $g = 10$, $k = 1$\\*
& $\mathit{(6, 4, 1, 1; 12)}$
&&& genus $10$ curve $C_x$\\*
&&&&$\mathbb{P}^1$ from $A_1$ at $z = w = 0$\\
\hline
\end{longtable}
\endgroup

\subsubsection{$\varphi(n)=18$}

The possibilities are $n=54, 27, 38, 19$. We know from \cite{other_primes} that any surface with a purely nonsymplectic automorphism of order $19$ is unique up to isomorphism. Again, here we include the computation for completeness. Recall from Table~\ref{tab:order13} that a nonsymplectic automorphism of order $19$ does not fix any curves. So $g$ is left out of the table. 

Interestingly, any K3 surface with a purely nonsymplectic automorphism of order $19$ also has one of order $38$. This is not the case for $27$, however. In \cite[Lemma 5.8]{Br}, Brandhorst showed that there is no K3 surface with invariants $(54,3^3)$.

\begingroup
\scriptsize
\setlength{\tabcolsep}{3pt}
\renewcommand{\arraystretch}{1.6}

\begin{longtable}{@{}c|c|c|c|l@{}}
\caption{$\varphi(n)=18$}
\label{tab:phi=18}\\
\hline
$(n,d)$
& \begin{tabular}[c]{@{}c@{}}
    Weights\\[-3pt]
    Dual, \textit{Ambient}
  \end{tabular}
& Polynomial
& $f$
& \multicolumn{1}{c@{}}{Fixed Geometry of $f^{n/p}$} \\
\hline
\endfirsthead

\hline
$(n,d)$
& \begin{tabular}[c]{@{}c@{}}
    Weights\\[-3pt]
    Dual, \textit{Ambient}
  \end{tabular}
& Polynomial
& $f$
& Fixed Geometry of $f^{n/p}$ \\
\hline
\endhead

$(54,3)$ or $(27,3)$ 
& $(27,18,5,4;54)$
& $x^2+y^3z+z^9w+ w^{10}$ &
$(0, -\frac{97}{270},\frac{7}{90}, \frac{3}{10})$ &
$p=3$, $g=4$, $k=1$, $N=1$ \\*
& $\mathit{(5,3,1,1;10)}$ &&& genus 4 curve from $C_y$\\*
&&&& $\PP^1\sqcup\{\text{1 point}\}$ from $A_2$ at $p_y$\\*
\hline

 $(27,3^3)$  
 & $(9,7,6,5;27)$
 & $x^3y+y^3z+z^3w+w^4$ &
 $(\frac{4}{27}, -\frac{4}{9},  \frac{1}{3}, 0)$ & $p=3$, $g=3$, $k=0$, $N=1$ \\
& $\mathit{(1,1,1,1;4)}$ &&& genus $3$ curve from $C_x$ \\
&&&& $1$ fixed point: $p_x$\\
\hline

$(38,19)$ or $(19,19)$ 
& $(19,11,5,3;38)$
& $x^2+y^3w+yz^7+zw^9$
& $(0, -\frac{3}{38}, -\frac{5}{38}, \frac{9}{38})$
& $p=19$, $k=0$, $N=5$\\*
& $\mathit{(5, 3, 1, 1;10)}$
&&& $1$ point from $p_z$ \\*
&&&& $1$ point from $p_w$\\
&&&& $3$ points from $A_2$ at $p_y$\\
\hline

\end{longtable}
\endgroup

\subsubsection{$\varphi(n)=16$}
The possibilities here are $n=48, 40, 34, 17, 32$. Interestingly, there are no K3 surfaces of this form with a \emph{diagonal} symmetry of order 34, i.e.\ $\deg W^T$ is never equal to 34 for any of the invertible polynomials. It would be interesting to describe such an automorphism for one of these representatives. Recall from Table~\ref{tab:order13} that a nonsymplectic automorphism of order 17 does not fix any curve, so we again have omitted $g$ from this line of the table.

\begingroup
\scriptsize
\setlength{\tabcolsep}{3pt}
\renewcommand{\arraystretch}{1.6}

\begin{longtable}{@{}c|c|c|c|l@{}}
\caption{$\varphi(n)=16$}
\label{tab:phi=16}\\
\hline
$(n,d)$
& \begin{tabular}[c]{@{}c@{}}
    Weights\\[-3pt]
    Dual, \textit{Ambient}
  \end{tabular}
& Polynomial
& $f$
& \multicolumn{1}{c@{}}{Fixed Geometry of $f^{n/p}$} \\
\hline
\endfirsthead

\hline
$(n,d)$
& \begin{tabular}[c]{@{}c@{}}
    Weights\\[-3pt]
    Dual, \textit{Ambient}
  \end{tabular}
& Polynomial
& $f$
& Fixed Geometry of $f^{n/p}$ \\
\hline
\endhead

$(48,2^2)$
& $(24,16,5,3;48)$
& $x^2+y^3+z^9+zw^{16}$ & $(0,0,-\frac{1}{9},\frac{19}{144})$ & $p=2$, $g = 7$, $k = 2$\\*
& $\mathit{(9,6,2,1;18)}$ 
&&& $\PP^1$ from $C_w$\\*
&&&& genus $7$ curve from $C_x$\\* 
&&&& $\PP^1$ from $A_2$ at $z = w = 0$ \\
\hline

$(40,2^4)$ 
& $(20,8,7,5;40) $
& $x^2+y^5+z^5+zw^8$ & $(0, \frac{1}{5},-\frac{1}{5},\frac{1}{40})$ & $p=2$, $g=6$, $k=1$ \\
 & $\mathit{(5,2,2,1;10)}$ &&& genus $6$ curve from $C_x$\\
 &&&&$\PP^1$ from $C_w$\\ 

\hline

$(34,17)$ or $(17,17)$ 
& $(7,5,3,2;17)$
& $x^2z+xy^2+z^6w+yw^{5}$
& $(-\frac{8}{17}, \frac{4}{17}, -\frac{1}{17}, \frac{6}{17})$
& $p=17$, $k=0$, $N=7$\\*
& $\mathit{(3, 2, 1, 1;7)}$
&&& $3$ points from $A_2$ at $p_x$\\*
&&&& $2$ points from $A_1$ at $p_y$\\*
&&&& $2$ points; $p_w$ and $p_z$\\ 
\hline

$(32,2^2)$ 
& $(16,9,5,2;32)$
& $x^2+y^3+yz^6+zw^{16}$  
& $(0, 0, \frac{1}{2}, \frac{17}{32})$ 
& $p=2$, $g=7$, $k=2$\\*
& $\mathit{(9,6,2,1;18)}$ 
&&& genus $7$ curve from $C_x$\\*
&&&& $\PP^1$ from $C_w$\\
&&&&$\PP^1$ from $A_2$ at $z=w=0$ \\
\hline

 $(32,2^4)$ 
 & $(16,7,5,4;32)$
 & $x^2+y^5+yz^4+zw^8$
 &  $(0, 0 , \frac{3}{4}, \frac{9}{32})$ 
 & $p=2$, $g=6$, $k=1$\\*
 & $\mathit{(5, 2, 2, 1; 10)}$ 
 &&& genus $6$ curve from $C_x$ \\*
 &&&& $\PP^1$ from $C_w$\\
 \hline

\end{longtable}
\endgroup

\subsubsection{$\varphi(n)=12$} The possibilities here are $n=42, 21, 36, 28, 26, 13$. For $(n,d)=(36, 2^6 3^2)$, we will need further details, provided after the table. Recall from Table~\ref{tab:order13} that a nonsymplectic automorphism of order $13$ does not fix a curve of higher genus, but it does fix a rational curve. Hence $g$ is omitted from this line of the table. 

\begingroup
\scriptsize
\setlength{\tabcolsep}{3pt}
\renewcommand{\arraystretch}{1.6}

\begin{longtable}{@{}c|c|c|c|l@{}}
\caption{$\varphi(n)=12$}
\label{tab:phi=12}\\
\hline
$(n,d)$
& \begin{tabular}[c]{@{}c@{}}
    Weights\\[-3pt]
    Dual, \textit{Ambient}
  \end{tabular}
& Polynomial
& $f$
& \multicolumn{1}{c@{}}{Fixed Geometry of $f^{n/p}$} \\
\hline
\endfirsthead

\hline
$(n,d)$
& \begin{tabular}[c]{@{}c@{}}
    Weights\\[-3pt]
    Dual, \textit{Ambient}
  \end{tabular}
& Polynomial
& $f$
& \multicolumn{1}{c}{Fixed Geometry of $f^{n/p}$} \\
\hline
\endhead

$(42,1)$ or $(21,1)$
& $(21,14,6,1;42)$
& $x^2+y^3+z^7+w^{42}$ & $(0,0,0,\frac{1}{42})$ & $p=7$, $g=1$, $k=1$, $N=8$ \\*
 & \textit{(21,14,6,1;42)} &&& genus 1 curve from $C_z$\\*
 &&&& $\PP^1$ from $C_w$\\*
 &&&& $5$ points on $A_6$ from $z=w=0$\\
 &&&& $2$ points on $A_2$ from $y=w=0$\\
 &&&& $1$ point on $A_1$ from $x=w=0$\\
\hline

$(42,7^2)$ or $(21,7^2)$ 
& $(21,14,5,2;42)$
& $x^2+y^3+z^8+zw^{21}$
& $(0,0,\frac{1}{8},-\frac{17}{168})$ 
& $p=7$, $g=0$, $k=0$, $N=8$ \\*
& $\mathit{(12, 8, 3, 1;24)}$ 
&&& $\PP^1$ from $C_w$\\*
&&&& $4$ points from 2 $A_2$ chains at $y=w=0$\\*
&&&& $3$ points from $A_3$ at $z=w=0$\\
&&&& 1 point from $p_w$\\
\hline

$(36,1)$
& $(18,12,5,1;36)$
& $x^2+y^3+z^7+zw^{36}$
& $(0,0,0,\frac{1}{36})$ 
& $p=2$, $g=6$, $k=5$ \\*
& $\mathit{(21,14,6,1;42)}$ 
&&& genus $6$ curve from $C_x$\\*
&&&& $\PP^1$ from $C_w$\\*
&&&  & $3\PP^1$ from $A_6$ at $z=w=0$\\*
&&&& $\PP^1$ from $A_3$ at $y=w=0$\\
\hline

$(36,3^4)$
& $(18,11,4,3;36)$
& $x^2+y^3+z^9+yw^{12}$
& $ (0,\frac{1}{3},-\frac{1}{9},-\frac{7}{36})$ 
& $p=3$, $g=1$, $k=1$, $N=4$\\*
& $\mathit{(9, 6, 2, 1;18)}$ 
&&& genus $1$ curve from $C_z$\\*
&&&& $\PP^1$ from $C_w$\\*
&&&& $1$ point from $A_2$ at $z=w=0$\\*
&&&& $3$ points from $3$ $A_1$ curves at $x=w=0$\\
\hline

$(36,2^63^2)$ 
& $(12,9,8,7;36)$
& $x^3z+y^4+z^3w+w^4$ & $(-\frac{5}{36}, 0, \frac{5}{12},-\frac{1}{4})$ & See Example~\ref{eg:36} below  \\*
 & \textit{(1,1,1,1;4)} & & \\
\hline

$(28,1)$
& $(14,9,4,1;28)$
& $x^2+y^3+z^7+yw^{28}$
& $(0, 0, 0, \frac{1}{28})$
& $p=2$, $g=6$, $k=5$
\\
& $\mathit{(21, 14, 6, 1; 42)}$
&&& genus $6$ curve from $C_x$\\
&&&&$\PP^1$ from $C_w$\\
&&&&$\PP^1$ from $A_2$ when $y = w = 0$\\
&&&&$3\PP^1$ from $A_6$ when $z = w = 0$\\
\hline

$(28,2^6)$
& $(14,7,4,3;28)$
& $x^2z+xy^2+z^7+w^7$ 
& $(\frac{1}{2}, -\frac{3}{4}, 0, \frac{2}{7})$
& $p=2$, $g=3$, $k=2$\\*
&$\mathit{(3, 2, 1, 1;7)}$
&
&
& genus $3$ curve from $C_y$\\*
&&&& $\mathbb{P}^1$ from $A_2$ at $p_x$\\*
&&&& $\mathbb{P}^1$ from $A_1$ at $p_y$\\
\hline

$(26,13)$ or $(13, 13)$
& $(13,6,5,2;26)$
& $x^2+y^4+yz^4+zw^{13}$
& $(-\frac{1}{2},0,0,\frac{7}{13})$
& $p=13$, $k=1$, $N=9$ \\*
& $\mathit{(8,4,3,1;16)}$
&&& $\PP^1$ from $C_w$\\*
&&&& $6$ points from $2$ $A_3$ chains at $z=w=0$\\*
&&&& $2$ points from $A_2$ at $p_z$\\*
&&&& $1$ point from $p_w$\\
\hline
\end{longtable}
\endgroup

The K3 surfaces with invariants $(36, 2^63^4)$ doesn't follow the usual method, so we detail the computation in the following example. 

\begin{example}\label{eg:36}
    We need to verify the computation for the invertible polynomial labeled $(n,d)=(36, 2^63^2)$. Let $W=x^3z+y^4+z^3w+w^4$, quasihomogeneous with respect to the weight system $(1,1,1,1;4)$. The dual is $W^T=x^3+y^4+xz^3+zw^4$, with dual weight system $(12,9,8,7;36)$.  

The exponent matrix and inverse are the following matrices 
\[
A_W=\begin{pmatrix}
3 & 0 & 1 & 0\\
0 & 4 & 0 & 0\\
0 & 0 & 3 & 1\\
0 & 0 & 0 & 4
\end{pmatrix}, 
\qquad 
A_W^{-1}=\begin{pmatrix}
\frac{1}{3} & 0 & -\frac{1}{9} & \frac{1}{36}\\
0 & \frac{1}{4} & 0 & 0\\
0 & 0 & \frac{1}{3} & -\frac{1}{12}\\
0 & 0 & 0 & \frac{1}{4}
\end{pmatrix}.
\]

Recall the group $G_W/\SL_W$ is generated by the columns of this matrix. From Section~\ref{sec:weighted}, we can see that $|G_W|=|\det A_W|= 4\cdot 36=144$. Furthermore, $\deg W^T=|J_{W^T}|=|G_W/\SL_W|=36$, and $|J_W|=4$. So we have $|\SL_W/J_W|=1$. Hence we have $X_{W,\SL_W}=X_W$. The polynomial $W$ actually give us a smooth hypersurface of degree $4$ in $\PP^3$, which is a K3 surface. Let us denote this K3 surface simply by $X$. We have $\varphi(36)=12$, so $\rank T(X)=12$ and $\rank\NS(X)=10$. 

From $\deg W^T=36$ we see that $X$ has a purely nonsymplectic automorphism of order 36. To find it, we just need to find a generator of $G_W/\SL_W$. We can take $(-\frac{5}{36}, 0, \frac{5}{12},-\frac{1}{4})$.

From Theorem~\ref{thm:genus}, we see that the coordinate curves $C_x$ and $C_y$ have genus 3. 
In order to compute $d$, we only need to show that $2\mid\det T(X)$. 

Recall two automorphisms agree if they differ by a power of $j_W$. If we look at a representative $f^{18}=(0,\frac{1}{2}, 0, 0)$, this is a nonsymplectic involution ($p=2$), and it fixes exactly a curve of genus $3$. Thus we have $g=3$, and $k=0$, so from Figure~\ref{fig:2elementary}, we obtain $\rank S(f^{18})=8$ and $a=8$. 

Now if we consider the lattice $M:=S(f^{18})^\perp_{\NS(X)}$, then we have $\rank M=2$, and so the maximal length of $M$ is also 2. Hence by Lemma~\ref{lem:glue}, we must have $2\mid d$. Therefore, our only option is $d=2^63^2$. 

Alternatively, it turns out the fixed locus of $f^{18}$ is enough info to identify this automorphism as 0.36.0.3 in the database \cite{BrHdata}. From there, one can easily verify with the computer that $d=2^6 3^2$.
\end{example}

\subsection{Surfaces with $\varphi(n)<11$}
Next we detail the computations for the surfaces with $\varphi(n)<11$.
As mentioned in Section~\ref{sec:firsthalf}, when $\varphi(n)<11$, we also need to verify that $\zeta_n$ is not an eigenvalue of $f|_{\NS(X)\otimes \CC}$. When $d$ is a power of a prime, this is automatic as mentioned previously, since $\NS(X)=S(f^{n/p})$. When $d$ is not a power of a prime, we indicate in the examples following each table, which power of $f$ can be used together with Lemma~\ref{lem:invariantrank} to verify that $\zeta_n$ is not an eigenvalue.

\subsubsection{$\varphi(n)=10$}

There are only two options with $\varphi(n)=10$, namely $n=22$ or $11$. As before, a K3 surface with invariants $(11,11)$ also has a purely nonsymplectic automorphism of order $22$, so there is only one surface here up to isomorphism. 

\begingroup
\scriptsize
\setlength{\tabcolsep}{3pt}
\renewcommand{\arraystretch}{1.6}

\begin{longtable}{@{}c|c|c|c|l@{}}
\caption{$\varphi(n)=10$}
\label{tab:phi=10}\\
\hline
$(n,d)$
& \begin{tabular}[c]{@{}c@{}}
    Weights\\[-3pt]
    Dual, \textit{Ambient}
  \end{tabular}
& Polynomial
& $f$
& \multicolumn{1}{c@{}}{Fixed Geometry of $f^{n/p}$} \\
\hline
\endfirsthead

\hline
$(n,d)$
& \begin{tabular}[c]{@{}c@{}}
    Weights\\[-3pt]
    Dual, \textit{Ambient}
  \end{tabular}
& Polynomial
& $f$
& Fixed Geometry of $f^{n/p}$ \\
\hline
\endhead

$(22, 11)$ or $(11,11)$
& $(11,7,3,1;22)$
& $x^2+y^3z+z^5+yw^{22}$
& $(0,0,0,\frac1{22})$
& $p=11$, $g=0$, $k=0$, $N=11$\\*
& $\mathit{(15,8,6,1;30)}$
&&& $\PP^1$ from $C_w$ \\*
&&&& $2$ points from $A_2$ at $y=w=0$\\*
&&&& $1$ point from $x=w=0$\\*
&&&& $7$ points from $A_8$ at $p_y$\\
&&&& $1$ point from $p_w$\\
\hline

\end{longtable}
\endgroup

\subsubsection{$\varphi(n)=8$} There are many options here, namely $n=30, 15, 24, 20, 16$. This group has the most surfaces, and five sets of invariants where $d$ is not a power of a prime, detailed in the examples following this table. 

\begingroup
\scriptsize
\setlength{\tabcolsep}{3pt}
\renewcommand{\arraystretch}{1.6}

\begin{longtable}{@{}c|c|c|c|l@{}}
\caption{$\varphi(n)=8$}
\label{tab:phi=8}\\
\hline
$(n,d)$
& \begin{tabular}[c]{@{}c@{}}
    Weights\\[-3pt]
    Dual, \textit{Ambient}
  \end{tabular}
& Polynomial
& $f$
& \multicolumn{1}{c@{}}{Fixed Geometry of $f^{n/p}$} \\
\hline
\endfirsthead

\hline
$(n,d)$
& \begin{tabular}[c]{@{}c@{}}
    Weights\\[-3pt]
    Dual, \textit{Ambient}
  \end{tabular}
& Polynomial
& $f$
& \multicolumn{1}{c}{Fixed Geometry of $f^{n/p}$} \\
\hline
\endhead

$(30,5^2)$ or $(15, 5^2)$
& $(15,10,4,1;30)$
& $x^2+y^3z+z^5+w^{30}$
& $(0,0,0,\frac{1}{30})$
& $p=5$, $g=0$, $k=1$, $N=10$ \\*
& $\mathit{(15,8,6,1;30)}$
&&& $\PP^1$ from $C_w$ \\*
&&&& $2$ points from $y=z=0$  \\*
&&&& $2$ points from $A_2$ at $y=w=0$\\
&&&& $\PP^1\sqcup\{6\text{ points}\}$ from both $A_1$, $A_7$ at $x=w=0$ \\
\hline

$(30,3^4)$ or $(15,3^4)$ 
& $(15,8,6,1;30)$
& $x^2+y^3+yz^5+w^{30}$
& $(0,0,0,\frac{1}{30})$
& $p=3$, $g=0$, $k=2$, $N=6$\\*
& $\mathit{(15,10,4,1;30)}$
&
&& $\PP^1$ from $C_w$ \\*
&&&& $2$ points from $y=z=0$ \\*
&&&& $\PP^1\sqcup\{2\text{ points}\}$ from $A_4$ at $z=w=0$ \\
&&&& $\PP^1\sqcup\{2\text{ points}\}$ from both $A_1$, $A_3$ at $x=w=0$ \\
\hline

$(30,2^8 5^2)$
& $(13,10,4,3;30)$
& $x^2+y^3w+z^{10}+xw^5$
& $(0,\frac{1}{3},-\frac{3}{10},0)$
& See Example~\ref{ex:30first} below \\*
& $\mathit{(5,3,1,1;10)}$
&&&  \\*

\hline

$(30, 2^8 3^4)$
& $(11,8,6,5;30)$
& $x^2+xy^3+yz^5+w^6$
& $(0, 0, \frac{1}{5}, -\frac{1}{6})$
&  See Example~\ref{ex:30second} below \\*
& $\mathit{(3,1,1,1;6)}$
&&&  \\
\hline

$(24, 2^2)$ 
& $(12,8,3,1;24)$
& $x^2+y^3+z^8w+w^{21}$
& $(0,-\frac{1}{3}, \frac{3}{8}, 0)$ 
& $p=2$, $g=3$, $k=6$\\
 & \textit{(21,14,5,2;42)} & && genus $3$ curve from $C_x$\\
 &&&& $\PP^1$ from $C_z$\\
 &&&& $2\PP^1$ from $A_4$ chain at $p_z$\\
 &&&& $3\PP^1$ from $A_6$ chain at $z=w=0$\\
\hline

$(24, 2^6)$ 
& $(11,8,3,2;24)$
& $x^2+y^3+z^8 + xw^{12}$
& $(0, -\frac{1}{3}, \frac{3}{8}, 0)$ 
& $p=2$, $g=1$, $k=4$\\
 & $\mathit{(12,8,3,1;24)}$ &&& genus $1$ curve from $C_z$\\
 &&&& $\PP^1$ from $C_w$\\
 &&&& $2\PP^1$ from two $A_2$ chains at $y=w=0$\\
 &&&& $\PP^1$ from $A_3$ chain at $z=w=0$\\
\hline

$(24, 2^2 3^4)$ 
& $(12,7,3,2;24)$
& $x^2z+y^3+yz^4+w^{12}$
& $(\frac{7}{24}, \frac{1}{3}, -\frac{7}{12},0)$
& See Example \ref{ex:24first} below\\
& $\mathit{(5,4,2,1;12)}$ && \\
\hline

$(24, 2^6 3^4)$ 
& $(12,5,4,3;24)$
& $x^2z+y^4+yz^3+w^8$
& $(-\frac{1}{6}, 0, \frac{1}{3}, -\frac{1}{8})$ 
& See Example \ref{ex:24second} below\\
& $\mathit{(3,2,2,1;8)}$&&\\
\hline

$(20, 2^4)$ 
& $(10,5,4,1;20)$
& $x^2+xy^2+z^5+w^{20}$
& $(0,0,0,\frac{1}{20})$
& $p=2$, $g=2$, $k=5$\\
 & $\mathit{(10,5,4,1;20)}$ &&& genus $2$ curve from $C_z$\\
 &&&& $\PP^1$ from $\{w=0\}$\\
&&&& $4\PP^1$ from the two $A_4$ chains at $z=w=0$ \\
\hline

$(20, 2^4 5^2)$ 
& $(10,5,3,2;20)$
& $x^2z+xy^2+z^5+w^{10}$
& $(\frac{1}{2}, -\frac{1}{4}, 0, -\frac{1}{5})$ & See Example~\ref{ex:20} below\\
& $\mathit{(4,3,2,1;10)}$ &&& \\
\hline

$(16,2^2)$ 
& $(8,5,2,1;16)$
& $x^2w+ y^3+ z^8 + yw^8$ & $(-\frac{1}{16},0,0,\frac{1}{8})$ & $p=2$, $g=3$, $k=6$ \\
 & $\mathit{(11,8,3,2;24)}$ &&& genus $3$ curve from $C_x$\\
 &&&& $\PP^1$ from $C_z$\\
 &&&& $5\PP^1$ from $A_{10}$ chain at $p_x$\\
\hline

$(16,2^4)$ 
& $(8,4,3,1;16)$
& $x^2z+xy^2+ z^4+ w^{16}$ & $(0,0,0,\frac{1}{16})$ & $p=2$, $g=2$, $k=5$\\*
 & $\mathit{(6,5,4,1;16)}$ &&& genus $2$ curve from $C_y$\\*
 &&&& $\PP^1$ from $C_w$\\*
 &&&& $2\PP^1$ from $A_5$ chain at $p_x$\\*
 &&&& $2\PP^1$ from $A_4$ chain at $p_y$\\
\hline

$(16,2^6)$ 
& $(7,4,3,2;16)$
& $x^3+xy^2+ z^4+ yw^8$ & $(0,\frac{1}{2},0, -\frac{7}{16})$ & $p=2$, $g=1$, $k=4$\\*
 & $\mathit{(4,4,3,1;12)}$ &&& genus $1$ curve from $C_z$ \\*
 &&&& $\PP^1$ from $C_w$\\*
 &&&& $3\PP^1$ from $A_3$ chains at $z=w=0$\\ 
\hline

\end{longtable}
\endgroup

As Examples~\ref{eg:first30} and \ref{eg:36} were quite thorough, these next five examples will be quite terse. We list each polynomial, weight system, dual weight system, nonsymplectic automorphism, and then we describe the resolution of singularities. Then we list each power of $f$ followed by its order and fixed topology using the notation of \cite{BrH}. (The notation in the Table follows \cite{other_primes}, as in Section~\ref{sec:lattices}. See also Section~\ref{sec:secondhalf} for the differences). We only list enough powers of $f$ to uniquely determine the action in \cite{BrHdata}. In each example, $\rank S(f^{n/2})>6$, so $\zeta_n$ cannot be an eigenvalue of $f|_{\NS(X)\otimes\CC}$ by Lemma~\ref{lem:invariantrank}, verifying the third condition in Theorem~\ref{thm:brandhorst}. 

\begin{example}\label{ex:30first} For $(30, 2^8 5^2)$ we have the polynomial $x^2+y^3w+z^{10}+xw^5$ with respect to the weight system $(5,3,1,1;10)$, for which we define $f=(0, \frac{1}{3}, -\frac{3}{10}, 0)$.

The resolution of the hypersurface has one $A_2$ at the point $[0:1:0:0]$. We now list the powers of $f$ together with the fixed point topology. 
\begin{itemize}
    \item $f^6=(0,0,\frac{1}{5}, 0)=(0,\frac{2}{5},0,\frac{4}{5})$ has order 5, with $g'=1$, $\ell=1$, $k'=0$, $N=4$. 
    \item $f^{10}=(0,\frac{1}{3}, 0, 0)$ has order 3 with $g'=4$, $\ell=1$, $k'=1$, $N=1$. 
    \item $f^{15}=(0,0,\frac{1}{2},0)$ has order 2 with $g'=1$, $\ell=1$, and $k'=1$. From Figure~\ref{fig:2elementary}, we have $r=11$, verifying that $\zeta_{30}$ is not an eifenvalue of $f|_{\NS(X)\otimes \CC}$. 
\end{itemize}
This is enough to identify $f$ as entry 0.30.0.7 in the database \cite{BrHdata}. We can verify $d=2^8 5^2$. 

\end{example}

\begin{example}\label{ex:30second} For $(30, 2^8 3^4)$, we have the polynomial $x^2+xy^3+yz^5+w^6$ with respect to the weight system $(3,1,1,1;6)$, for which we define $f=(0, 0, \frac{1}{5}, -\frac{1}{6})$.

This surface was already smooth in $\PP(3,1,1,1)$. The coordinate curves $\{z=0\}$ and $\{w=0\}$ have genus $2$. We now list powers of $f$ and corresponding fixed topology. 
\begin{itemize}
    \item $f^6=(0,0,\frac{1}{5},0)$ has order 5 with $g'=2$, $\ell=1$, $k'=0$, $N=2$.
    \item $f^{15}=(0,0,0,\frac{1}{2})$ has order 2 with $g'=2$, $\ell=1$, $k=0$. From Figure~\ref{fig:2elementary}, we have $r=9$, verifying that $\zeta_{30}$ is not an eigenvalue of $f|_{\NS(X)\otimes \CC}$.
\end{itemize}
This is enough to identify $f$ as entry 0.30.0.8 in \cite{BrHdata}. We can then compute $d=2^8 3^4$. 
\end{example}

\begin{example}\label{ex:24first}
For $(24, 2^2 3^4)$, we have the polynomial $x^2z+y^3+yz^4+w^{12}$ with respect to the weight system $(5,4,2,1;12)$, for which we define $f=(\frac{7}{24}, \frac{1}{3}, -\frac{7}{12},0)$.

This surface was already smooth in $\PP(3,1,1,1)$. The coordinate curves $\{z=0\}$ and $\{w=0\}$ have genus $2$.
\begin{itemize}
    \item $f^{12}=(\frac{1}{2},0,0,0)=(0,0,0,\frac{1}{2})$ has order $2$ with $g'=4$, $\ell=1$, $k=3$. From Figure~\ref{fig:2elementary}, we have $r=10$, verifying that $\zeta_{24}$ is not an eigenvalue of $f|_{\NS(X)\otimes \CC}$.
\end{itemize}
This is enough to identify $f$ as entry 0.24.0.6 in \cite{BrHdata}. We can then compute $d=2^2 3^4$. 
\end{example}

\begin{example}\label{ex:24second}
For $(24, 2^6 3^4)$, we have the polynomial $x^2z+y^4+yz^3+w^8$ with respect to the weight system $(3,2,2,1;8)$, for which we define $f=(-\frac{1}{6}, 0, \frac{1}{3}, -\frac{1}{8})$.
    
This surface has an $A_2$ singularity at $p_x$ and four $A_1$ singularities when $x=w=0$. The coordinate curve $\{x=0\}$ has genus 3. 
\begin{itemize}
    \item $f^{12}=(\frac{1}{2},0,0,0)=(0,0,0,\frac{1}{2})$ has order 2 with $g'=3$, $\ell=1$, $k=2$. From Figure~\ref{fig:2elementary}, we have $r=10$, verifying that $\zeta_{24}$ is not an eigenvalue of $f|_{\NS(X)\otimes \CC}$.
\end{itemize}
This is enough to identify $f$ as entry 0.24.0.5 in \cite{BrHdata}. We can then compute $d=2^6 3^4$.
\end{example}

\begin{example}\label{ex:20}
For $(20, 2^4 5^2)$, we have the polynomial $x^2z+y^2x+z^5+w^{10}$ with respect to the weight system $(4,3,2,1;10)$, for which we define $f=(\frac{1}{2}, -\frac{1}{4}, 0, -\frac{1}{5})$.

This surface has an $A_3$ singularity at $[1:0:0:0]$, and $A_2$ singularity at $[0:1:0:0]$, and two $A_1$ singularities when $y=w=0$. The coordinate curve $\{y=0\}$ has genus 2. We now list powers of $f$ and corresponding fixed topology. 
\begin{itemize}
    \item $f^{10}=(0,\frac{1}{2},0,0)=(0,0,0,\frac{1}{2})$ has order 2 with $g'=2$, $\ell=1$, $k=3$. From Figure~\ref{fig:2elementary}, we have $r=12$, verifying that $\zeta_{20}$ is not an eigenvalue of $f|_{\NS(X)\otimes \CC}$.
    \item $f^5=(\frac{1}{2}, -\frac{1}{4}, 0,0)$ has order 4 with $g'=1$, $\ell=0$, $k'=2$, $N=8$. 
\end{itemize}
This is enough to identify $f$ as entry 0.20.0.6 in \cite{BrHdata}. We can then compute $d=2^4 5^2$.
\end{example}

\subsubsection{$\varphi(n)=6$} The possibilities are $n=7$, $9$, $14$, $18$. Two pairs of invariants need further detail, which we give following the table.

\begingroup
\scriptsize
\setlength{\tabcolsep}{3pt}
\renewcommand{\arraystretch}{1.6}

\begin{longtable}{@{}c|c|c|c|l@{}}
\caption{$\varphi(n)=6$}
\label{tab:phi=6}\\
\hline
$(n,d)$
& \begin{tabular}[c]{@{}c@{}}
    Weights\\[-3pt]
    Dual, \textit{Ambient}
  \end{tabular}
& Polynomial
& $f$
& \multicolumn{1}{c@{}}{Fixed Geometry of $f^{n/p}$} \\
\hline
\endfirsthead

\hline
$(n,d)$
& \begin{tabular}[c]{@{}c@{}}
    Weights\\[-3pt]
    Dual, \textit{Ambient}
  \end{tabular}
& Polynomial
& $f$
& Fixed Geometry of $f^{n/p}$ \\
\hline
\endhead

$(18,3)$ or $(9,3)$
& $(9,6,2,1;18)$
& $x^{2}+y^{3}w+z^{9}+w^{12}$ 
& $(\frac{1}{2}, 0, -\frac{4}{9}, 0)$ 
& $p=3$, $g=1$, $k=4$, $N=7$\\*
& $\mathit{(18,11,4,3;36)}$
&&& genus $1$ curve from $C_y$ \\*
&&&& $\PP^1$ from $C_z$ \\*
&&&& $1$ point from $A_1$ at $y = w = 0$ \\*
&&&& $2$ points from $2$ $A_2$ curves at $y = z = 0$ \\*
&&&& $3\PP^1\sqcup\{\text{$4$ points}\}$ from $A_{10}$ at $p_y$ \\
\hline

$(18,3^3)$ or $(9,3^3)$
& $(9,5,3,1;18)$
& $x^2z+y^3+yz^3+w^{18}$ & $(0,0,0,\frac{1}{18})$ & $p=3$, $g=0$, $k=3$, $N=7$ \\*
& $\mathit{(7,6,4,1;18)}$
&&& $\PP^1$ from $C_w$ \\*
&&&& $1$ point from $A_1$ at $x = w = 0$ \\*
&&&& $3$ points from $x = z = 0$ \\*
&&&& $2\PP^1\sqcup\{\text{$2$ points}\}$ from $A_6$ at $p_x$ \\*
&&&& $\PP^1\sqcup\{\text{$1$ point}\}$ point from $A_3$ at $p_z$ \\
\hline

$(18,2^6 3)$
& $(7,6,4,1;18)$
& $x^2+y^3z+xz^3+w^{18}$
& $(0, 0, 0, \frac{1}{18})$
& See Example~\ref{ex:18first} below \\*
&$\mathit{(9,5,3,1; 18)}$&&&\\
\hline

$(18, 2^6 3^3)$
& $(8,5,3,2;18)$
& $x^2+xy^2+z^6+yw^{9}$
& $(0, 0, \frac{1}{6}, -\frac{1}{9})$
& See Example~\ref{ex:18second} below \\*
& $\mathit{(6,3,2,1; 12)}$&&&\\
\hline

$(14,7)$ or $(7,7)$
& $(7,4,2,1;14)$
& $x^2+y^3+yz^7+w^{14}$
& $(0,0,0,\frac{1}{14})$
& $p=7$, $g=0$, $k=1$, $N=13$\\*
& $\mathit{(21,14,4,3;42)}$
&&& $\PP^1$ from $C_w$ \\*
&&&& $\PP^1$ from $C_z$ \\*
&&&& $5$ points from $A_6$ at $z=w=0$ \\*
&&&& $4$ points from $2$ $A_2$ chains at $y=z=0$ \\*
&&&& $4$ points from both $A_1$, $A_3$ at $x=w=0$ \\
\hline

$(14,2^6 7)$
& $(5,4,3,2;14)$
& $x^3+xy^2+yz^3+zw^7$
& $(0, \frac{1}{2}, \frac{1}{2}, \frac{1}{14})$
& See Example~\ref{ex:14} below \\*
& $\mathit{(3,3,2,1;9)}$
&
& 
& \\*
\hline

\end{longtable}
\endgroup

As Examples~\ref{eg:first30} and \ref{eg:36} were quite thorough, these next two examples will be also be quite terse. We list each polynomial, weight system, dual weight system, nonsymplectic automorphism, and then we describe the resolution of singularities. Then we list each power of $f$ followed by its order and fixed topology using the notation of \cite{BrH}. (The notation in the Table follows \cite{other_primes}, as in Section~\ref{sec:lattices}. See also Section~\ref{sec:secondhalf} for the differences). We only list enough powers of $f$ to uniquely determine the action in \cite{BrHdata}. In each example, we will see that $\rank S(f^{n/2})>10$, so $\zeta_n$ cannot be an eigenvalue of $f|_{\NS(X)\otimes\CC}$ by Lemma~\ref{lem:invariantrank}, verifying the third condition in Theorem~\ref{thm:brandhorst}.

\begin{example}\label{ex:18first}
For $(18, 2^6 3)$, we have the polynomial $x^2+y^3z+xz^3+w^{18}$ with respect to the weight system $(9,5,3,1;18)$, for which we define $f=(0, 0, 0, \frac{1}{18})$.

This surface has an $A_4$ singularity at $[0:1:0:0]$, an $A_2$ singularity at $[0:0:1:0]$, and another $A_2$ when $y=w=0$. The coordinate curve $\{y=0\}$ has genus 2 and $\{w=0\}$ has genus 0. We now list powers of $f$ and corresponding fixed topology. 
\begin{itemize}
    \item $f^9=(0,0,0,\frac{1}{2})$ has order 2 with $g'=1$, $\ell=0$, $k'=5$. From Figure~\ref{fig:2elementary}, we have $r=15$, verifying that $\zeta_{18}$ is not an eigenvalue of $f|_{\NS(X)\otimes \CC}$.
    \item $f^{6}=(0,\frac{1}{3},0,0)=(0,0,0,\frac{1}{3})$ has order $3$ with $g'=2$, $\ell=1$, $k'=2$, $N=4$. 
\end{itemize}
This is enough to identify $f$ as entry 0.18.0.6 in \cite{BrHdata}. We can then compute $d=2^6 3$.
\end{example}

\begin{example}\label{ex:18second}
For $(18, 2^6 3^3)$, we have the polynomial $x^2+xy^2+z^6+yw^{9}$ with respect to the weight system $(6,3,2,1;12)$, for which we define $f= \left(0, 0, \frac{1}{6}, -\frac{1}{9}\right)$. This surface has an $A_2$ singularity at $[0:1:0:0]$, and another $A_2$ when $z=w=0$. The coordinate curve $\{z=0\}$ has genus 1 and $\{w=0\}$ has genus 0. We now list powers of $f$ and corresponding fixed topology. 
\begin{itemize}
    \item $f^9=(0,0,\frac{1}{2},0)=(0,\frac{1}{2},0,\frac{1}{2})$ has order 2 with $g'=1$, $\ell=1$, $k'=4$. From Figure~\ref{fig:2elementary}, we have $r=14$, verifying that $\zeta_{18}$ is not an eigenvalue of $f|_{\NS(X)\otimes \CC}$. 
    \item $f^{6}=(0,0,\frac{1}{3},0)=(0,0,0,\frac{1}{3})$ has order 3 with $g'=1$, $\ell=1$, $k'=1$, $N=4$. 
\end{itemize}
This is enough to identify $f$ as entry 0.18.0.7 in \cite{BrHdata}. We can then compute $d=2^6 3^3$.
\end{example}

\begin{example}\label{ex:14}
For $(14, 2^6 7)$, we have the polynomial $x^3+xy^2+yz^3+zw^{7}$ with respect to the weight system $(3,3,2,1;9)$, for which we define 
$\left(0, \frac{1}{2}, \frac{1}{2}, \frac{1}{14}\right)$.

This surface has an $A_1$ singularity at $[0:0:1:0]$ and three $A_2$ singularities when $z=w=0$. The coordinate curve $\{w=0\}$ has genus 0. We now list powers of $f$ and corresponding fixed topology. 
\begin{itemize}
    \item $f^7=(0, \frac{1}{2}, \frac{1}{2}, \frac{1}{2})$ has order 2 with $g'=1$, $\ell=0$, $k'=4$. From Figure~\ref{fig:2elementary}, we have $r=14$, verifying that $\zeta_{14}$ is not an eigenvalue of $f|_{\NS(X)\otimes \CC}$.  
    \item $f^{2}=(0,0,0,\frac{1}{7})$ has order 7 with $g'=1$, $\ell=0$, $k'=1$, $N=8$. 
\end{itemize}
This is enough to identify $f$ as entry 0.14.0.4 in \cite{BrHdata}. We can then compute $d=2^6 7$.
\end{example}

\subsection{$\varphi(n)=4$} The possibilities are $n=12, 10, 5, 8$. There are two surfaces that need explanation, which we do following the table.

\begingroup
\scriptsize
\setlength{\tabcolsep}{3pt}
\renewcommand{\arraystretch}{1.6}

\begin{longtable}{@{}c|c|c|c|l@{}}
\caption{$\varphi(n)=4$}
\label{tab:phi=4}\\
\hline
$(n,d)$
& \begin{tabular}[c]{@{}c@{}}
    Weights\\[-3pt]
    Dual, \textit{Ambient}
  \end{tabular}
& Polynomial
& $f$
& \multicolumn{1}{c@{}}{Fixed Geometry of $f^{n/p}$} \\
\hline
\endfirsthead

\hline
$(n,d)$
& \begin{tabular}[c]{@{}c@{}}
    Weights\\[-3pt]
    Dual, \textit{Ambient}
  \end{tabular}
& Polynomial
& $f$
& \multicolumn{1}{c}{Fixed Geometry of $f^{n/p}$} \\
\hline
\endhead

$(12,1)$ 
& $(6,4,1,1;12)$
& $x^2+y^3+z^{11}+zw^{12}$
& $(0,0,0,\frac1{12})$
& $p=2$, $g=2$, $k=9$\\*
& $\mathit{(33,22,6,5;66)}$
&&& genus $2$ curve from $C_x$ \\*
&&&& $\PP^1$ from $C_w$ \\*
&&&& $5\PP^1$ from $A_{10}$ at $z = w = 0$ \\*
&&&& $\PP^1$ from $A_2$ at $y = w = 0$ \\*
&&&& $2\PP^1$ from $A_4$ at $p_w$ \\ 
\hline

$(12,2^4)$
& $(4,3,3,2;12)$
& $x^3+y^3z+yz^3+w^6$
& $(\frac{1}{3}, -\frac{3}{8}, \frac{1}{8}, 0)$
& $p=2$, $g = 0$, $k = 7$\\*
& $\mathit{(4,3,3,2; 12)}$
&& 
& $\PP^1$ from $C_w$ \\*
&&&& $3\PP^1$ from $3$ $A_1$ curves at $y = z = 0$ \\*
&&&& $2\PP^1$ from $A_2$ at $x = w = 0$ \\*
&&&& $\PP^1$ from $A_2$ at $p_y$ \\*
&&&& $\PP^1$ from $A_2$ at $p_z$ \\ 
\hline

$(12,2^23^2)$
& $(5, 3, 2, 2;12)$
& $x^2+y^4+z^6w+xw^5$
& $(0, \frac{1}{4}, -\frac{1}{6}, 0)$
& See Example \ref{ex:12} below \\*
& $\mathit{(10, 5, 3, 2; 20)}$ & & & \\
\hline

$(10,5)$ or $(5,5)$
& $(5,2,2,1;10)$
& $x^2+y^5+z^5w+w^8$
& $(\frac{1}{2},-\frac{2}{5},0,0)$
& $p=5$, $g=0$, $k=2$, $N=13$\\*
& $\mathit{(20,8,7,5;40)}$
&
& 
& $\PP^1$ from $C_y$ \\*
&&&& $\PP^1$ from $C_z$ \\*
&&&& $3$ points from $A_3$ at $z=w=0$ \\*
&&&& $6$ points from $2$ $A_4$ chains at $y=z=0$ \\*
&&&& $\PP^1\sqcup\{4\text{ points}\}$ from $A_6$ at $p_z$ \\
\hline

$(10,2^4 5)$
& $(4,3,2,1;10)$
& $x^2+xy^2+yz^5+w^{10}$
& $(0,0,0,\frac{1}{10})$
& See Example~\ref{ex:10} below \\*
& $\mathit{(10,5,3,2;20)}$
&
& 
&  \\ 
\hline

$(8,2^2)$
& $(4,2,1,1;8)$
& $x^2z+xy^2+z^6+w^8$
& $(0, 0, 0, \frac{1}{8})$
& $p=2$, $g=1$, $k=8$\\
& $\mathit{(10,7,4,3;24)}$
&&& genus $1$ curve from $C_y$\\
&&&& $\mathbb{P}^1$ from $C_w$\\
&&&& $4 \mathbb{P}^1$ from $A_9$ at $p_x$\\
&&&& $3 \mathbb{P}^1$ from $A_6$ at $p_y$\\
\hline

$(8,2^4)$
& $(3,2,2,1;8)$
& $x^2+y^4z+xz^3+w^8$
& $(0, 0, 0, \frac{1}{8})$
& $p=2$, $g = 0$, $k = 7$
\\*
&$\mathit{(12,5,4,3;24)}$&&& $\mathbb{P}^1$ from $C_w$\\*
&&&& $\mathbb{P}^1$ from $C_y$\\*
&&&& $\mathbb{P}^1$ from $A_3$ at $y = w = 0$\\*
&&&& $2\mathbb{P}^1$ from $2$ $A_2$ chains at $y = z = 0$\\*
&&&& $2\mathbb{P}^1$ from $A_4$ at $p_y$\\*
&&&& $\mathbb{P}^1$ from $A_3$ at $p_z$\\*
\hline
\end{longtable}
\endgroup

The K3 surfaces with invariants $(12, 2^23^2)$ and $(10, 2^4 5)$ need further explanation given in the following examples. In the first example, we give an alternate argument for finding $d$. In the second, we will list, as has been done previously, the relevant information, and powers of $f$. With $\varphi(n)=4$ in both examples, we employ Lemma~\ref{lem:invariantrank}, verifying that $\rank S(f^{n/2})> 14$. 

\begin{example}\label{ex:12}
For $(12, 2^2 3^2)$, we have the polynomial $x^2+y^4+z^6w+xw^{5}$ with respect to the weight system $(10,5,3,2;20)$, for which we defined $f=(0, \frac{1}{4}, -\frac{1}{6}, 0)$.

This surface has an $A_2$ singularity at $[0:0:1:0]$, an $A_2$ singularity at $[0:0:1:0]$, two $A_4$ singularities when $z=w=0$, and an $A_1$ singularities when $y=z=0$. The coordinate curve $\{y=0\}$ has genus $1$.  
\begin{itemize}
    \item $f^{4}=(0,0,\frac{1}{3}, 0)$ has order 3 with $g=0$, $k=3$, $N=7$ (in the old notation). 
\end{itemize}
From Figure~\ref{fig:order3}, we have an invariant lattice $S(f^4)$ with rank 16 and $a=4$. This shows that $\zeta_{12}$ is not an eigenvalue of $f|_{\NS(X)\otimes \CC}$. 

Furthermore, if we consider the lattice $M:=S(f^{4})^\perp_{\NS(X)}$, then we have $\rank M=2$, and so the maximal length of $M$ is also 2. Hence by Lemma~\ref{lem:glue}, we must have $3\mid d$. Therefore, our only option is $d=2^63^2$. 

Alternatively, if we look at the fixed locus of the powers of $f$, we have
\begin{itemize}
    \item $f^{6}=(0,\frac{1}{2},0,0)=(0,0,\frac{1}{2}, 0)$ has order 2 with $g'=1$, $\ell=1$, $k'=6$.
    \item $f^{4}=(0,0,\frac{1}{3}, 0)$ has order 3 with $g'=1$, $\ell=0$, $k'=4$, $N=7$.
    \item $f^{3}=(0,\frac{1}{4},0,0)$ has order 4 with $g'=1$, $\ell=1$, $k'=0$, $N=4$.
\end{itemize}
This is enough info to identify this automorphism as 0.12.0.10 in the database \cite{BrHdata}. From there, one can easily verify that $d=2^2 3^2$.
\end{example}

\begin{example}\label{ex:10}
For $(10, 2^4 5)$, we have the polynomial $x^2+xy^2+yz^5+w^{10}$ with respect to the weight system $(10,5,3,2;20)$, for which we define $f=(0, 0, 0, \frac{1}{10})$.

This surface has an $A_4$ singularity at $[0:1:0:0]$, an $A_2$ singularity at $[0:0:1:0]$, an $A_4$ singularity when $z=w=0$, and two $A_1$ singularities when $y=z=0$. The coordinate curves $\{z=0\}$ and $\{w=0\}$ have genus $0$. We now list powers of $f$ and corresponding fixed topology. 
\begin{itemize}
    \item $f^{5}=(0,0,0,\frac{1}{2})$ has order $2$ with $g'=1$, $\ell=0$, $k'=6$. From Figure~\ref{fig:2elementary}, we have $r=16$, verifying that $\zeta_{10}$ is not an eigenvalue of $f|_{\NS(X)\otimes \CC}$. 
    \item $f^{2}=(0,\frac{1}{5},0,0)=(0,0,0,\frac{1}{5})$ has order $5$ with $g'=1$, $\ell=0$, $k'=2$, $N=10$.
\end{itemize}
This is enough to identify $f$ as entry 0.10.0.7 in \cite{BrHdata}. We can then compute $d=2^4 5$.
\end{example}

\subsection{$\varphi(n)=2$} We have the options $n=6,4$. Here we have one final example that needs some explanation. 

\begingroup
\scriptsize
\setlength{\tabcolsep}{3pt}
\renewcommand{\arraystretch}{1.6}

\begin{longtable}{@{}c|c|c|c|l@{}}
\caption{$\varphi(n)=2$}
\label{tab:phi=2}\\
\hline
$(n,d)$
& \begin{tabular}[c]{@{}c@{}}
    Weights\\[-3pt]
    Dual, \textit{Ambient}
  \end{tabular}
& Polynomial
& $f$
& \multicolumn{1}{c@{}}{Fixed Geometry of $f^{n/p}$} \\
\hline
\endfirsthead

\hline
$(n,d)$
& \begin{tabular}[c]{@{}c@{}}
    Weights\\[-3pt]
    Dual, \textit{Ambient}
  \end{tabular}
& Polynomial
& $f$
& \multicolumn{1}{c}{Fixed Geometry of $f^{n/p}$} \\
\hline
\endhead

$(6,3)$ 
& $(3,1,1,1;6)$
& $x^2y+ y^3z+ z^5+w^6$ & $f=(0,0,0,\frac{1}{6})$ & $p=3$, $g=0$, $k=5$, $N=9$\\
 & $\mathit{(11,8,6,5;30)}$ &&& $\PP^1$ from $C_w$\\
 &&&& $3\PP^1$ and $4$ points from $A_{10}$ chain at $p_x$\\
 &&&& $2\PP^1$ and $3$ points from $A_7$ chain at $p_y$\\
 &&&& $1$ point from $A_1$ at $x=w=0$\\
 &&&& $1$ point from $x=y=0$\\

\hline

$(6,2^2 3)$ 
& $(2,2,1,1;6)$
& $x^2y + y^4 + xz^3 + w^6$ & $f=(0,0,0,\frac{1}{6})$ & See Example~\ref{ex:6} below \\
& $\mathit{(9,6,5,4;24)}$ && \\
\hline

$(4,2^2)$
& $(1,1,1,1;4)$
& $x^3+y^4+xz^3+zw^4$
& $(0,\frac14,0,0)$
& $p=2$, $g=0$, $k=9$\\*
& $\mathit{(12,9,8,7;36)}$
&&& $\PP^1$ from $C_y$ \\*
&&&& $\PP^1$ from $C_w$\\*
&&&& $\PP^1$ from $A_2$ at $z=w=0$  \\*
&&&& $4\PP^1$ from both $A_3$, $A_7$ at $y=w=0$\\
&&&& $3\PP^1$ from $A_6$ at $p_w$ \\
\hline

\end{longtable}
\endgroup

\begin{example}\label{ex:6}
For $(6, 2^2 3)$, we have the polynomial $x^2y+y^4+xz^3+w^{6}$ with respect to the weight system $(9,6,5,4;24)$, for which we define $f=(0, 0,0, \frac{1}{6})$. This is the same surface as in Example~\ref{ex:eigenvalues}. 

This surface has an $A_8$ singularity at $[1:0:0:0]$, an $A_4$ singularity at $[0:0:1:0]$, an $A_2$ singularity when $z=w=0$, and two $A_1$ singularities when $x=z=0$. The coordinate curves $\{z=0\}$ and $\{w=0\}$ have genus $0$. We now list powers of $f$ and corresponding fixed topology. 
\begin{itemize}
    \item $f^{2}=(0,0,\frac{1}{3},0)=(0,0,0,\frac{1}{3})$ has order $3$ with $g'=1$, $\ell=0$, $k'=5$, $N=8$. 
    \item $f^{3}=(0,0,0,\frac{1}{2})$ has order $2$ with $g'=1$, $\ell=0$, $k'=8$. 
\end{itemize}
This is enough to identify $f$ as entry 0.6.0.8 in \cite{BrHdata}. We can then compute $d=2^2 3$.
\end{example}

\appendix

\section{All invertible polynomials}\label{sec:allpolylist}

In this Appendix, we have placed two table with every possible invertible polynomial (up to change of variables) for the $9$5 weight systems of Reid--Yonemura. The first table is for the case when $\varphi(n)>11$, and the other table for $\varphi(n)<11$. 

Each polynomial gives rise to a single K3 surface of the form $X_{W,\SL_W}$, and from Theorem~\ref{thm:main}, we know each such surface is one of the K3 surfaces uniquely determined by a purely nonsymplectic automorphism of some order as described in Theorem~\ref{thm:brandhorst}. We have therefore arranged the table by the invariant $n$ arranged by decreasing value of $\varphi(n)$. 

For a given choice of $n$, there may be multiple values of $d$ that arise in Table~\ref{tab:brandlist}. In the following tables, we first list each value of $d$, and then the following rows of the table list the weight system and polynomial for each K3 surface with invariants $(n,d)$. 

Recall that two K3 surfaces are isomorphic if their dual polynomials have the same weight system (see Theorem~\ref{thm:birational}). Thus, we have grouped the polynomials according to dual weight system. Every K3 surface arising from any polynomial (using $\SL_W$ as the symmetry group) within the same group is isomorphic to every other one in the same group. The numbering of the weight systems follows the original list of Yonemura in \cite{yonemura}. We indicate the dual weight system at the top of each grouping.

Finally, in each row of the following tables, we list the polynomial, its weight system, and the index of $\SL_W/J_W$. When the index is not enough to determine the group, we give the structure of the group, instead. We do not include the automorphism $f$ in the table. 

The method for finding $f$ is quite simple, and we have given several examples in previous sections. It can be obtained by finding the unique generator of $G_W/\SL_W$ that is normalized by $\sum_{i=1}^4 f_i=\frac{1}{n}$. More practically, after inverting $A_W$, one finds a column or sum of columns $f'$ the sum of whose entries is $\frac{b}{n}$ with $\gcd(b,n)=1$. Then invert $b\pmod n$ and take the corresponding power of $f'$. Recall that diagonal symmetries induce the same automorphism on $X_{W,\SL_W}$ if they differ by an element of $\SL_W$, and different representatives of $f$ with at least two zeroes will quickly exhibit the fixed locus of $f$. 

A few more interesting things of note: 
It is usually the case that if a K3 surface has a purely nonsymplectic automorphism of odd order, then it also has a nonsymplectic automorphism of order $2n$. This is not the case for the pair $(27,3^3)$ (see \cite[Lemma 5.8]{Br}). 
Interestingly, $X_{W,\SL_W}$ does not always admit a \emph{diagonal} automorphism of order $2n$ (e.g.\ when $\deg W^T$ is odd). It would be interesting to try to describe this automorphism in such cases. 

\begin{longtable}{llll}
\caption{Every possible invertible polynomial grouped by $\varphi(n)$ and dual weight system, listed according to $n$, for $\varphi(n)>11$.}\label{tab:weight-systems}\\
\toprule
 & Weight system & Polynomial & $SL_W/J_W$ \\
\midrule
\endfirsthead
\toprule
 & Weight system & Polynomial & $SL_W/J_W$ \\
\midrule
\endhead
\midrule
\multicolumn{4}{r}{\emph{Continued on next page}} \\
\endfoot
\bottomrule
\endlastfoot
\rowcolor{gray!15}
\multicolumn{4}{l}{$n=66,33$ \qquad $\varphi(n)=20$} \\*
$d=1$ & \textbf{Dual:} $(33,22,6,5;66)$ \#46 & & \\*
 & $(6,4,1,1;12)$ \#10 & $x^2+y^3+z^{11}w+w^{12}$ & 1 \\
\addlinespace
 & \textbf{Dual:} $(14,11,5,3;33)$ \#65 & & \\*
 & $(6,4,1,1;12)$ \#10 & $x^2+xw^6+y^3+z^{11}w$ & 1 \\
\midrule
\rowcolor{gray!15}
\multicolumn{4}{l}{$n=50,25$ \qquad $\varphi(n)=20$} \\*
$d=5$ & \textbf{Dual:} $(25,10,8,7;50)$ \#73 & & \\*
 & $(3,1,1,1;6)$ \#5 & $x^2+y^6+yz^5+zw^5$ & 1 \\
\addlinespace
 & \textbf{Dual:} $(9,7,5,4;25)$ \#86 & & \\*
 & $(3,1,1,1;6)$ \#5 & $x^2+xy^3+yz^5+zw^5$ & 1 \\
 & $(2,1,1,1;5)$ \#21 & $x^2z+y^5+z^4w+xw^3$ & 1 \\
\midrule
\rowcolor{gray!15}
\multicolumn{4}{l}{$n=44$ \qquad $\varphi(n)=20$} \\*
$d=1$ & \textbf{Dual:} $(22,13,5,4;44)$ \#80 & & \\*
 & $(6,4,1,1;12)$ \#10 & $x^2+y^3+yz^8+zw^{11}$ & 1 \\
\midrule
\rowcolor{gray!15}
\multicolumn{4}{l}{$n=54,27$ \qquad $\varphi(n)=18$} \\*
$d=3$ & \textbf{Dual:} $(27,18,5,4;54)$ \#83 & & \\*
 & $(5,3,1,1;10)$ \#42 & $x^2+y^3w+z^{10}+zw^9$ & 1 \\
\addlinespace
 & \textbf{Dual:} $(11,9,5,2;27)$ \#88 & & \\*
 & $(4,3,1,1;9)$ \#25 & $x^2w+y^3+xz^5+zw^8$ & 1 \\*
 & $(5,3,1,1;10)$ \#42 & $x^2+y^3z+z^9w+xw^{5}$ & 1 \\
\midrule
\rowcolor{gray!15}
\multicolumn{4}{l}{$n=27$ \qquad $\varphi(n)=18$} \\*
$d=3^3$ & \textbf{Dual:} $(9,7,6,5;27)$ \#84 & & \\*
 & $(1,1,1,1;4)$ \#1 & $x^3z+y^3w+yz^3+w^4$ & 1 \\
\midrule
\rowcolor{gray!15}
\multicolumn{4}{l}{$n=38,19$ \qquad $\varphi(n)=18$} \\*
$d=19$ & \textbf{Dual:} $(19,11,5,3;38)$ \#92 & & \\*
 & $(5,3,1,1;10)$ \#42 & $x^2+y^3w+yz^7+zw^9$ & 1 \\
\addlinespace
 & \textbf{Dual:} $(7,5,4,3;19)$ \#94 & & \\*
 & $(2,1,1,1;5)$ \#21 & $x^2y+y^4z+z^4w+xw^3$ & 1 \\
\midrule
\rowcolor{gray!15}
\multicolumn{4}{l}{$n=48$ \qquad $\varphi(n)=16$} \\*
$d=2^2$ & \textbf{Dual:} $(24,16,5,3;48)$ \#48 & & \\*
 & $(9,6,2,1;18)$ \#12 & $x^2+y^3+z^9+zw^{16}$ & 1 \\
 & $(4,3,1,1;9)$ \#25 & $x^2z+y^3+z^8w+w^9$ & 1 \\
\midrule
\rowcolor{gray!15}
\multicolumn{4}{l}{$n=40$ \qquad $\varphi(n)=16$} \\*
$d=2^4$ & \textbf{Dual:} $(20,8,7,5;40)$ \#30 & & \\*
 & $(5,2,2,1;10)$ \#6 & $x^2+y^5+z^5+zw^8$ & 1 \\
 & $(2,1,1,1;5)$ \#21 & $x^2y+y^4z+z^5+w^5$ & 1 \\
\midrule
\rowcolor{gray!15}
\multicolumn{4}{l}{$n=34,17$ \qquad $\varphi(n)=16$} \\*
$d=17$ & \textbf{Dual:} $(7,5,3,2;17)$ \#95 & & \\*
 & $(3,2,1,1;7)$ \#66 & $x^2z+xy^2+z^6w+yw^{5}$ & 1 \\
 & $(3,2,1,1;7)$ \#66 & $x^2z+y^3w+yz^5+xw^{4}$ & 1 \\
\midrule
\rowcolor{gray!15}
\multicolumn{4}{l}{$n=32$ \qquad $\varphi(n)=16$} \\*
$d=2^2$ & \textbf{Dual:} $(16,9,5,2;32)$ \#79 & & \\*
 & $(9,6,2,1;18)$ \#12 & $x^2+y^3+yz^6+zw^{16}$ & 1 \\*
 & $(4,3,1,1;9)$ \#25 & $x^2z+y^3+z^8w+yw^6$ & 1 \\
\addlinespace
$d=2^4$ & \textbf{Dual:} $(16,7,5,4;32)$ \#74 & & \\*
 & $(5,2,2,1;10)$ \#6 & $x^2+y^5+yz^4+zw^8$ & 1 \\*
 & $(2,1,1,1;5)$ \#21 & $x^2y+y^4z+z^4w+w^5$ & 1 \\
\midrule
\rowcolor{gray!15}
\multicolumn{4}{l}{$n=42,21$ \qquad $\varphi(n)=12$} \\*
$d=1$ & \textbf{Dual:} $(21,14,6,1;42)$ \#14 & & \\*
 & $(21,14,6,1;42)$ \#14 & $x^2+y^3+z^7+w^{42}$ & 1 \\
 & $(10,7,3,1;21)$ \#28 & $x^2w+y^3+z^7+w^{21}$ & 1 \\
 & $(14,9,4,1;28)$ \#45 & $x^2+y^3w+z^7+w^{28}$ & 1 \\
 & $(18,12,5,1;36)$ \#51 & $x^2+y^3+z^7w+w^{36}$ & 1 \\
\addlinespace
 & \textbf{Dual:} $(10,7,3,1;21)$ \#28 & & \\*
 & $(21,14,6,1;42)$ \#14 & $x^2+y^3+z^7+xw^{21}$ & 1 \\*
 & $(10,7,3,1;21)$ \#28 & $x^2w+y^3+z^7+xw^{11}$ & 1 \\*
 & $(14,9,4,1;28)$ \#45 & $x^2+y^3w+z^7+xw^{14}$ & 1 \\*
 & $(18,12,5,1;36)$ \#51 & $x^2+y^3+z^7w+xw^{18}$ & 1 \\
\addlinespace
$d=7^2$ & \textbf{Dual:} $(21,14,4,3;42)$ \#47 & & \\*
 & $(7,4,2,1;14)$ \#40 & $x^2+y^3z+z^{7}+w^{14}$ & 1 \\*
 & $(3,2,1,1;7)$ \#66 & $x^2w+y^3z+z^{7}+w^{7}$ & 1 \\
\addlinespace
 & \textbf{Dual:} $(21,14,5,2;42)$ \#49 & & \\*
 & $(12,8,3,1;24)$ \#13 & $x^2+y^3+z^8+zw^{21}$ & 1 \\*
 & $(8,5,2,1;16)$ \#44 & $x^2+y^3w+z^8+zw^{14}$ & 1 \\
\addlinespace
 & \textbf{Dual:} $(7,6,5,3;21)$ \#54 & & \\*
 & $(3,3,2,1;9)$ \#18 & $x^3+y^3+xz^3+zw^7$ & 1 \\
\addlinespace
 & \textbf{Dual:} $(8,7,5,1;21)$ \#59 & & \\*
 & $(12,8,3,1;24)$ \#13 & $x^2+y^3+xz^4+zw^{21}$ & 1 \\*
 & $(8,5,2,1;16)$ \#44 & $x^2+y^3w+xz^4+zw^{14}$ & 1 \\*
 & $(7,5,2,1;15)$ \#72 & $x^2w+y^3+xz^4+zw^{13}$ & 1 \\
\addlinespace
 & \textbf{Dual:} $(9,7,3,2;21)$ \#67 & & \\*
 & $(5,4,2,1;12)$ \#24 & $x^2z+y^3+z^6+xw^7$ & 1 \\*
 & $(7,4,2,1;14)$ \#40 & $x^2+y^3z+z^{7}+xw^{7}$ & 1 \\*
 & $(3,2,1,1;7)$ \#66 & $x^2z+y^3w+xz^4+w^{7}$ & 1 \\*
\midrule
\rowcolor{gray!15}
\multicolumn{4}{l}{$n=36$ \qquad $\varphi(n)=12$} \\*
$d=1$ & \textbf{Dual:} $(18,12,5,1;36)$ \#51 & & \\*
 & $(21,14,6,1;42)$ \#14 & $x^2+y^3+z^7+zw^{36}$ & 1 \\*
 & $(10,7,3,1;21)$ \#28 & $x^2w+y^3+z^7+zw^{18}$ & 1 \\*
 & $(14,9,4,1;28)$ \#45 & $x^2+y^3w+z^7+zw^{24}$ & 1 \\*
 & $(18,12,5,1;36)$ \#51 & $x^2+y^3+z^7w+zw^{31}$ & 1 \\
\addlinespace
$d=3^4$ & \textbf{Dual:} $(18,11,4,3;36)$ \#43 & & \\*
 & $(9,6,2,1;18)$ \#12 & $x^2+y^3+z^9+yw^{12}$ & 1 \\*
 & $(4,3,1,1;9)$ \#25 & $x^2w+y^3+z^9+yw^6$ & 1 \\
\addlinespace
$d=2^6 3^2$ & \textbf{Dual:} $(12,9,8,7;36)$ \#52 & & \\*
 & $(1,1,1,1;4)$ \#1 & $x^3z+y^4+z^3w+w^4$ & 1 \\
\midrule
\rowcolor{gray!15}
\multicolumn{4}{l}{$n=28$ \qquad $\varphi(n)=12$} \\*
$d=1$ & \textbf{Dual:} $(14,9,4,1;28)$ \#45 & & \\*
 & $(21,14,6,1;42)$ \#14 & $x^2+y^3+z^7+yw^{28}$ & 1 \\*
 & $(10,7,3,1;21)$ \#28 & $x^2w+y^3+z^7+yw^{14}$ & 1 \\*
 & $(14,9,4,1;28)$ \#45 & $x^2+y^3w+z^7+yw^{19}$ & 1 \\*
 & $(18,12,5,1;36)$ \#51 & $x^2+y^3+z^7w+yw^{24}$ & 1 \\
\addlinespace
$d=2^6$ & \textbf{Dual:} $(14,7,4,3;28)$ \#35 & & \\*
 & $(4,2,1,1;8)$ \#7 & $x^2+y^4+z^7w+w^8$ & 2 \\*
 & $(4,2,1,1;8)$ \#7 & $x^2+xy^2+z^7w+w^8$ & 1 \\*
 & $(7,3,2,2;14)$ \#32 & $x^2+y^4z+z^7+w^7$ & 1 \\*
 & $(3,2,1,1;7)$ \#66 & $x^2z+xy^2+z^7+w^7$ & 1 \\
\addlinespace
 & \textbf{Dual:} $(11,7,6,4;28)$ \#61 & & \\*
 & $(4,2,1,1;8)$ \#7 & $x^2+y^4+xz^4+zw^7$ & 1 \\
\midrule
\rowcolor{gray!15}
\multicolumn{4}{l}{$n=26,13$ \qquad $\varphi(n)=12$} \\*
$d=13$ & \textbf{Dual:} $(13,6,5,2;26)$ \#76 & & \\*
 & $(8,4,3,1;16)$ \#37 & $x^2+y^4+yz^4+zw^{13}$ & 1 \\
\addlinespace
 & \textbf{Dual:} $(13,7,5,1;26)$ \#77 & & \\*
 & $(15,10,4,1;30)$ \#50 & $x^2+y^3+yz^5+zw^{26}$ & 1 \\*
 & $(7,5,2,1;15)$ \#72 & $x^2w+y^3+yz^5+zw^{13}$ & 1 \\*
 & $(11,7,3,1;22)$ \#82 & $x^2+y^3w+yz^5+zw^{19}$ & 1 \\
\addlinespace
 & \textbf{Dual:} $(13,8,3,2;26)$ \#81 & & \\*
 & $(9,5,3,1;18)$ \#39 & $x^2+y^3z+z^6+yw^{13}$ & 1 \\
\addlinespace
 & \textbf{Dual:} $(5,4,3,1;13)$ \#87 & & \\*
 & $(8,4,3,1;16)$ \#37 & $x^2+xy^2+yz^4+zw^{13}$ & 1 \\*
 & $(9,5,3,1;18)$ \#39 & $x^2+y^3z+xz^3+yw^{13}$ & 1 \\*
 & $(5,4,3,1;13)$ \#87 & $x^2z+xy^2+yz^3+w^{13}$ & 1 \\*
 & $(5,3,2,1;11)$ \#89 & $x^2w+xy^2+yz^4+zw^{9}$ & 1 \\*
 & $(5,3,2,1;11)$ \#89 & $x^2w+y^3z+xz^3+yw^{8}$ & 1 \\
\end{longtable}

\begin{longtable}{llll}
\caption{Every possible invertible polynomial grouped by $\varphi(n)$ and dual weight system, listed according to $n$, for $\varphi(n)<11$.}\label{tab:weight-systems2}\\
\toprule
 & Weight system & Polynomial & $SL_W/J_W$ \\
\midrule
\endfirsthead
\toprule
 & Weight system & Polynomial & $SL_W/J_W$ \\
\midrule
\endhead
\midrule
\multicolumn{4}{r}{\emph{Continued on next page}} \\
\endfoot
\bottomrule
\endlastfoot
\rowcolor{gray!15}
\multicolumn{4}{l}{$n=22,11$ \qquad $\varphi(n)=10$} \\*
$d=11$ & \textbf{Dual:} $(11,6,4,1;22)$ \#78 &  &  \\*
 & $(11,6,4,1;22)$ \#78 & $x^2+y^3z+yz^4+w^{22}$ & 1 \\*
 & $(5,3,2,1;11)$ \#89 & $x^2w+y^3z+yz^4+w^{11}$ & 1 \\
\addlinespace
 & \textbf{Dual:} $(11,7,3,1;22)$ \#82 &  &  \\*
 & $(15,8,6,1;30)$ \#38 & $x^2+y^3z+z^5+yw^{22}$ & 1 \\*
 & $(7,4,3,1;15)$ \#71 & $x^2w+y^3z+z^5+yw^{11}$ & 1 \\*
 & $(13,7,5,1;26)$ \#77 & $x^2+y^3z+z^5w+yw^{19}$ & 1 \\
\addlinespace
 & \textbf{Dual:} $(5,3,2,1;11)$ \#89 &  &  \\*
 & $(6,5,4,1;16)$ \#58 & $x^2z+xy^2+z^4+yw^{11}$ & 1 \\*
 & $(7,6,4,1;18)$ \#60 & $x^2z+y^3+yz^3+xw^{11}$ & 1 \\*
 & $(11,6,4,1;22)$ \#78 & $x^2+y^3z+yz^4+xw^{11}$ & 1 \\*
 & $(5,4,3,1;13)$ \#87 & $x^2z+xy^2+z^4w+yw^{9}$ & 1 \\*
 & $(5,4,3,1;13)$ \#87 & $x^2z+y^3w+yz^3+xw^{8}$ & 1 \\*
 & $(5,3,2,1;11)$ \#89 & $x^2w+y^3z+yz^4+xw^{6}$ & 1 \\
\midrule
\rowcolor{gray!15}
\multicolumn{4}{l}{$n=30,15$ \qquad $\varphi(n)=8$} \\*
$d=5^2$ & \textbf{Dual:} $(15,10,3,2;30)$ \#11 &  &  \\*
 & $(15,10,3,2;30)$ \#11 & $x^2+y^3+z^{10}+w^{15}$ & 1 \\*
 & $(6,5,3,1;15)$ \#22 & $x^2z+y^3+z^5+w^{15}$ & 1 \\*
 & $(5,3,1,1;10)$ \#42 & $x^2+y^3w+z^{10}+w^{10}$ & 2 \\*
 & $(4,3,2,1;10)$ \#63 & $x^2z+y^3w+z^5+w^{10}$ & 1 \\
\addlinespace
 & \textbf{Dual:} $(5,4,3,3;15)$ \#15 &  &  \\*
 & $(2,2,1,1;6)$ \#3 & $x^3+y^3+yz^4+zw^5$ & 2 \\*
 & $(5,5,3,2;15)$ \#17 & $x^3+y^3+z^5+yw^5$ & 1 \\
\addlinespace
 & \textbf{Dual:} $(6,5,3,1;15)$ \#22 &  &  \\*
 & $(15,10,3,2;30)$ \#11 & $x^2+y^3+xz^5+w^{15}$ & 1 \\*
 & $(6,5,3,1;15)$ \#22 & $x^2z+y^3+xz^3+w^{15}$ & 1 \\*
 & $(4,3,1,1;9)$ \#25 & $x^2w+y^3+xz^5+w^9$ & 2 \\*
 & $(5,3,1,1;10)$ \#42 & $x^2+y^3w+xz^5+w^{10}$ & 2 \\*
 & $(4,3,2,1;10)$ \#63 & $x^2z+y^3w+xz^3+w^{10}$ & 3 \\
\addlinespace
 & \textbf{Dual:} $(15,10,4,1;30)$ \#50 &  &  \\*
 & $(15,8,6,1;30)$ \#38 & $x^2+y^3z+z^5+w^{30}$ & 1 \\*
 & $(7,4,3,1;15)$ \#71 & $x^2w+y^3z+z^5+w^{15}$ & 1 \\*
 & $(13,7,5,1;26)$ \#77 & $x^2+y^3z+z^5w+w^{26}$ & 1 \\
\addlinespace
 & \textbf{Dual:} $(7,5,2,1;15)$ \#72 &  &  \\*
 & $(9,8,6,1;24)$ \#20 & $x^2z+y^3+z^4+xw^{15}$ & 1 \\*
 & $(15,8,6,1;30)$ \#38 & $x^2+y^3z+z^5+xw^{15}$ & 1 \\*
 & $(6,5,4,1;16)$ \#58 & $x^2z+y^3w+z^4+xw^{10}$ & 1 \\*
 & $(8,7,5,1;21)$ \#59 & $x^2z+y^3+z^4w+xw^{13}$ & 1 \\*
 & $(7,4,3,1;15)$ \#71 & $x^2w+y^3z+z^5+xw^{8}$ & 1 \\*
 & $(13,7,5,1;26)$ \#77 & $x^2+y^3z+z^5w+xw^{13}$ & 1 \\
\addlinespace
$d=3^4$ & \textbf{Dual:} $(5,5,3,2;15)$ \#17 &  &  \\*
 & $(2,2,1,1;6)$ \#3 & $x^3+y^3+z^5w+w^6$ & 3 \\*
 & $(2,2,1,1;6)$ \#3 & $x^2y+xy^2+z^5w+w^6$ & 1 \\*
 & $(3,1,1,1;6)$ \#5 & $x^2+xy^3+z^5w+w^6$ & 2 \\*
 & $(5,4,3,3;15)$ \#15 & $x^3+y^3z+z^5+w^5$ & 1 \\*
 & $(2,1,1,1;5)$ \#21 & $x^2z+xy^3+z^5+w^5$ & 2 \\
\addlinespace
 & \textbf{Dual:} $(15,6,5,4;30)$ \#29 &  &  \\*
 & $(2,2,1,1;6)$ \#3 & $x^2y+y^3+z^5w+w^6$ & 1 \\*
 & $(3,1,1,1;6)$ \#5 & $x^2+y^5w+z^6+w^6$ & 2 \\
\addlinespace
 & \textbf{Dual:} $(15,7,6,2;30)$ \#34 &  &  \\*
 & $(10,5,4,1;20)$ \#9 & $x^2+y^4+z^5+yw^{15}$ & 1 \\*
 & $(8,4,3,1;16)$ \#37 & $x^2+y^4+z^5w+yw^{12}$ & 1 \\
\addlinespace
 & \textbf{Dual:} $(15,8,6,1;30)$ \#38 &  &  \\*
 & $(15,10,4,1;30)$ \#50 & $x^2+y^3+yz^5+w^{30}$ & 1 \\*
 & $(7,5,2,1;15)$ \#72 & $x^2w+y^3+yz^5+w^{15}$ & 1 \\*
 & $(11,7,3,1;22)$ \#82 & $x^2+y^3w+yz^5+w^{22}$ & 1 \\
\addlinespace
 & \textbf{Dual:} $(7,4,3,1;15)$ \#71 &  &  \\*
 & $(10,5,4,1;20)$ \#9 & $x^2+xy^2+z^5+yw^{15}$ & 1 \\*
 & $(8,4,3,1;16)$ \#37 & $x^2+xy^2+z^5w+yw^{12}$ & 1 \\*
 & $(15,10,4,1;30)$ \#50 & $x^2+y^3+yz^5+xw^{15}$ & 1 \\*
 & $(7,4,3,1;15)$ \#71 & $x^2w+xy^2+z^5+yw^{11}$ & 1 \\*
 & $(7,5,2,1;15)$ \#72 & $x^2w+y^3+yz^5+xw^{8}$ & 1 \\*
 & $(11,7,3,1;22)$ \#82 & $x^2+y^3w+yz^5+xw^{11}$ & 1 \\
\midrule
\rowcolor{gray!15}
\multicolumn{4}{l}{$n=30$} \\*
$d=2^8 3^4$ & \textbf{Dual:} $(11,8,6,5;30)$ \#56 &  &  \\*
 & $(3,1,1,1;6)$ \#5 & $x^2+xy^3+yz^5+w^6$ &  1\\
\addlinespace
$d=2^8 5^2$ & \textbf{Dual:} $(13,10,4,3;30)$ \#68 &  &  \\*
 & $(5,3,1,1;10)$ \#42 & $x^2+y^3w+z^{10}+xw^5$ & 1 \\
\midrule
\rowcolor{gray!15}
\multicolumn{4}{l}{$n=24$ \qquad $\varphi(n)=8$} \\*
$d=2^2$ & \textbf{Dual:} $(12,8,3,1;24)$ \#13 &  &  \\*
 & $(12,8,3,1;24)$ \#13 & $x^2+y^3+z^8+w^{24}$ & 2 \\*
 & $(9,8,6,1;24)$ \#20 & $x^2z+y^3+z^4+w^{24}$ & 1 \\*
 & $(11,8,3,2;24)$ \#27 & $x^2w+y^3+z^8+w^{12}$ & 1 \\*
 & $(8,5,2,1;16)$ \#44 & $x^2+y^3w+z^8+w^{16}$ & 2 \\*
 & $(21,14,5,2;42)$ \#49 & $x^2+y^3+z^8w+w^{21}$ & 1 \\*
 & $(6,5,4,1;16)$ \#58 & $x^2z+y^3w+z^4+w^{16}$ & 1 \\*
 & $(8,7,5,1;21)$ \#59 & $x^2z+y^3+z^4w+w^{21}$ & 1 \\
\addlinespace
$d=2^6$ & \textbf{Dual:} $(8,7,6,3;24)$ \#16 &  &  \\*
 & $(4,4,3,1;12)$ \#4 & $x^3+y^3+z^4+yw^8$ & 1 \\*
 & $(3,3,2,1;9)$ \#18 & $x^3+y^3+z^4w+yw^6$ & 1 \\
\addlinespace
 & \textbf{Dual:} $(9,8,6,1;24)$ \#20 &  &  \\*
 & $(12,8,3,1;24)$ \#13 & $x^2+y^3+xz^4+w^{24}$ & 1 \\*
 & $(8,5,2,1;16)$ \#44 & $x^2+y^3w+xz^4+w^{16}$ & 1 \\*
 & $(7,5,2,1;15)$ \#72 & $x^2w+y^3+xz^4+w^{15}$ & 1 \\
\addlinespace
 & \textbf{Dual:} $(11,8,3,2;24)$ \#27 &  &  \\*
 & $(12,8,3,1;24)$ \#13 & $x^2+y^3+z^8+xw^{12}$ & 1 \\*
 & $(8,5,2,1;16)$ \#44 & $x^2+y^3w+z^8+xw^{8}$ & 1 \\
\addlinespace
$d=2^2 3^4$ & \textbf{Dual:} $(12,7,3,2;24)$ \#41 &  &  \\*
 & $(6,4,1,1;12)$ \#10 & $x^2+y^3+yz^8+w^{12}$ & 2 \\*
 & $(5,4,2,1;12)$ \#24 & $x^2z+y^3+yz^4+w^{12}$ & 1 \\*
 & $(5,4,2,1;12)$ \#24 & $x^2z+y^3+z^6+yw^8$ & 1 \\
\addlinespace
$d=2^6 3^4$ & \textbf{Dual:} $(12,5,4,3;24)$ \#31 &  &  \\*
 & $(4,2,1,1;8)$ \#7 & $x^2+y^4+yz^6+w^8$ & 2 \\*
 & $(3,2,2,1;8)$ \#19 & $x^2z+y^4+yz^3+w^8$ & 1 \\*
 & $(3,2,2,1;8)$ \#19 & $x^2y+y^4+z^4+zw^6$ & 1 \\
\addlinespace
 & \textbf{Dual:} $(9,6,5,4;24)$ \#57 &  &  \\*
 & $(2,2,1,1;6)$ \#3 & $x^3+xy^2+yz^4+w^6$ & 1 \\*
 & $(4,2,1,1;8)$ \#7 & $x^2+y^4+xz^4+yw^6$ & 1 \\
\addlinespace
 & \textbf{Dual:} $(10,7,4,3;24)$ \#64 &  &  \\*
 & $(4,2,1,1;8)$ \#7 & $x^2+xy^2+yz^6+w^8$ & 1 \\*
 & $(6,4,1,1;12)$ \#10 & $x^2+y^3+xz^{6}+yw^{8}$ & 1 \\
\midrule
\rowcolor{gray!15}
\multicolumn{4}{l}{$n=20$ \qquad $\varphi(n)=8$} \\*
$d=2^4$ & \textbf{Dual:} $(10,5,4,1;20)$ \#9 &  &  \\*
 & $(10,5,4,1;20)$ \#9 & $x^2+xy^2+z^5+w^{20}$ & 1 \\*
 & $(10,5,4,1;20)$ \#9 & $x^2+y^4+z^5+w^{20}$ & 2 \\*
 & $(9,5,4,2;20)$ \#26 & $x^2w+y^4+z^5+w^{10}$ & 1 \\*
 & $(15,7,6,2;30)$ \#34 & $x^2+y^4w+z^5+w^{15}$ & 1 \\*
 & $(8,4,3,1;16)$ \#37 & $x^2+xy^2+z^5w+w^{16}$ & 1 \\*
 & $(8,4,3,1;16)$ \#37 & $x^2+y^4+z^5w+w^{16}$ & 2 \\*
 & $(7,4,3,1;15)$ \#71 & $x^2w+xy^2+z^5+w^{15}$ & 1 \\
\addlinespace
 & \textbf{Dual:} $(9,5,4,2;20)$ \#26 &  &  \\*
 & $(10,5,4,1;20)$ \#9 & $x^2+y^4+z^5+xw^{10}$ & 1 \\*
 & $(8,4,3,1;16)$ \#37 & $x^2+y^4+z^5w+xw^8$ & 1 \\
\addlinespace
 & \textbf{Dual:} $(8,5,4,3;20)$ \#62 &  &  \\*
 & $(5,2,2,1;10)$ \#6 & $x^2+y^4z+z^5+xw^{5}$ & 1 \\*
 & $(3,2,2,1;8)$ \#19 & $x^2z+y^4+z^4+xw^5$ & 1 \\*
 & $(2,1,1,1;5)$ \#21 & $x^2z+y^4w+xz^3+w^5$ & 1 \\
\addlinespace
$d=2^4 5^2$ & \textbf{Dual:} $(10,5,3,2;20)$ \#36 &  &  \\*
 & $(5,2,2,1;10)$ \#6 & $x^2+y^4z+z^5+w^{10}$ & 2 \\*
 & $(6,3,2,1;12)$ \#8 & $x^2+y^4+z^6+zw^{10}$ & 2 \\*
 & $(6,3,2,1;12)$ \#8 & $x^2+xy^2+z^6+zw^{10}$ & 2 \\*
 & $(2,1,1,1;5)$ \#21 & $x^2w+y^4z+z^5+w^5$ & 2 \\*
 & $(5,3,2,2;12)$ \#23 & $x^2w+y^4+z^6+zw^5$ & 1 \\*
 & $(4,3,2,1;10)$ \#63 & $x^2z+xy^2+z^5+w^{10}$ & 1 \\
\addlinespace
 & \textbf{Dual:} $(7,6,5,2;20)$ \#55 &  &  \\*
 & $(6,3,2,1;12)$ \#8 & $x^2+y^4+xz^3+zw^{10}$ & 1 \\
\midrule
\rowcolor{gray!15}
\multicolumn{4}{l}{$n=16$ \qquad $\varphi(n)=8$} \\*
$d=2^2$ & \textbf{Dual:} $(8,5,2,1;16)$ \#44 &  &  \\*
 & $(12,8,3,1;24)$ \#13 & $x^2+y^3+z^8+yw^{16}$ & 2 \\*
 & $(9,8,6,1;24)$ \#20 & $x^2z+y^3+z^4+yw^{16}$ & 1 \\*
 & $(11,8,3,2;24)$ \#27 & $x^2w+y^3+z^8+yw^{8}$ & 1 \\*
 & $(8,5,2,1;16)$ \#44 & $x^2+y^3w+z^8+yw^{11}$ & 2 \\*
 & $(21,14,5,2;42)$ \#49 & $x^2+y^3+z^8w+yw^{14}$ & 1 \\*
 & $(6,5,4,1;16)$ \#58 & $x^2z+y^3w+z^4+yw^{11}$ & 1 \\*
 & $(8,7,5,1;21)$ \#59 & $x^2z+y^3+z^4w+yw^{14}$ & 1 \\
\addlinespace
$d=2^4$ & \textbf{Dual:} $(8,4,3,1;16)$ \#37 &  &  \\*
 & $(10,5,4,1;20)$ \#9 & $x^2+y^4+z^5+zw^{16}$ & 2 \\*
 & $(10,5,4,1;20)$ \#9 & $x^2+xy^2+z^5+zw^{16}$ & 1 \\*
 & $(9,5,4,2;20)$ \#26 & $x^2w+y^4+z^5+zw^8$ & 1 \\*
 & $(15,7,6,2;30)$ \#34 & $x^2+y^4w+z^5+zw^{12}$ & 1 \\*
 & $(8,4,3,1;16)$ \#37 & $x^2+xy^2+z^5w+zw^{13}$ & 1 \\*
 & $(8,4,3,1;16)$ \#37 & $x^2+y^4+z^5w+zw^{13}$ & 2 \\*
 & $(8,4,3,1;16)$ \#37 & $x^2+y^4+yz^4+w^{16}$ & 2 \\*
 & $(6,5,4,1;16)$ \#58 & $x^2z+xy^2+z^4+w^{16}$ & 1 \\*
 & $(7,4,3,2;16)$ \#69 & $x^2w+y^4+yz^4+w^{8}$ & 1 \\*
 & $(7,4,3,1;15)$ \#71 & $x^2w+xy^2+z^5+zw^{12}$ & 1 \\*
 & $(13,6,5,2;26)$ \#76 & $x^2+y^4w+yz^4+w^{13}$ & 1 \\*
 & $(5,4,3,1;13)$ \#87 & $x^2z+xy^2+z^4w+w^{13}$ & 1 \\
\addlinespace
$d=2^6$ & \textbf{Dual:} $(6,5,4,1;16)$ \#58 &  &  \\*
 & $(12,8,3,1;24)$ \#13 & $x^2+y^3+xz^4+yw^{16}$ & 1 \\*
 & $(8,4,3,1;16)$ \#37 & $x^2+xy^2+yz^4+w^{16}$ & 1 \\*
 & $(8,5,2,1;16)$ \#44 & $x^2+y^3w+xz^4+yw^{11}$ & 1 \\*
 & $(7,5,2,1;15)$ \#72 & $x^2w+y^3+xz^4+yw^{10}$ & 1 \\*
 & $(5,3,2,1;11)$ \#89 & $x^2w+xy^2+yz^4+w^{11}$ & 1 \\
\addlinespace
 & \textbf{Dual:} $(7,4,3,2;16)$ \#69 &  &  \\*
 & $(4,4,3,1;12)$ \#4 & $x^3+xy^2+z^4+yw^8$ & 1 \\*
 & $(3,3,2,1;9)$ \#18 & $x^3+xy^2+z^4w+yw^{6}$ & 1 \\*
 & $(8,4,3,1;16)$ \#37 & $x^2+y^4+yz^4+xw^{8}$ & 1 \\
\midrule
\rowcolor{gray!15}
\multicolumn{4}{l}{$n=18,9$ \qquad $\varphi(n)=6$} \\*
$d=3$ & \textbf{Dual:} $(9,6,2,1;18)$ \#12 &  &  \\*
 & $(9,6,2,1;18)$ \#12 & $x^2+y^3+z^9+w^{18}$ & 3 \\*
 & $(4,3,1,1;9)$ \#25 & $x^2w+y^3+z^9+w^9$ & 3 \\*
 & $(9,5,3,1;18)$ \#39 & $x^2+y^3z+z^6+w^{18}$ & 2 \\*
 & $(18,11,4,3;36)$ \#43 & $x^2+y^3w+z^9+w^{12}$ & 1 \\*
 & $(24,16,5,3;48)$ \#48 & $x^2+y^3+z^9w+w^{16}$ & 1 \\*
 & $(8,5,3,2;18)$ \#70 & $x^2w+y^3z+z^6+w^{9}$ & 1 \\*
 & $(16,9,5,2;32)$ \#79 & $x^2+y^3z+z^6w+w^{16}$ & 1 \\
\addlinespace

& \textbf{Dual:} $(4,3,1,1;9)$ \#25 &  &  \\*
 & $(9,6,2,1;18)$ \#12 & $x^2+y^3+z^9+xw^9$ & 3 \\*
 & $(6,5,3,1;15)$ \#22 & $x^2z+y^3+z^5+xw^9$ & 2 \\*
 & $(4,3,1,1;9)$ \#25 & $x^2w+y^3+z^9+xw^5$ & 3 \\*
 & $(9,5,3,1;18)$ \#39 & $x^2+y^3z+z^6+xw^9$ & 2 \\*
 & $(18,11,4,3;36)$ \#43 & $x^2+y^3w+z^9+xw^6$ & 1 \\*
 & $(24,16,5,3;48)$ \#48 & $x^2+y^3+z^9w+xw^8$ & 1 \\*
 & $(4,3,2,1;10)$ \#63 & $x^2z+y^3w+z^5+xw^6$ & 2 \\*
 & $(8,5,3,2;18)$ \#70 & $x^2w+y^3z+z^6+xw^5$ & 1 \\*
 & $(16,9,5,2;32)$ \#79 & $x^2+y^3z+z^6w+xw^8$ & 1 \\*
 & $(11,9,5,2;27)$ \#88 & $x^2z+y^3+z^5w+xw^8$ & 1 \\
\addlinespace
$d=3^3$ & \textbf{Dual:} $(3,3,2,1;9)$ \#18 &  &  \\*
 & $(4,4,3,1;12)$ \#4 & $x^3+y^3+z^4+zw^9$ & 3 \\*
 & $(4,4,3,1;12)$ \#4 & $x^2y+xy^2+z^4+zw^{9}$ & 1 \\*
 & $(6,3,2,1;12)$ \#8 & $x^2+y^4+xz^3+yw^{9}$ & 2 \\*
 & $(8,7,6,3;24)$ \#16 & $x^3+y^3w+z^4+zw^6$ & 1 \\*
 & $(3,3,2,1;9)$ \#18 & $x^3+y^3+z^4w+zw^7$ & 3 \\*
 & $(3,3,2,1;9)$ \#18 & $x^3+y^3+xz^3+w^9$ & 3 \\*
 & $(3,3,2,1;9)$ \#18 & $x^3+xy^2+yz^3+w^9$ & 2 \\*
 & $(3,3,2,1;9)$ \#18 & $x^2y+xy^2+z^4w+zw^{7}$ & 1 \\*
 & $(9,4,3,2;18)$ \#33 & $x^2+y^4w+xz^3+yw^{7}$ & 1 \\*
 & $(6,5,4,3;18)$ \#53 & $x^3+y^3w+xz^3+w^{6}$ & 1 \\*
 & $(7,6,5,3;21)$ \#54 & $x^3+y^3w+yz^3+w^7$ & 1 \\*
 & $(7,4,3,2;16)$ \#69 & $x^2w+y^4+xz^3+yw^{6}$ & 1 \\*
 & $(5,4,3,2;14)$ \#85 & $x^2y+y^3w+xz^3+w^{7}$ & 1 \\
\addlinespace

& \textbf{Dual:} $(9,4,3,2;18)$ \#33 &  &  \\*
 & $(4,4,3,1;12)$ \#4 & $x^2y+y^3+z^4+zw^{9}$ & 1 \\*
 & $(6,3,2,1;12)$ \#8 & $x^2+y^4+z^6+yw^{9}$ & 2 \\*
 & $(3,3,2,1;9)$ \#18 & $x^3+xy^2+z^4w+zw^{7}$ & 1 \\*
 & $(9,4,3,2;18)$ \#33 & $x^2+y^4w+z^6+yw^{7}$ & 1 \\
\addlinespace

& \textbf{Dual:} $(9,5,3,1;18)$ \#39 &  &  \\*
 & $(9,6,2,1;18)$ \#12 & $x^2+y^3+yz^6+w^{18}$ & 2 \\*
 & $(4,3,1,1;9)$ \#25 & $x^2z+y^3+z^9+yw^6$ & 2 \\*
 & $(7,6,4,1;18)$ \#60 & $x^2z+y^3+yz^3+w^{18}$ & 1 \\*
 & $(13,8,3,2;26)$ \#81 & $x^2+y^3w+yz^6+w^{13}$ & 1 \\*
 & $(5,4,3,1;13)$ \#87 & $x^2z+y^3w+yz^3+w^{13}$ & 1 \\
\midrule
\rowcolor{gray!15}
\multicolumn{4}{l}{$n=18$} \\*
$d=2^6 3$ & \textbf{Dual:} $(6,5,4,3;18)$ \#53 &  &  \\*
 & $(3,3,2,1;9)$ \#18 & $x^3+y^3+xz^3+yw^{6}$ & 1 \\
\addlinespace

& \textbf{Dual:} $(7,6,4,1;18)$ \#60 &  &  \\*
 & $(9,5,3,1;18)$ \#39 & $x^2+y^3z+xz^3+w^{18}$ & 1 \\*
 & $(5,3,2,1;11)$ \#89 & $x^2w+y^3z+xz^3+w^{11}$ & 1 \\
\addlinespace
$d=2^6 3^3$ & \textbf{Dual:} $(8,5,3,2;18)$ \#70 &  &  \\*
 & $(6,3,2,1;12)$ \#8 & $x^2+xy^2+z^6+yw^{9}$ & 1 \\*
 & $(9,6,2,1;18)$ \#12 & $x^2+y^3+yz^6+xw^{9}$ & 1 \\*
 & $(4,3,1,1;9)$ \#25 & $x^2z+y^3+xz^5+yw^6$ & 1 \\
\midrule
\rowcolor{gray!15}
\multicolumn{4}{l}{$n=14,7$ \qquad $\varphi(n)=6$} \\*
$d=7$ & \textbf{Dual:} $(7,3,2,2;14)$ \#32 &  &  \\*
 & $(4,2,1,1;8)$ \#7 & $x^2+y^4+yz^6+zw^7$ & 3 \\*
 & $(14,7,4,3;28)$ \#35 & $x^2+y^4+z^7+yw^7$ & 1 \\
\addlinespace
 & \textbf{Dual:} $(7,4,2,1;14)$ \#40 &  &  \\*
 & $(7,4,2,1;14)$ \#40 & $x^2+y^3z+yz^{5}+w^{14}$ & 2 \\*
 & $(5,3,1,1;10)$ \#42 & $x^2+y^3z+z^{10}+yw^7$ & 3 \\*
 & $(21,14,4,3;42)$ \#47 & $x^2+y^3+yz^{7}+w^{14}$ & 1 \\*
 & $(3,2,1,1;7)$ \#66 & $x^2w+y^3z+yz^{5}+w^{7}$ & 2 \\*
 & $(9,7,3,2;21)$ \#67 & $x^2z+y^3+z^{7}+yw^{7}$ & 1 \\
\addlinespace
 & \textbf{Dual:} $(3,2,1,1;7)$ \#66 &  &  \\*
 & $(4,2,1,1;8)$ \#7 & $x^2+xy^2+yz^6+zw^7$ & 3 \\*
 & $(5,4,2,1;12)$ \#24 & $x^2z+y^3+yz^4+xw^7$ & 2 \\*
 & $(14,7,4,3;28)$ \#35 & $x^2+xy^2+z^7+yw^7$ & 1 \\*
 & $(7,4,2,1;14)$ \#40 & $x^2+y^3z+yz^{5}+xw^{7}$ & 2 \\*
 & $(5,3,1,1;10)$ \#42 & $x^2+y^3z+xz^5+yw^{7}$ & 3 \\*
 & $(21,14,4,3;42)$ \#47 & $x^2+y^3+yz^{7}+xw^{7}$ & 1 \\*
 & $(4,3,2,1;10)$ \#63 & $x^2z+xy^2+z^5+yw^{7}$ & 2 \\*
 & $(3,2,1,1;7)$ \#66 & $x^2z+y^3w+xz^4+yw^{5}$ & 2 \\*
 & $(3,2,1,1;7)$ \#66 & $x^2w+xy^2+z^7+yw^5$ & 3 \\*
 & $(9,7,3,2;21)$ \#67 & $x^2z+y^3+xz^4+yw^{7}$ & 1 \\*
 & $(7,5,3,2;17)$ \#95 & $x^2z+xy^2+z^5w+yw^{6}$ & 1 \\*
 & $(7,5,3,2;17)$ \#95 & $x^2z+y^3w+yz^4+xw^{5}$ & 1 \\
\midrule
\rowcolor{gray!15}
\multicolumn{4}{l}{$n=14$} \\*
$d=2^6 7$ & \textbf{Dual:} $(5,4,3,2;14)$ \#85 &  &  \\*
 & $(3,3,2,1;9)$ \#18 & $x^3+xy^2+yz^3+zw^{7}$ & 1 \\
\midrule
\rowcolor{gray!15}
\multicolumn{4}{l}{$n=12$ \qquad $\varphi(n)=4$} \\*
$d=1$ & \textbf{Dual:} $(6,4,1,1;12)$ \#10 &  &  \\*
 & $(6,4,1,1;12)$ \#10 & $x^2+y^3+z^{11}w+zw^{11}$ & 5 \\*
 & $(6,4,1,1;12)$ \#10 & $x^2+y^3+z^{12}+w^{12}$ & 6 \\*
 & $(5,4,2,1;12)$ \#24 & $x^2z+y^3+z^6+w^{12}$ & 3 \\*
 & $(12,7,3,2;24)$ \#41 & $x^2+y^3z+z^8+w^{12}$ & 2 \\*
 & $(33,22,6,5;66)$ \#46 & $x^2+y^3+z^{11}+zw^{12}$ & 1 \\*
 & $(10,7,4,3;24)$ \#64 & $x^2z+y^3w+z^{6}+w^{8}$ & 1 \\*
 & $(14,11,5,3;33)$ \#65 & $x^2z+y^3+z^6w+w^{11}$ & 1 \\*
 & $(22,13,5,4;44)$ \#80 & $x^2+y^3z+z^8w+w^{11}$ & 1 \\
\addlinespace
$d=2^4$ & \textbf{Dual:} $(4,3,3,2;12)$ \#2 &  &  \\*
 & $(1,1,1,1;4)$ \#1 & $x^3w+y^4+z^4+w^4$ & $\ZZ/4\ZZ$ \\*
 & $(1,1,1,1;4)$ \#1 & $x^3w+y^3z+yz^3+w^4$ & 2 \\*
 & $(4,3,3,2;12)$ \#2 & $x^3+y^3z+yz^3+w^6$ & 1 \\*
 & $(4,3,3,2;12)$ \#2 & $x^3+y^4+z^4+w^6$ & 2 \\*
 & $(4,3,3,2;12)$ \#2 & $x^3+y^3z+z^4+xw^4$ & 1 \\*
 & $(2,2,1,1;6)$ \#3 & $x^3+y^3+yz^4+w^6$ & 3 \\
\addlinespace
 & \textbf{Dual:} $(5,4,2,1;12)$ \#24 &  &  \\*
 & $(6,4,1,1;12)$ \#10 & $x^2+y^3+xz^6+w^{12}$ & 3 \\*
 & $(12,7,3,2;24)$ \#41 & $x^2+y^3z+xz^4+w^{12}$ & 1 \\*
 & $(12,7,3,2;24)$ \#41 & $x^2+y^3z+z^8+xw^6$ & 1 \\*
 & $(3,2,1,1;7)$ \#66 & $x^2w+y^3z+xz^4+w^7$ & 2 \\*
 & $(9,7,3,2;21)$ \#67 & $x^2z+y^3+z^7+xw^6$ & 1 \\
\addlinespace
$d=2^2 3^2$ & \textbf{Dual:} $(4,4,3,1;12)$ \#4 &  &  \\*
 & $(4,4,3,1;12)$ \#4 & $x^3+y^3+z^4+w^{12}$ & 3 \\*
 & $(4,4,3,1;12)$ \#4 & $x^2y+xy^2+z^4+w^{12}$ & 1 \\*
 & $(6,3,2,1;12)$ \#8 & $x^2+y^4+xz^3+w^{12}$ & 2 \\*
 & $(8,7,6,3;24)$ \#16 & $x^3+y^3w+z^4+w^8$ & 1 \\*
 & $(3,3,2,1;9)$ \#18 & $x^3+y^3+z^4w+w^9$ & 3 \\*
 & $(3,3,2,1;9)$ \#18 & $x^2y+xy^2+z^4w+w^{9}$ & 1 \\*
 & $(9,4,3,2;18)$ \#33 & $x^2+y^4w+xz^3+w^{9}$ & 1 \\*
 & $(7,4,3,2;16)$ \#69 & $x^2w+y^4+xz^3+w^8$ & 1 \\
\addlinespace
 & \textbf{Dual:} $(6,3,2,1;12)$ \#8 &  &  \\*
 & $(4,4,3,1;12)$ \#4 & $x^2y+y^3+z^4+w^{12}$ & 2 \\*
 & $(6,3,2,1;12)$ \#8 & $x^2+y^4+z^6+w^{12}$ & $\ZZ/2\ZZ\times\ZZ/2\ZZ$ \\*
 & $(6,3,2,1;12)$ \#8 & $x^2+xy^2+z^6+w^{12}$ & 2 \\*
 & $(3,3,2,1;9)$ \#18 & $x^3+xy^2+z^4w+w^{9}$ & 2 \\*
 & $(5,3,2,2;12)$ \#23 & $x^2w+y^4+z^6+w^6$ & 2 \\*
 & $(9,4,3,2;18)$ \#33 & $x^2+y^4w+z^6+w^{9}$ & 2 \\*
 & $(10,5,3,2;20)$ \#36 & $x^2+xy^2+z^6w+w^{10}$ & 2 \\*
 & $(10,5,3,2;20)$ \#36 & $x^2+y^4+z^6w+w^{10}$ & 2 \\*
 & $(7,6,5,2;20)$ \#55 & $x^2y+y^3w+z^4+w^{10}$ & 1 \\*
 & $(8,5,3,2;18)$ \#70 & $x^2w+xy^2+z^6+w^{9}$ & 1 \\
\addlinespace
 & \textbf{Dual:} $(5,3,2,2;12)$ \#23 &  &  \\*
 & $(6,3,2,1;12)$ \#8 & $x^2+y^4+z^6+xw^6$ & 2 \\*
 & $(10,5,3,2;20)$ \#36 & $x^2+y^4+z^6w+xw^5$ & 1 \\
\midrule
\rowcolor{gray!15}
\multicolumn{4}{l}{$n=10,5$ \qquad $\varphi(n)=4$} \\*
$d=5$ & \textbf{Dual:} $(5,2,2,1;10)$ \#6 &  &  \\*
 & $(5,2,2,1;10)$ \#6 & $x^2+y^5+z^5+w^{10}$ & 5 \\*
 & $(5,2,2,1;10)$ \#6 & $x^2+y^4z+yz^4+w^{10}$ & 3 \\*
 & $(2,1,1,1;5)$ \#21 & $x^2w+y^5+z^5+w^5$ & 5 \\*
 & $(2,1,1,1;5)$ \#21 & $x^2w+y^4z+yz^4+w^{5}$ & 3 \\*
 & $(20,8,7,5;40)$ \#30 & $x^2+y^5+z^5w+w^8$ & 1 \\*
 & $(10,5,3,2;20)$ \#36 & $x^2+y^4+yz^5+w^{10}$ & 2 \\*
 & $(8,5,4,3;20)$ \#62 & $x^2z+y^4+z^5+yw^{5}$ & 1 \\*
 & $(16,7,5,4;32)$ \#74 & $x^2+y^4w+yz^5+w^8$ & 1 \\
\addlinespace
 & \textbf{Dual:} $(2,1,1,1;5)$ \#21 &  &  \\*
 & $(2,2,1,1;6)$ \#3 & $x^2y+y^3+xz^4+zw^5$ & $\ZZ/4\ZZ$ \\*
 & $(5,2,2,1;10)$ \#6 & $x^2+y^5+z^5+xw^5$ & 5 \\*
 & $(5,2,2,1;10)$ \#6 & $x^2+y^4z+yz^4+xw^{5}$ & 3 \\*
 & $(5,5,3,2;15)$ \#17 & $x^2y+y^3+z^5+xw^5$ & 2 \\*
 & $(3,2,2,1;8)$ \#19 & $x^2y+y^3z+z^4+xw^5$ & 3 \\*
 & $(2,1,1,1;5)$ \#21 & $x^2w+y^5+z^5+xw^3$ & 5 \\*
 & $(2,1,1,1;5)$ \#21 & $x^2y+xy^3+z^4w+zw^4$ & 3 \\*
 & $(20,8,7,5;40)$ \#30 & $x^2+y^5+z^5w+xw^4$ & 1 \\*
 & $(10,5,3,2;20)$ \#36 & $x^2+y^4+yz^5+xw^5$ & 2 \\*
 & $(8,5,4,3;20)$ \#62 & $x^2z+y^4+xz^3+yw^5$ & 1 \\*
 & $(16,7,5,4;32)$ \#74 & $x^2+y^4w+yz^5+xw^4$ & 1 \\*
 & $(9,7,5,4;25)$ \#86 & $x^2y+y^3w+z^5+xw^4$ & 1 \\*
 & $(7,5,4,3;19)$ \#94 & $x^2y+y^3z+z^4w+xw^4$ & 1 \\
\addlinespace
 & \textbf{Dual:} $(5,3,1,1;10)$ \#42 &  &  \\*
 & $(15,10,3,2;30)$ \#11 & $x^2+y^3+z^{10}+yw^{10}$ & 2 \\*
 & $(6,5,3,1;15)$ \#22 & $x^2z+y^3+z^5+yw^{10}$ & 2 \\*
 & $(7,4,2,1;14)$ \#40 & $x^2+y^3z+z^{7}+yw^{10}$ & 3 \\*
 & $(5,3,1,1;10)$ \#42 & $x^2+y^3z+yz^7+w^{10}$ & $\ZZ/4\ZZ$ \\*
 & $(4,3,2,1;10)$ \#63 & $x^2z+y^3w+z^5+yw^{7}$ & 2 \\*
 & $(3,2,1,1;7)$ \#66 & $x^2z+y^3w+yz^5+w^{7}$ & 3 \\*
 & $(13,10,4,3;30)$ \#68 & $x^2z+y^3+yz^5+w^{10}$ & 1 \\*
 & $(27,18,5,4;54)$ \#83 & $x^2+y^3+z^{10}w+yw^9$ & 1 \\*
 & $(11,9,5,2;27)$ \#88 & $x^2z+y^3+z^5w+yw^{9}$ & 1 \\*
 & $(19,11,5,3;38)$ \#92 & $x^2+y^3z+z^7w+yw^9$ & 1 \\
\midrule
\rowcolor{gray!15}
\multicolumn{4}{l}{$n=10$} \\*
$d=2^4 5$ & \textbf{Dual:} $(4,3,2,1;10)$ \#63 &  &  \\*
 & $(15,10,3,2;30)$ \#11 & $x^2+y^3+xz^5+yw^{10}$ & 1 \\*
 & $(6,5,3,1;15)$ \#22 & $x^2z+y^3+xz^3+yw^{10}$ & 3 \\*
 & $(4,3,1,1;9)$ \#25 & $x^2z+y^3+yz^6+xw^5$ & 2 \\*
 & $(10,5,3,2;20)$ \#36 & $x^2+xy^2+yz^5+w^{10}$ & 1 \\*
 & $(5,3,1,1;10)$ \#42 & $x^2+y^3z+yz^7+xw^{5}$ & 2 \\*
 & $(4,3,2,1;10)$ \#63 & $x^2z+y^3w+xz^3+yw^{7}$ & 1 \\*
 & $(3,2,1,1;7)$ \#66 & $x^2w+xy^2+yz^5+w^{7}$ & 2 \\
\midrule
\rowcolor{gray!15}
\multicolumn{4}{l}{$n=8$ \qquad $\varphi(n)=4$} \\*
$d=2^2$ & \textbf{Dual:} $(4,2,1,1;8)$ \#7 &  &  \\*
 & $(4,2,1,1;8)$ \#7 & $x^2+y^4+z^8+w^8$ & $\ZZ/4\ZZ\times \ZZ/2\ZZ$ \\*
 & $(4,2,1,1;8)$ \#7 & $x^2+y^4+z^7w+zw^7$ & 6 \\*
 & $(4,2,1,1;8)$ \#7 & $x^2+xy^2+z^8+w^8$ & $\ZZ/4\ZZ$ \\*
 & $(4,2,1,1;8)$ \#7 & $x^2+xy^2+z^7w+zw^7$ & 3 \\*
 & $(3,2,2,1;8)$ \#19 & $x^2z+y^4+z^4+w^8$ & $\ZZ/4\ZZ$ \\*
 & $(12,5,4,3;24)$ \#31 & $x^2+y^4z+z^6+w^8$ & 2 \\*
 & $(7,3,2,2;14)$ \#32 & $x^2+y^4z+z^6w+w^7$ & 3 \\*
 & $(14,7,4,3;28)$ \#35 & $x^2+y^4+z^7+zw^8$ & 2 \\*
 & $(14,7,4,3;28)$ \#35 & $x^2+xy^2+z^7+zw^8$ & 1 \\*
 & $(9,6,5,4;24)$ \#57 & $x^2y+y^4+z^4w+w^6$ & 1 \\*
 & $(11,7,6,4;28)$ \#61 & $x^2z+y^4+z^4w+w^7$ & 1 \\*
 & $(10,7,4,3;24)$ \#64 & $x^2z+xy^2+z^6+w^8$ & 1 \\*
 & $(3,2,1,1;7)$ \#66 & $x^2z+xy^2+z^6w+w^7$ & 3 \\
\addlinespace
$d=2^4$ & \textbf{Dual:} $(3,2,2,1;8)$ \#19 &  &  \\*
 & $(4,2,1,1;8)$ \#7 & $x^2+y^4+xz^4+w^8$ & $\ZZ/4\ZZ$ \\*
 & $(2,1,1,1;5)$ \#21 & $x^2w+xy^3+yz^4+w^5$ & 3 \\*
 & $(12,5,4,3;24)$ \#31 & $x^2+y^4z+z^6+xw^4$ & 1 \\*
 & $(12,5,4,3;24)$ \#31 & $x^2+y^4z+xz^3+w^8$ & 1 \\*
 & $(8,5,4,3;20)$ \#62 & $x^2z+y^4+z^5+xw^4$ & 1 \\
\midrule
\rowcolor{gray!15}
\multicolumn{4}{l}{$n=6,3$ \qquad $\varphi(n)=2$} \\*
$d=3$ & \textbf{Dual:} $(3,1,1,1;6)$ \#5 &  &  \\*
 & $(2,2,1,1;6)$ \#3 & $x^2y+y^3+z^6+w^6$ & 6 \\*
 & $(2,2,1,1;6)$ \#3 & $x^2y+y^3+z^5w+zw^5$ & $\ZZ/2\ZZ\times\ZZ/2\ZZ$ \\*
 & $(3,1,1,1;6)$ \#5 & $x^2+y^5z+z^5w+yw^5$ & 7 \\*
 & $(3,1,1,1;6)$ \#5 & $x^2+y^6+z^5w+zw^5$ & $\ZZ/8\ZZ$ \\*
 & $(3,1,1,1;6)$ \#5 & $x^2+y^6+z^6+w^6$ & $\ZZ/2\ZZ\times \ZZ/6\ZZ$ \\*
 & $(5,5,3,2;15)$ \#17 & $x^2y+y^3+z^5+zw^6$ &  2\\*
 & $(15,6,5,4;30)$ \#29 & $x^2+y^5+z^6+yw^6$ & 2 \\*
 & $(11,8,6,5;30)$ \#56 & $x^2y+y^3z+z^5+w^6$ & 1 \\*
 & $(25,10,8,7;50)$ \#73 & $x^2+y^5+yz^5+zw^6$ & 1 \\*
 & $(9,7,5,4;25)$ \#86 & $x^2y+y^3w+z^5+zw^5$ & 1 \\
\midrule
\rowcolor{gray!15}
\multicolumn{4}{l}{$n=6$} \\*
$d=2^2 3$ & \textbf{Dual:} $(2,2,1,1;6)$ \#3 &  &  \\*
 & $(1,1,1,1;4)$ \#1 & $x^3z+y^3w+z^4+w^4$ & 6 \\*
 & $(4,3,3,2;12)$ \#2 & $x^3+y^3z+z^4+w^6$ & 3 \\*
 & $(2,2,1,1;6)$ \#3 & $x^3+y^3+z^6+w^6$ & $\ZZ/3\ZZ\times\ZZ/3\ZZ$ \\*
 & $(2,2,1,1;6)$ \#3 & $x^3+y^3+z^5w+zw^5$ & 6 \\*
 & $(2,2,1,1;6)$ \#3 & $x^2y+xy^2+z^6+w^6$ & 3 \\*
 & $(2,2,1,1;6)$ \#3 & $x^2y+xy^2+z^5w+zw^5$ & 2 \\*
 & $(3,1,1,1;6)$ \#5 & $x^2+xy^3+z^5w+zw^5$ & $\ZZ/2\ZZ\times \ZZ/2\ZZ$ \\*
 & $(3,1,1,1;6)$ \#5 & $x^2+xy^3+z^6+w^6$ & 6 \\*
 & $(5,4,3,3;15)$ \#15 & $x^3+y^3z+z^4w+w^5$ & 2 \\*
 & $(5,5,3,2;15)$ \#17 & $x^3+y^3+z^5+zw^6$ & 3 \\*
 & $(5,5,3,2;15)$ \#17 & $x^2y+xy^2+z^5+zw^6$ & 1 \\*
 & $(2,1,1,1;5)$ \#21 & $x^2z+xy^3+z^4w+w^5$ & $\ZZ/4\ZZ$ \\*
 & $(15,6,5,4;30)$ \#29 & $x^2+y^5+xz^3+yw^6$ & 1 \\*
 & $(9,6,5,4;24)$ \#57 & $x^2y+y^4+xz^3+w^6$ & 1 \\
\midrule
\rowcolor{gray!15}
\multicolumn{4}{l}{$n=4$ \qquad $\varphi(n)=2$} \\*
$d=2^2$ & \textbf{Dual:} $(1,1,1,1;4)$ \#1 &  &  \\*
 & $(1,1,1,1;4)$ \#1 & $x^4+y^4+z^4+w^4$ & $\ZZ/4\ZZ\times \ZZ/4\ZZ $ \\*
 & $(1,1,1,1;4)$ \#1 & $x^4+y^4+z^3w+zw^3$ & $\ZZ/8\ZZ$ \\*
 & $(1,1,1,1;4)$ \#1 & $x^4+y^3z+z^3w+yw^3$ & 7 \\*
 & $(1,1,1,1;4)$ \#1 & $x^3y+xy^3+z^3w+zw^3$ & $\ZZ/4\ZZ$ \\*
 & $(1,1,1,1;4)$ \#1 & $x^3y+y^3z+z^3w+xw^3$ & 5 \\*
 & $(4,3,3,2;12)$ \#2 & $x^3+y^4+z^4+xw^4$ & $\ZZ/4\ZZ$ \\*
 & $(4,3,3,2;12)$ \#2 & $x^3+y^3z+yz^3+xw^4$ & 2 \\*
 & $(2,2,1,1;6)$ \#3 & $x^3+y^3+xz^4+yw^4$ & 6 \\*
 & $(12,9,8,7;36)$ \#52 & $x^3+y^4+xz^3+zw^4$ & 1 \\*
 & $(9,7,6,5;27)$ \#84 & $x^3+y^3z+xz^3+yw^4$ & 1 \\
\end{longtable}

\section{Proof of uniqueness}\label{sec:newinvariants}

In this section, we verify Theorem~\ref{thm:brandhorst} for the seven exceptional invariants that did not appear in \cite{Br}. 
First, we set some notation, following \cite{Br}. Let $c_m(x)$ denote the $m$-th cyclotomic polynomial, and $\mu$ the minimal polynomial of $f|_{\NS(X)}$. 
Set $K=\QQ(\zeta_n)$ and $k=\QQ(\zeta_n+\zeta_n^{-1})$ and define $r(t)$ by $c_n(t)=t^{\varphi(n)/2}r(t+t^{-1})$. Also, for monic polynomials \(p(x),q(x)\in\mathbb Z[x]\), \(\Res(p,q)\) denotes their resultant, defined by
\[
\Res(p,q)=\prod_{p(\alpha)=0}q(\alpha),
\]
where the roots \(\alpha\) are counted with multiplicity; this is an integer that vanishes precisely when \(p(x)\) and \(q(x)\) share a root.

We can define the \emph{principal $c_n$-lattice} as the free abelian group $L_0=\ZZ[x]/(c_n(x))\cong \ZZ[\zeta_n]$ with its bilinear form $\langle\cdot, \cdot\rangle_0$ defined by 
$$
\langle g_1,g_2 \rangle_0 := \Tr_\QQ^K\Big(\frac{g_1\overline{g}_2}{r'(\zeta_n+\zeta_n^{-1})}\Big),
$$
where $r'$ is the derivative of $r$, and $\overline{g}_2$ denotes the complex conjugate of $g_2$. 
For $b\in \ZZ[\zeta_n+\zeta_n^{-1}]$, we can define a twist $L_0(b)$ of the principal $c_n$-lattice, by introducing a new inner product
\[
\langle g_1,g_2 \rangle_b := \langle bg_1,g_2\rangle_0.
\]

The proof of Theorem~\ref{thm:brandhorst} hinges the following result.
\begin{prop}[cf.\ {\cite[Corollary~5.4]{Br}}]\label{prop:dclassified}
    Suppose that $\rank T(X)=\varphi(n)$ and $f$ is purely nonsymplectic with $\gcd(\mu, c_n)=1$. Then we have the following restrictions on $T(X)$:
    \begin{enumerate}
        \item $T(X)$ has signature $(2,\varphi(n)-2)$; 
        \item $2\leq \varphi(n)\leq 20$;
        \item $(x-1)\mid \mu$ and $\mu\mid\prod_{k<n}c_k$;
        \item $\deg\mu\leq 22-\varphi(n)$ and $\det T(X)\mid\Res(c_n,\mu)$;
        \item There exists $b\in \ZZ[\zeta_n+\zeta_n^{-1}]$ such that $T(X)\cong L_0(b)$ is a twist of the principal $c_n(x)$-lattice. 
    \end{enumerate}
The resulting determinants are listed in Table~\ref{tab:possibilities}
\end{prop}

\begin{table}[ht]
\centering
\caption{Possible determinants of the transcendental lattice.}
\label{tab:detT}
\rowcolors{2}{gray!20}{white}
\begin{tabular}{lll}
\toprule
$n$ & $\varphi(n)$ & $\det T$ \\
\midrule
$3,6$   & 2  & $3$ \\
$6$     & 2  & $2^2 3$ \\
$4$     & 2  & $2^2$ \\
$5,10$  & 4  & $5$ \\
$10$    & 4  & $2^4 5$ \\
$8$     & 4  & $2^2,\ 2^4$ \\
$12$    & 4  & $1,\ 2^2 3^2,\ 2^4$ \\
$7,14$  & 6  & $7$ \\
$14$    & 6  & $2^6 7$ \\
$9,18$  & 6  & $3,\ 3^3$ \\
$18$    & 6  & $2^6 3,\ 2^6 3^3$ \\
$15,30$ & 8  & $5^2,\ 3^4$ \\
$30$    & 8  & $2^8 5^2,\ 2^8 3^4$ \\
$16$    & 8  & $2^2,\ 2^4,\ 2^6,\ 2^8$ \\
$20$    & 8  & $2^4,\ 2^4 5^2$ \\
$24$    & 8  & $2^2,\ 2^6,\ 2^2 3^4,\ 2^6 3^4$ \\
\bottomrule
\end{tabular}
\hspace{2em}
\rowcolors{2}{gray!20}{white}
\begin{tabular}{lll}
\toprule
$n$ & $\varphi(n)$ & $\det T$ \\
\midrule
$11,22$ & 10 & $11$ \\
$22$    & 10 & $2^{10} 11$ \\
$13,26$ & 12 & $13$ \\
$21,42$ & 12 & $1,\ 7^2$ \\
$28$    & 12 & $1,\ 2^6$ \\
$36$    & 12 & $1,\ 3^4,\ 2^6 3^2$ \\
$17,34$ & 16 & $17$ \\
$32$    & 16 & $2^2,\ 2^4,\ 2^6$ \\
$40$    & 16 & $2^4$ \\
$48$    & 16 & $2^2$ \\
$60$    & 16 & $-$ \\
$19,38$ & 18 & $19$ \\
$27,54$ & 18 & $3,\ 3^3$ \\
$25,50$ & 20 & $5$ \\
$33,66$ & 20 & $1$ \\
$44$    & 20 & $1$ \\
\bottomrule
\end{tabular}
\label{tab:possibilities}
\end{table}

Comparing Table~\ref{tab:possibilities} with \cite[Table~1]{Br}, we see that the following pairs are new: $(6, 2^2 3)$, $(10, 2^4 5)$, $(14, 2^6 7)$, $(18, 2^6 3)$, $(18, 2^8 3^3)$, $(22, 2^{10} 11)$,  $(30, 2^8 5^2)$, and $(30, 2^8 3^4)$. We need to verify that these new invariants satisfy the conditions of Proposition~\ref{prop:dclassified}.

We have the following values, verifying that each of these satisfies the conditions. Set $\tau=\zeta_n + \zeta_n^{-1}$. 

\begin{center}
\begin{tabular}{cclcl}
\hline
$n$ & $d$ & $\mu$ & $\operatorname{Res}(\mu,c_n)$ & $b$ \\
\hline
6  & $2^23=12$
   & $c_1c_2c_3$ & $12$
   & $2$ \\

10 & $2^45=80$
   & $c_1c_2c_5$ & $80$
   & $2$ \\

14 & $2^67=448$
   & $c_1c_2c_7$ & $448$
   & $2\tau$ \\

18 & $2^63=192$
   & $c_1c_2c_3c_9$ & $192$
   & $2(\tau+1)$ \\

18 & $2^63=192$
   & $c_1c_2c_9$ & $192$
   & $2(\tau+1)$ \\

18 & $2^63^3=1728$
   & $c_1c_2c_6c_9$ & $1728$
   & $2(2\tau+1)$ \\

22 & $2^{10} 11=11264$ 
   & $c_1c_2c_{11}$ & $11264$
   & $2(\tau^3-\tau)$\\

30 & $2^85^2=6400$
   & $c_1c_2c_6c_{15}$ & $6400$
   & $2\tau(2\tau+3)$ \\

30 & $2^83^4=20736$
   & $c_1c_2c_{10}c_{15}$ & $20736$
   & $2\tau(4+\tau-\tau^2)$ \\
\hline
\end{tabular}
\end{center}

That each value of $b$ produces the determinant in question can be checked using \cite[Definition~3.18, Lemma~3.22]{Br} and the norm tower law 
\[
|\det L_{0,n}(b)|
=\delta_n\,|N_{K/\mathbb Q}(b)|
=\delta_n\,|N_{k/\mathbb Q}(b)|^2,
\qquad
\delta_n=|\Phi_n(1)\Phi_n(-1)|.
\]

However, it turns out that $(22,2^{10}11)$ cannot represent a K3 surface, as shown in the following Lemma:
\begin{prop}\label{prop:no11}
    There is no K3 surface with a purely nonsymplectic automorphism of order $22$ with $\det T(X)=2^{10} 11$. 
\end{prop}

\begin{proof}
    By way of contradiction, suppose there were such a K3 surface $X$. First, because $f$ is purely nonsymplectic of order $22$, the minimal polynomial of the action of $f$ on $T(X)$ is $c_{22}(x)$. 

    However, looking at \cite[Table~8]{ACV}, we see that $\zeta_{11}$ is not an eigenvalue of $f|_{\NS(X)\otimes \CC}$. Hence $\mu=c_1c_2$. 

    Now we look at $\Res(\mu, c_{22})=11$. But by \cite[Proposition~5.3]{Br}, we have $d\mid\Res(c_{22},\mu)$. But if $d=2^{10}11$ this is a contradiction.
\end{proof}

The following Lemma we take from \cite[Lemma~5.6]{Br}. We just need to check it against the new invariants. 
\begin{lemma}
    The $c_n(x)$-lattices represented by the invariants in Table~\ref{tab:possibilities} are determined up to isomorphism by their determinants and sign invariant. They admit a unique primitive embedding into $U^3\oplus (E_8)^2$, except $(32, 2^6)$.  
\end{lemma}

\begin{proof}
The proof of \cite[Lemma~5.6]{Br} goes through here with a few modifications. To see the first statement, notice that $c_n$-lattices are twists of the principal $c_n$ lattice by elements of $\ZZ[\zeta_n+\zeta_n^{-1}]$. The determinant $d$ gives the norm of the twist, which gives the prime factorization of the twist, up to a unit. The unit is determined by the sign invariant. 

For the second claim, except for $(32, 2^6)$ and the new invariants, these are shown to admit a unique primitive embedding in \cite{Br}. Let $l(A_q)$ denote the minimum number of generators of $A_q$, also known as the \emph{length}. In \cite{nikulin}, we learn that there is a unique primitive embedding into $U^3\oplus (E_8)^2$ if $l(A_{T(X)})+\varphi(n)\leq 20$. For the new invariants, notice that $d=2^{\varphi(n)} p^k$ for some odd prime $p$ and $k\leq \varphi(n)$. Hence, the $l(A_{T(X)})\leq \varphi(n)$, and for each of these we see $2\varphi(n)\leq 20$. Hence the primitive embedding into $U^3\oplus (E_8)^2$ is unique.

\end{proof}

\begin{proof}[Proof of Theorem~\ref{thm:brandhorst}] We first compare Tables~\ref{tab:possibilities} and \ref{tab:brandlist}. The pair $(16, 2^8)$ is ruled out by \cite{order16}, the pair $(54, 3^3)$ is ruled out by \cite[Lemma~5.8]{Br}, the pair $(32,2^6)$ by \cite[Lemma~5.6]{Br} and $(22, 2^{10} 11)$ by Proposition~\ref{prop:no11}.

For the remainder, we note that by \cite[Lemma~5.5]{Br}, the transcendental lattice $T(X)$ is uniquely determined by $(n,d)$, and embeds uniquely into $U^3\oplus (E_8)^2$. The remainder of the proof follows the proof in \cite{Br}. 

\end{proof}

\bibliographystyle{plain}
\bibliography{references.bib}

\end{document}